# The linear BBM equation on the quarter-plane, revisited: A comprehensive rigorous analytical theory via the unified transform

Jerry L. Bona [1], Andreas Chatziafratis [2,*], Hongqiu Chen [3], Spyridon Kamvissis [4]

[1] Department of Mathematics, Statistics and Computer Science, University of Illinois at Chicago, 851 S. Morgan Street, Chicago, IL 60607, USA

[2] Research Institute for Science and Engineering, Waseda University, Tokyo, Japan
Department of Mathematics, National and Kapodistrian University of Athens, Greece

[3] Department of Mathematical Sciences, University of Memphis, Dunn Hall, Memphis, TN 38152, USA

[4] Department of Pure and Applied Mathematics, University of Crete, 70013 Heraklion, Greece
Institute of Applied and Computational Mathematics, FORTH, 70013 Heraklion, Greece

**Abstract**. A rigorous technique is presented for explicitly solving fully inhomogeneous initial-boundary-value problems (ibvp: Dirichlet, Neumann and Robin) for the linearised Benjamin-Bona-Mahony equation formulated on a spacetime quarter-plane with arbitrary parameters, initial values, boundary conditions and forcing term. First, we formally derive solution representations and then, as is necessary, justify *a posteriori* their validity analytically, including reconstruction (in the limit sense) of prescribed initial and boundary conditions. The construction of integral representations draws on ideas of detouring into the complex spectral plane introduced by Fokas with the unified transform method. The important verification stage requires careful interpretation of various integral terms appearing in the proposed solution formulae thereby securing that they converge in a strictly defined sense and rigorously extending the aforementioned method so that it is applicable to such mixed-derivative models. Notably, compatibility conditions –between initial and boundary data at the quadrant's corner– which are both sufficient and necessary for the justification of the formulae as solutions of the ibvp are brought forth during this procedure. In each type of ibvp, the novel formulae are then utilized to investigate in detail and deduce the solution’s regularity properties near the boundaries of the spatiotemporal domain, the problem’s well-posedness, as well as the solution’s asymptotic behavior at large times and/or at distant positions. Among other asymptotic results, the interesting property of eventual periodicity of the solutions, at any fixed position, under eventually t-periodic boundary data is established for all the Dirichlet and Neumann problems alike, and for certain critical (crucially depending on the problem parameters) Robin cases. Furthermore, several worked examples with typical choices of data are offered which provide insight into how the solution is essentially dictated by the boundary conditions, these being asymptotically “recovered” (except for simple temporal translations which are introduced in their functional form) thus hinting at a universal phenomenon. Our qualitative analysis appears to have uncovered a few rather surprising effects that emerge near the boundaries (including infinity) of the domain, in particular: (i) boundary *smoothing*, i.e., the above mentioned compatibility conditions which secure the validity of the solution also guarantee regularity of any order near the corner of the quarter-plane, an observation in sharp contrast to other dispersive evolution pde which demand progressively higher-order compatibilities at the origin, (ii) mixed-asymptotics (i.e. along rays t~x) *instability*, in the sense that there exists a critical-slope ray in the x-t plane which marks a fundamental change in the long-time asymptotics, that is, as the slopes of rays traverse a specific degenerate value, the nature of the solution's behaviour along the rays undergoes a transition, shifting from inverse-power-law decay to exponentially rapid decay (the value of that critical slope is chatacterised by the parameters of the problem), (iii) eventual *blow-up*, namely, supplying the Robin configuration with compact-support data yields an unbounded solution which grows exponentially fast, and (iv) *break-down* of eventual periodicity, proven by way of a specific counter-example, for the Robin problem with a special “bad” range of parameters.

## 1. Introduction

The Benjamin–Bona–Mahony (BBM) equation was originally introduced [1,2] as a mathematical model for the propagation of small-amplitude, long-wavelength surface water waves. Since its introduction, it has attracted considerable attention from both theoretical and applied perspectives, providing a mathematical framework for the investigation of dispersive wave propagation and the interplay between nonlinearity, dispersion and boundary

*Date*. August 2023 (for main text: the analysis and findings)

2020 *Mathematics subject classification*. 35A20, 35A22, 35C05, 35B40, 35Q35, 76B07, 76B15.

*Acknowledgment.* AC is currently supported by JST [Moonshot R&D][Grant Number JPMJMS25A5].

* corresponding author, e-mail address: chatziafrati@math.uoa.gr , a.chatziafratis@aoni.waseda.jp

forcing. Its formulation on a semi-infinite spatial domain arises naturally in the modelling of waves generated by an oscillating wavemaker situated at one end of a long channel. The predictive capabilities of the model in this setting have been demonstrated experimentally, motivating a substantial body of mathematical research concerning the qualitative behaviour of solutions to the associated initial-boundary-value problems, e.g. [3-5].

The present work is concerned with the forced linear BBM equation formulated on the quarter-plane and supplemented with general initial data and Dirichlet, Neumann or Robin boundary conditions. Our approach is based on the rigorous implementation of the unified transform method (UTM), also known as the Fokas method [6-14] (see also [15-41] for recent advances), which enables the construction of explicit integral representations for solutions of evolution equations posed on spatially restricted domains. In the case of the BBM equation, the presence of mixed space-time derivatives gives rise to a rational dispersion relation, whose associated complex spectral structure introduces analytical considerations distinct from those encountered in the treatment of evolution equations with polynomial dispersion relations.

An earlier application of the unified transform method to the linear BBM equation was undertaken in [42] which addressed the modifications of the transform methodology necessitated by the rational character of the dispersion relation, furnished formal integral representations and identified the exceptional nature of certain Robin boundary conditions. Uniqueness was also addressed by combining an energy argument and assumed properties for the solution with the construction of appropriate boundary-value maps.

The present investigation places particular emphasis on the rigorous analytical implementation of the unified transform method and subsequent qualitative theory. In [42], the derivation of the integral representations proceeds under the assumption of the existence of a sufficiently smooth and rapidly decaying solution, whereas the a posteriori verification of the resulting expressions was not provided. Here, such a verification constitutes a central point of (the first part of) our analysis. Starting solely from the prescribed auxiliary data, we establish that the formally derived integral representations indeed define classical solutions of the corresponding initial-boundary-value problems. This involves a careful interpretation of the various integral terms, a rigorous justification of the pertinent differentiations and limiting processes, and the explicit reconstruction of the prescribed initial and boundary data. Furthermore, we establish precise uniqueness results within explicitly specified function classes, with a detailed justification of the underlying analytical arguments.

Several of the principal results of the present investigation were announced in condensed form in our recent article [43], “The linear BBM-equation on the half-line, revisited,” published in *Letters in Mathematical Physics* 114, 91 (2024). The present manuscript substantially expands and complements that contribution by providing the detailed derivations and proofs of the results announced therein, alongside additional analytical developments. These include a rigorous treatment of uniqueness, further asymptotic results and a considerably more extensive investigation of the Dirichlet and Neumann initial-boundary-value problems. Accordingly, the purpose of the present work is not merely to document the proofs underlying our earlier publication, but also to advance the analytical theory of the linear BBM equation on semi-unbounded spatial domains.

Beyond the construction and rigorous verification of explicit solution formulae, considerable attention is devoted to the precise compatibility requirements on the auxiliary data, the uniform behaviour of arbitrary mixed derivatives in the vicinity of the boundary and the corner of the quarter-plane, and the preservation of spatial Schwartz-class regularity on bounded temporal intervals. Of particular mathematical interest is the fact that, away from an exceptional Robin configuration, a single compatibility condition on the auxiliary data suffices to ensure smoothness of the solution up to the corner. This stands in marked contrast to the situation encountered in the study of several other dispersive evolution equations, for which compatibility conditions of arbitrarily high order are generally required to obtain analogous regularity results.

The explicit integral representations subsequently serve as the foundation for an extensive investigation of the long-time (and space) dynamics of solutions. By employing appropriate contour deformations, residue calculus tools and asymptotic techniques, we investigate the behaviour of solutions both along space-time rays and at fixed spatial locations. The resulting analysis elucidates the interplay between the intrinsic dispersive properties of the equation and the influence of the prescribed boundary conditions on the propagation and temporal evolution of the solution.

A particularly noteworthy aspect of the theory concerns the qualitatively distinct large-time dynamics associated with different boundary operators. Whereas eventual temporal periodicity is exhibited under appropriate periodic Dirichlet and Neumann boundary forcing, certain classes of Robin boundary conditions give rise to exponential instabilities. The emergence of such instabilities, despite the purely oscillatory character of the dispersion relation on the real spectral axis, illustrates the significance of the additional spectral structures introduced by the presence of a boundary. Furthermore, the exceptional Robin configuration, in which the singularities associated with the dispersion relation and the boundary operator coincide, necessitates a separate analytical treatment and gives rise to an additional compatibility requirement.

From a broader methodological perspective, several of the analytical challenges encountered in this investigation are intimately connected with the distinctive mathematical structure of evolution equations involving mixed space-time derivatives. The rigorous treatment of the associated rational spectral functions, the construction and justification of suitable complex contour representations, and the subsequent analysis of boundary regularity and asymptotic behaviour are therefore of interest beyond the particular equation under consideration. In this respect, the present work may also serve as an analytical prototype for the investigation of more general pseudo-parabolic, regularized dispersive and Sobolev-type evolution equations formulated on spatially restricted domains.

The overarching objective of the present treatise is thus to develop a comprehensive analytical theory of the linear BBM equation on the half-line, wherein the constructive capabilities of the suitably extended UTM are complemented by a rigorous treatment of existence, uniqueness, regularity and asymptotic behaviour, ultimately elucidating the intricate interplay between the dispersive structure of the equation, its complex spectral geometry and the boundary conditions governing the evolution.

***Notation and main assumptions*** Throughout this paper we will be using the following notation for the data:

$$\left.\begin{array}{c} u_0(x) \in \mathcal{S}([0,\infty)),\ g_0(t), g_1(t), g_{A,B}(t) \in C^\infty([0,\infty)), f(x,t) \in C^\infty(\overline{Q})\ \ (Q := \mathbb{R}^+ \times \mathbb{R}^+) \\ \textit{and } \dfrac{\partial^m f}{\partial t^m}(\cdot,t) \in \mathcal{S}([0,\infty)), \textit{uniformly for } 0 \le t \le T\ (\forall T > 0). \end{array}\right\} \tag{1.1}$$

The condition imposed on $f$ means that, for every $T > 0$,

$$\sup\left\{ x^\ell \left| \frac{\partial^{n+m} f(x,t)}{\partial x^n \partial t^m} \right| : x > 0, 0 \le t \le T \right\} < \infty, \text{ for all nonnegative integers } n, m \text{ and } \ell.$$

For such data, we set

$$\hat{u}_0(\lambda) = \int_{y=0}^{\infty} e^{-i\lambda y} u_0(y) dy,\ \hat{f}(\lambda,t) = \int_{y=0}^{\infty} e^{-i\lambda y} f(y,t) dy \text{ (defined for } \lambda \in \mathbb{C} \text{ with } \operatorname{Im}\lambda \le 0),$$

$$\tilde{g}(\omega(\lambda),t) = \int_{\tau=0}^{t} e^{\omega(\lambda)\tau} g(\tau) d\tau, \text{ for } g \in \{g_0, g_1, g_{A,B}\}, \text{ with } \omega = \omega(\lambda) = \frac{i\beta\lambda}{1+\alpha\lambda^2},\ \alpha > 0,\ \beta > 0, \text{ and}$$

$$\tilde{\hat{f}}(\lambda,\omega(\lambda),t) = \int_{\tau=0}^{t} e^{\omega(\lambda)\tau} \hat{f}(\lambda,\tau) d\tau.$$

## 2. The Dirichlet problem

**1. *Problem*** *Given $u_0(x)$, $g_0(t)$ and $f(x,t)$, solve*

$$\begin{cases} \partial_t u - \alpha \partial^3_{xxt} u + \beta \partial_x u = f,\ (x,t) \in Q \\ u(x,0) = u_0(x),\ x \in \mathbb{R}^+ \\ u(0,t) = g_0(t),\ t \in \mathbb{R}^+, \end{cases} \tag{2.1}$$

*for $u = u(x,t)$.*

**2. *Derivation of the solution*** According to the Fokas UTM, we search for a solution $u(x,t)$ of the above problem, assuming that such a solution exists and satisfies the conditions which are necessary to gaurantee the validity of the following calculations: For $\lambda \in \mathbb{C}$ with $\operatorname{Im}\lambda \le 0$, we set

$$\hat{u}(\lambda,t) = \int_{y=0}^{\infty} e^{-i\lambda y} u(y,t) dy,\ t \ge 0.$$

Then,

$$\int_{y=0}^{\infty} e^{-i\lambda y} u_y(y,t) dy = -g_0(t) + i\lambda \int_{y=0}^{\infty} e^{-i\lambda y} u(y,t) dy,$$

$$\frac{\partial}{\partial t}[\hat{u}(\lambda,t)] = \int_{y=0}^{\infty} e^{-i\lambda y} u_t(y,t) dy,$$

$$\int_{y=0}^{\infty} e^{-i\lambda y} u_{yy}(y,t) dy = e^{-i\lambda y} u_y(y,t) \Big|_{y=0}^{\infty} + i\lambda \int_{y=0}^{\infty} e^{-i\lambda y} u_y(y,t) dy = -u_y(0,t) + i\lambda \int_{y=0}^{\infty} e^{-i\lambda y} u_y(y,t) dy$$

$$= -u_y(0,t) - i\lambda u(0,t) + (i\lambda)^2 \int_{y=0}^{\infty} e^{-i\lambda y} u(y,t)dy = -g_1(t) - i\lambda g_0(t) - \lambda^2 \int_{y=0}^{\infty} e^{-i\lambda y} u(y,t)dy$$

(where $g_1(t) := u_y(0,t)$ will serve as an auxiliary function) and

$$\int_{y=0}^{\infty} e^{-i\lambda y} u_{yyt}(y,t)dy = -g_1'(t) - i\lambda g_0'(t) - \lambda^2 \int_{y=0}^{\infty} e^{-i\lambda y} u_t(y,t)dy .$$

Thus we have:

$$\partial_t u - \alpha \partial_{xxt} u + \beta \partial_x u = f \;\; \Rightarrow \;\; \int_{y=0}^{\infty} [u_t(y,t) - \alpha u_{yyt}(y,t) + \beta u_y(y,t)] e^{-i\lambda y} dy = \hat{f}(\lambda,t)$$

$$\Rightarrow (1+\alpha\lambda^2) \frac{\partial}{\partial t}[\hat{u}(\lambda,t)] + i\beta\lambda \hat{u}(\lambda,t) = \beta g_0(t) - \alpha g_1'(t) - i\alpha\lambda g_0'(t) + \hat{f}(\lambda,t)$$

$$\Rightarrow \frac{\partial}{\partial t}[\hat{u}(\lambda,t)] + \frac{i\beta\lambda}{1+\alpha\lambda^2} \hat{u}(\lambda,t) = \frac{1}{1+\alpha\lambda^2} [\beta g_0(t) - \alpha g_1'(t) - i\alpha\lambda g_0'(t)] + \frac{\hat{f}(\lambda,t)}{1+\alpha\lambda^2} . \tag{2.2}$$

Solving the ODE (2.2) for $\hat{u}(\lambda,t)$, with $\hat{u}(\lambda,t)\big|_{t=0} = \hat{u}(\lambda,0) = \hat{u}_0(\lambda)$, we find

$$\hat{u}(\lambda,t) = \hat{u}_0(\lambda) e^{-\omega t} + \frac{1}{1+\alpha\lambda^2} e^{-\omega t} [\beta \tilde{g}_0(\omega,t) - i\alpha\lambda (g_0'\tilde{)}(\omega,t) - \alpha (g_1'\tilde{)}(\omega,t)] + \frac{e^{-\omega t} \tilde{\hat{f}}(\lambda,\omega,t)}{1+\alpha\lambda^2} . \tag{2.3}$$

Also,

$$(g_0'\tilde{)}(\omega,t) = \int_{\tau=0}^{t} e^{\omega\tau} g_0'(\tau)d\tau = e^{\omega t} g_0(t) - g_0(0) - \omega \int_{\tau=0}^{t} e^{\omega\tau} g_0(\tau)d\tau = e^{\omega t} g_0(t) - g_0(0) - \omega \tilde{g}_0(\omega,t) .$$

Substituting in (2.3), we obtain

$$\begin{aligned} \hat{u}(\lambda,t) = \hat{u}_0(\lambda) e^{-\omega t} &+ \frac{\beta}{(1+\alpha\lambda^2)^2} e^{-\omega t} \tilde{g}_0(\omega,t) - \frac{i\alpha\lambda}{1+\alpha\lambda^2} g_0(t) + \frac{i\alpha\lambda e^{-\omega t}}{1+\alpha\lambda^2} g_0(0) \\ &- \frac{\alpha e^{-\omega t}}{1+\alpha\lambda^2} (g_1'\tilde{)}(\omega,t) + \frac{e^{-\omega t} \tilde{\hat{f}}(\lambda,\omega,t)}{1+\alpha\lambda^2} . \end{aligned} \tag{2.4}$$

Noticing that $\omega(1/(\alpha\lambda)) = \omega(\lambda)$ and setting $1/(\alpha\lambda)$ in place of $\lambda$, in (2.4), we obtain that, for $\lambda \in \mathbb{C} - \{0\}$ with $\operatorname{Im}\lambda \geq 0$, we have

$$\begin{aligned} \hat{u}(1/(\alpha\lambda),t) = \hat{u}_0(1/(\alpha\lambda)) e^{-\omega t} &+ \frac{\beta\alpha^2\lambda^4}{(1+\alpha\lambda^2)^2} e^{-\omega t} \tilde{g}_0(\omega,t) - \frac{i\alpha\lambda}{1+\alpha\lambda^2} g_0(t) + \frac{i\alpha\lambda e^{-\omega t}}{1+\alpha\lambda^2} g_0(0) \\ &- \frac{\alpha^2\lambda^2 e^{-\omega t}}{1+\alpha\lambda^2} (g_1'\tilde{)}(\omega,t) + \frac{\alpha\lambda^2 e^{-\omega t} \tilde{\hat{f}}(1/(\alpha\lambda),\omega,t)}{1+\alpha\lambda^2} . \end{aligned} \tag{2.5}$$

Dividing both sides of the equation (2.5) by $\alpha\lambda^2$, we obtain that

$$\begin{aligned} \frac{1}{\alpha\lambda^2} \hat{u}(1/(\alpha\lambda),t) = \frac{1}{\alpha\lambda^2} \hat{u}_0(1/(\alpha\lambda)) e^{-\omega t} &+ \frac{\alpha\beta\lambda^2}{(1+\alpha\lambda^2)^2} e^{-\omega t} \tilde{g}_0(\omega,t) - \frac{i}{\lambda(1+\alpha\lambda^2)} g_0(t) + \frac{i e^{-\omega t}}{\lambda(1+\alpha\lambda^2)} g_0(0) \\ &- \frac{\alpha e^{-\omega t}}{1+\alpha\lambda^2} (g_1'\tilde{)}(\omega,t) + \frac{e^{-\omega t} \tilde{\hat{f}}(1/(\alpha\lambda),\omega,t)}{1+\alpha\lambda^2} . \end{aligned} \tag{2.6}$$

Let us point out that (2.4) holds for $\lambda \in \mathbb{C} - \{-i/\sqrt{\alpha}\}$ with $\operatorname{Im}\lambda \leq 0$, while (2.6) holds for $\lambda \in \mathbb{C} - \{0, i/\sqrt{\alpha}\}$ with $\operatorname{Im}\lambda \geq 0$.

Thus, (2.5) and (2.6) give

$$\begin{aligned} 2\pi u(x,t) &= \int_{\lambda=-\infty}^{\infty} e^{i\lambda x} \hat{u}(\lambda,t)d\lambda \\ &= \int_{\lambda=-\infty}^{\infty} e^{i\lambda x-\omega t} \hat{u}_0(\lambda)d\lambda + \beta \int_{\lambda=-\infty}^{\infty} \frac{e^{i\lambda x-\omega t}}{(1+\alpha\lambda^2)^2} \tilde{g}_0(\omega,t) - \alpha i g_0(t) \int_{\lambda=-\infty}^{\infty} \frac{e^{i\lambda x} \lambda d\lambda}{1+\alpha\lambda^2} + \alpha i g_0(0) \int_{\lambda=-\infty}^{\infty} \frac{e^{i\lambda x-\omega t} \lambda d\lambda}{1+\alpha\lambda^2} \\ &\quad - \alpha \int_{\lambda=-\infty}^{\infty} \frac{e^{i\lambda x-\omega t}}{1+\alpha\lambda^2} (g_1'\tilde{)}(\omega,t)d\lambda + \int_{\lambda=-\infty}^{\infty} \frac{e^{i\lambda x-\omega t} \tilde{\hat{f}}(\lambda,\omega,t)}{1+\alpha\lambda^2} d\lambda \end{aligned} \tag{2.7}$$

and

$$
\begin{aligned}
0 &= \int_{\mathcal{C}} \frac{e^{i\lambda x}}{\alpha\lambda^2}\hat{u}(1/(\alpha\lambda),t)d\lambda \\
&= \int_{\mathcal{C}} \frac{e^{i\lambda x-\omega t}}{\alpha\lambda^2}\hat{u}_0(1/(\alpha\lambda))d\lambda + \alpha\beta\int_{\mathcal{C}} \frac{\lambda^2 e^{i\lambda x-\omega t}}{(1+\alpha\lambda^2)^2}\tilde{g}_0(\omega,t)d\lambda - ig_0(t)\int_{\mathcal{C}} \frac{e^{i\lambda x}d\lambda}{\lambda(1+\alpha\lambda^2)} + ig_0(0)\int_{\mathcal{C}} \frac{e^{i\lambda x-\omega t}d\lambda}{\lambda(1+\alpha\lambda^2)} \\
&\quad - \alpha\int_{\mathcal{C}} \frac{e^{i\lambda x-\omega t}}{1+\alpha\lambda^2}(g_1'\tilde{)}(\omega,t)d\lambda + \int_{\mathcal{C}} \frac{e^{i\lambda x-\omega t}\tilde{\hat{f}}(1/(\alpha\lambda),\omega,t)}{1+\alpha\lambda^2}d\lambda, \quad (2.8)
\end{aligned}
$$

where $\mathcal{C}$ will be any simple closed curve, sufficiently small, surrounding the point $\lambda = i/\sqrt{\alpha}$, lying in the upper half-plane $\{\lambda \in C : \operatorname{Im}\lambda > 0\}$ and oriented counterclockwise. (See fig. 1). (For example, one choice of $\mathcal{C}$ is a small circle $\kappa(i/\sqrt{\alpha},\varepsilon)$, fig. 2. With $\kappa(p,\varepsilon)$, we denote the circle centered at the point $p$, of radius $\varepsilon$, oriented counterclockwise.)

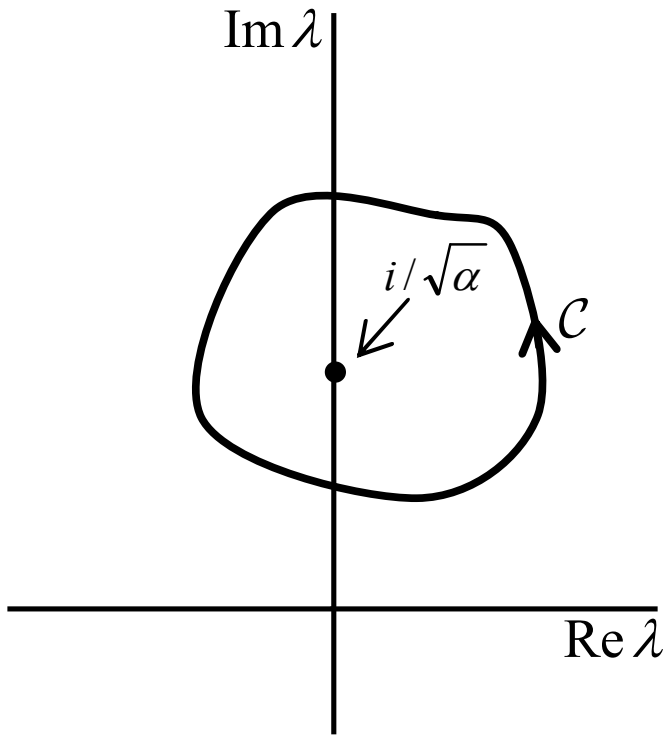

Figure 1 A typical contour $\mathcal{C}$

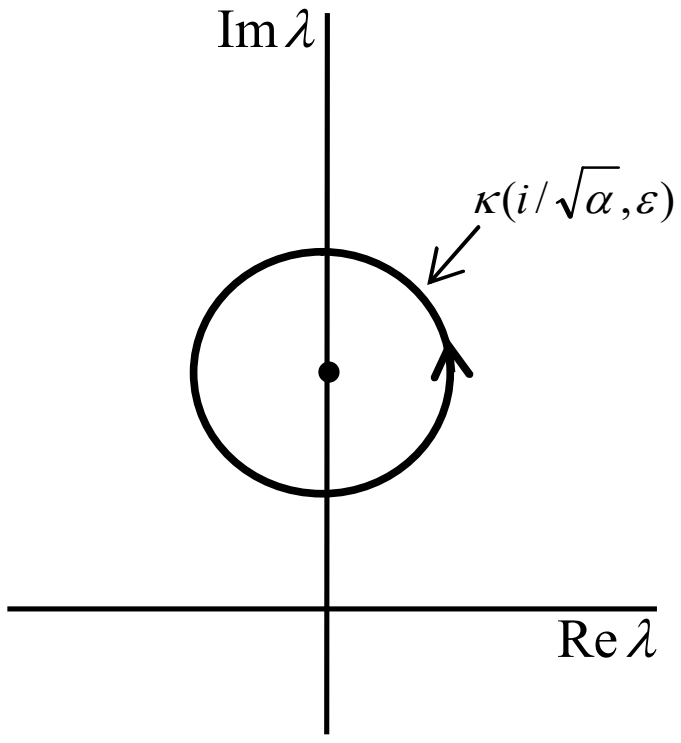

Figure 2 The radius $\varepsilon$ is assumed to be sufficiently small

Deforming the contours in the integrals of (2.7) (except the ones involving the terms $\hat{u}_0(\lambda)$ and $\tilde{\hat{f}}(\lambda,\omega,t)$), we obtain

$$
\begin{aligned}
u(x,t) &= \frac{1}{2\pi}\int_{\lambda=-\infty}^{\infty} e^{i\lambda x-\omega t}\hat{u}_0(\lambda)d\lambda + \frac{\beta}{2\pi}\int_{\mathcal{C}} \frac{e^{i\lambda x-\omega t}}{(1+\alpha\lambda^2)^2}\tilde{g}_0(\omega,t)d\lambda - \frac{\alpha i}{2\pi}g_0(t)\int_{\mathcal{C}} \frac{e^{i\lambda x}\lambda d\lambda}{1+\alpha\lambda^2} + \frac{\alpha i}{2\pi}g_0(0)\int_{\mathcal{C}} \frac{e^{i\lambda x-\omega t}\lambda d\lambda}{1+\alpha\lambda^2} \\
&\quad - \frac{\alpha}{2\pi}\int_{\mathcal{C}} \frac{e^{i\lambda x-\omega t}}{1+\alpha\lambda^2}(g_1'\tilde{)}(\omega,t)d\lambda + \frac{1}{2\pi}\int_{-\infty}^{\infty} \frac{e^{i\lambda x-\omega t}\tilde{\hat{f}}(\lambda,\omega,t)}{1+\alpha\lambda^2}d\lambda. \quad (2.9)
\end{aligned}
$$

These deformation processes are justified, in part, by Cauchy’s theorem and Jordan’s lemma, also in view of (2.15), below.

Substructing (2.8) from (2.9), we find, for $x > 0$, $t > 0$,

$$
\begin{aligned}
u(x,t) &= \frac{1}{2\pi}\int_{-\infty}^{\infty} e^{i\lambda x-\omega t}\hat{u}_0(\lambda)d\lambda - \frac{1}{2\pi}\int_{\mathcal{C}} \frac{e^{i\lambda x-\omega t}}{\alpha\lambda^2}\hat{u}_0(1/(\alpha\lambda))d\lambda + \frac{\beta}{2\pi}\int_{\mathcal{C}} \frac{(1-\alpha\lambda^2)e^{i\lambda x-\omega t}}{(1+\alpha\lambda^2)^2}\tilde{g}_0(\omega,t)d\lambda \\
&\quad + \frac{i}{2\pi}g_0(t)\int_{\mathcal{C}} \frac{e^{i\lambda x}(1-\alpha\lambda^2)d\lambda}{\lambda(1+\alpha\lambda^2)} - \frac{i}{2\pi}g_0(0)\int_{\mathcal{C}} \frac{e^{i\lambda x-\omega t}(1-\alpha\lambda^2)d\lambda}{\lambda(1+\alpha\lambda^2)} \\
&\quad + \frac{1}{2\pi}\int_{-\infty}^{\infty} \frac{e^{i\lambda x-\omega t}\tilde{\hat{f}}(\lambda,\omega,t)}{1+\alpha\lambda^2}d\lambda - \frac{1}{2\pi}\int_{\mathcal{C}} \frac{e^{i\lambda x-\omega t}}{1+\alpha\lambda^2}\tilde{\hat{f}}(1/(\alpha\lambda),\omega,t)d\lambda. \quad (2.10)
\end{aligned}
$$

By the residue formula,

$$
\frac{i}{2\pi}g_0(t)\int_{\mathcal{C}} \frac{e^{i\lambda x}(1-\alpha\lambda^2)d\lambda}{\lambda(1+\alpha\lambda^2)} = e^{-x/\sqrt{\alpha}}g_0(t). \quad (2.11)
$$

Thus, (2.10) becomes

$$
u(x,t) = \frac{1}{2\pi}\left[\mathbb{I}(x,t) - \mathbb{I}_0(x,t)\right] + \frac{1}{2\pi}\left[\beta\mathbb{G}_0(x,t) + 2\pi e^{-x/\sqrt{\alpha}}g_0(t) + g_0(0)\varphi(x,t)\right] + \frac{1}{2\pi}\left[\Phi(x,t) - \Phi_0(x,t)\right], \quad (2.12)
$$

where we have set

$$\mathbb{I}(x,t) := \int_{\lambda=-\infty}^{\infty} e^{i\lambda x-\omega(\lambda)t}\hat{u}_0(\lambda)d\lambda, \quad \mathbb{I}_0(x,t) := \int_{\mathcal{C}} \frac{e^{i\lambda x-\omega(\lambda)t}}{\alpha\lambda^2}\hat{u}_0(1/(\alpha\lambda))d\lambda, \quad \mathbb{G}_0(x,t) := \int_{\mathcal{C}} \frac{e^{i\lambda x-\omega(\lambda)t}(1-\alpha\lambda^2)}{(1+\alpha\lambda^2)^2}\tilde{g}_0(\omega(\lambda),t)d\lambda,$$

$$\Phi(x,t) := \int_{\lambda=-\infty}^{\infty} \frac{e^{i\lambda x-\omega(\lambda)t}}{1+\alpha\lambda^2}\tilde{\hat{f}}(\lambda,\omega(\lambda),t)d\lambda, \quad \Phi_0(x,t) := \int_{\mathcal{C}} \frac{e^{i\lambda x-\omega(\lambda)t}}{1+\alpha\lambda^2}\tilde{\hat{f}}(1/(\alpha\lambda),\omega(\lambda),t)d\lambda,$$

and

$$\varphi(x,t) := -i\int_{\mathcal{C}} \frac{e^{i\lambda x-\omega(\lambda)t}(1-\alpha\lambda^2)d\lambda}{\lambda(1+\alpha\lambda^2)}.$$

We will show that the function $u(x,t)$, given by (2.12), solves problem (2.1) if and only if $u_0(0) = g_0(0)$. More precisely we will prove the following theorem.

**Theorem 2.1** *Assuming that the data $u_0(x)$, $g_0(t)$ and $f(x,t)$ satisfy (1.1), the function $u(x,t)$, defined by (2.12), is $C^\infty$ (jointly) for $(x,t) \in Q$, satisfies the differential equation in (2.1),*

$$\lim_{t\to 0^+} u(x,t) = u_0(x), \textit{ uniformly for } x > 0, \tag{2.13}$$

*and, for every $T > 0$,*

$$\lim_{x\to 0^+} u(x,t) = g_0(t) + [u_0(0) - g_0(0)], \textit{ uniformly for } 0 < t \leq T. \tag{2.14}$$

*In particular,*

$$\lim_{x\to 0^+} u(x,t) = g_0(t) \Leftrightarrow u_0(0) = g_0(0),$$

*and, therefore, $u(x,t)$ solves (2.1) if and only if $u_0(0) = g_0(0)$.*

**Proof** Firstly, since $\left|e^{i\lambda x-\omega(\lambda)t}\right| = 1$ for $\lambda \in \mathbb{R}$, we cannot differentiate (with respect to $x$) under the integral sign in order to compute the derivatives

$$\frac{\partial^\ell \mathbb{I}(x,t)}{\partial x^\ell} \text{ and } \frac{\partial^\ell \Phi(x,t)}{\partial x^\ell},$$

and to show, in particular, that the integrals $\mathbb{I}(x,t)$, $\Phi(x,t)$ define $C^\infty$ functions in $(x,t) \in Q$. For these computations we will use the equations (2.17), (2.18) and (2.22), below. On the other hand, there is no such difficulty with the other integrals in the RHS of (2.3), i.e., the integrals which are taken on the contour $\mathcal{C}$ clearly define $C^\infty$ functions in $(x,t) \in Q$ and can be differentiated under the integral sign.

***Step 1*** In order to justify the convergence of certain integrals as well as the deformation of contours, it is important to notice that

$$\lim_{\lambda\to\infty} \omega(\lambda) = \lim_{\lambda\to\infty} \frac{\beta i\lambda}{1+\alpha\lambda^2} = 0 \;\Rightarrow\; \sup_{|1+\alpha\lambda^2|\geq\varepsilon} \left|e^{\pm\omega(\lambda)}\right| = \sup_{|1+\alpha\lambda^2|\geq\varepsilon} \left|\exp\left(\pm\frac{\beta i\lambda}{1+\alpha\lambda^2}\right)\right| < +\infty \;\; (\forall\varepsilon > 0). \tag{2.15}$$

***Step 2*** Integrating by parts, we obtain

$$\hat{u}_0(\lambda) = \sigma_M(\lambda) + \upsilon_M(\lambda) \text{ for } \lambda \in \mathbb{C} - \{0\} \text{ with } \operatorname{Im}\lambda \leq 0, \tag{2.16}$$

where we have set

$$\sigma_M(\lambda) = \sum_{k=1}^{M} \frac{u_0^{(k-1)}(0)}{(i\lambda)^k} \text{ and } \upsilon_M(\lambda) = \frac{1}{(i\lambda)^M} \int_{y=0}^{\infty} e^{-i\lambda y}u_0^{(M)}(y)dy.$$

Thus, for every $M$,

$$\begin{aligned}
\mathbb{I}(x,t) &= \int_{-1/\sqrt{\alpha}}^{1/\sqrt{\alpha}} e^{i\lambda x-\omega(\lambda)t}\hat{u}_0(\lambda)d\lambda + \left(\int_{-\infty}^{-1/\sqrt{\alpha}} + \int_{1/\sqrt{\alpha}}^{\infty}\right) e^{i\lambda x-\omega(\lambda)t}\sigma_M(\lambda)d\lambda + \left(\int_{-\infty}^{-1/\sqrt{\alpha}} + \int_{1/\sqrt{\alpha}}^{\infty}\right) e^{i\lambda x-\omega(\lambda)t}\upsilon_M(\lambda)d\lambda \\
&= \int_{-1/\sqrt{\alpha}}^{1/\sqrt{\alpha}} e^{i\lambda x-\omega(\lambda)t}\hat{u}_0(\lambda)d\lambda + \sum_{k=1}^{M} u_0^{(k-1)}(0)\left(\int_{-\infty}^{-1/\sqrt{\alpha}} + \int_{1/\sqrt{\alpha}}^{\infty}\right) e^{i\lambda x-\omega(\lambda)t}\frac{d\lambda}{(i\lambda)^k}
\end{aligned}$$

$$+\left(\int_{-\infty}^{-1/\sqrt{\alpha}}+\int_{1/\sqrt{\alpha}}^{\infty}\right)e^{i\lambda x-\omega(\lambda)t}(u_0^{(M)})\hat{\ }(\lambda)\frac{d\lambda}{(i\lambda)^M}. \tag{2.17}$$

But in view of (2.15), Cauchy’s theorem and Jordan’s lemma imply that

$$\left(\int_{-\infty}^{-1/\sqrt{\alpha}}+\int_{1/\sqrt{\alpha}}^{\infty}\right)e^{i\lambda x-\omega(\lambda)t}\frac{d\lambda}{(i\lambda)^k}=\int_{\lambda\in\gamma}e^{i\lambda x-\omega(\lambda)t}\frac{d\lambda}{(i\lambda)^k}\ (k\geq 1), \tag{2.18}$$

where $\gamma$ is a simple contour, which starts at the point $\lambda=1/\sqrt{\alpha}$, ends at the point $\lambda=-1/\sqrt{\alpha}$ and lies (except its endpoints) in the domain $\{\operatorname{Im}\lambda>0,|\lambda|>1/\sqrt{\alpha}\}$. (See fig. 3.)

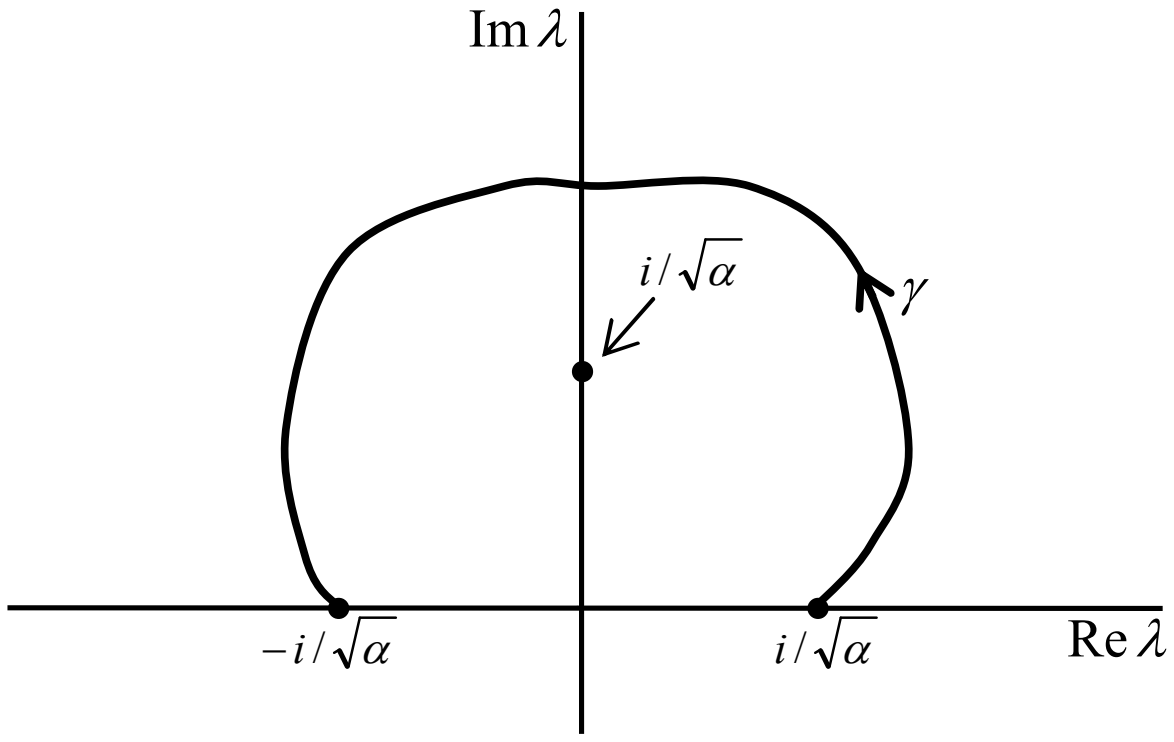

Figure 3 A typical contour $\gamma$

Since (2.17) holds for every $M$, substituting (2.18) in (2.17), we easily obtain that the integral $\mathbb{I}(x,t)$ defines a $C^\infty$ function in $(x,t)\in Q$. Indeed, given $n$ and $m$, for sufficiently large $M$, we have

$$\frac{\partial^{n+m}\mathbb{I}(x,t)}{\partial x^n\partial t^m}=\int_{-1/\sqrt{\alpha}}^{1/\sqrt{\alpha}}(i\lambda)^n(-\omega)^m e^{i\lambda x-\omega t}\hat{u}_0(\lambda)d\lambda$$

$$+\sum_{k=1}^{M}u_0^{(k-1)}(0)\int_{\lambda\in\gamma}(-\omega)^m e^{i\lambda x-\omega t}\frac{d\lambda}{(i\lambda)^{k-n}}+\left(\int_{-\infty}^{-1/\sqrt{\alpha}}+\int_{1/\sqrt{\alpha}}^{\infty}\right)(-\omega)^m e^{i\lambda x-\omega t}(u_0^{(M)})\hat{\ }(\lambda)\frac{d\lambda}{(i\lambda)^{M-n}}. \tag{2.19}$$

***Step 3*** Generalizing (2.16), we see that

$$\hat{f}(\lambda,t)=h_M(\lambda,t)+\frac{1}{(i\lambda)^M}\int_{y=0}^{\infty}e^{-i\lambda y}\frac{\partial^M f(y,t)}{\partial y^M}dy\ \text{ where }\ h_M(\lambda,t)=\sum_{k=1}^{M}\frac{1}{(i\lambda)^k}\left.\frac{\partial^{k-1}f(y,t)}{\partial y^{k-1}}\right|_{y=0}.$$

Therefore,

$$\delta_M(\lambda,t):=\hat{f}(\lambda,t)-h_M(\lambda,t)=\mathrm{O}(1/\lambda^{M+1}),\text{ for }\lambda\to\infty,\text{ with }\operatorname{Im}\lambda\leq 0. \tag{2.20}$$

Thus

$$\tilde{\hat{f}}(\lambda,\omega(\lambda),t)=\int_{\tau=0}^{t}e^{\omega(\lambda)\tau}\delta_M(\lambda,\tau)d\tau+\int_{\tau=0}^{t}e^{\omega(\lambda)\tau}h_M(\lambda,\tau)d\tau=\tilde{\delta}_M(\lambda,\omega(\lambda),t)+\tilde{h}_M(\lambda,\omega(\lambda),t). \tag{2.21}$$

Let us notice that, although (2.21) holds for $\lambda\in\mathbb{C}-\{0\}$ with $\operatorname{Im}\lambda\leq 0$, the last integral in (2.21), i.e. $\tilde{h}_M(\lambda,\omega(\lambda),t)$, is defined for every $\lambda\in\mathbb{C}-\{0\}$.

Computations, similar to the ones in step 2, give that, for $x>0$ and $t>0$,

$$\Phi(x,t)=\int_{-1/\sqrt{\alpha}}^{1/\sqrt{\alpha}}\frac{e^{i\lambda x-\omega(\lambda)t}}{1+\alpha\lambda^2}\tilde{\hat{f}}(\lambda,\omega(\lambda),t)d\lambda+\int_{\gamma}\frac{e^{i\lambda x-\omega(\lambda)t}}{1+\alpha\lambda^2}\tilde{h}_M(\lambda,\omega(\lambda),t)d\lambda$$

$$+\left(\int_{-\infty}^{-1/\sqrt{\alpha}}+\int_{1/\sqrt{\alpha}}^{\infty}\right)\frac{e^{i\lambda x-\omega(\lambda)t}}{1+\alpha\lambda^2}\tilde{\delta}_M(\lambda,\omega(\lambda),t)d\lambda. \tag{2.22}$$

It follows from (2.22) that the function $\Phi(x,t)$ is $C^\infty$ in $(x,t)\in Q$.

Furthermore we observe that the differentiations $\partial^{n+m} / \partial x^n \partial t^m$ can be interchanged with the integrals in the RHS of (2.22), leading to formulas for the derivatives

$$\frac{\partial^{n+m}\Phi(x,t)}{\partial x^n \partial t^m}, \text{ for } x > 0, \ t > 0.$$

***Step 4*** Keeping in mind the results of steps 2 and 3 (concerning the differentiation under the integral sign), and that

$$\left( \frac{\partial}{\partial t} - \alpha \frac{\partial^3}{\partial t \partial x^2} + \beta \frac{\partial}{\partial x} \right) e^{i\lambda x - \omega(\lambda)t} = 0,$$

it is straightforward to see that

$$\left( \frac{\partial}{\partial t} - \alpha \frac{\partial^3}{\partial t \partial x^2} + \beta \frac{\partial}{\partial x} \right) \left[ \mathbb{I}(x,t) - \mathbb{I}_0(x,t) + g_0(0)\varphi(x,t) \right] = 0$$

and

$$\left( \frac{\partial}{\partial t} - \alpha \frac{\partial^3}{\partial t \partial x^2} + \beta \frac{\partial}{\partial x} \right) \left[ \beta \mathbb{G}_0(x,t) + 2\pi e^{-x/\sqrt{\alpha}} g_0(t) \right] = \beta \left( 1 - \alpha \frac{\partial^2}{\partial x^2} \right) \int\limits_{\lambda \in \mathcal{C}} e^{i\lambda x} \frac{1 - \alpha\lambda^2}{(1 + \alpha\lambda^2)^2} g_0(t) d\lambda - \frac{2\pi\beta}{\sqrt{\alpha}} g_0(t) e^{-x/\sqrt{\alpha}}$$

$$= \beta g_0(t) \int\limits_{\lambda \in \mathcal{C}} e^{i\lambda x} \frac{1 - \alpha\lambda^2}{1 + \alpha\lambda^2} d\lambda - \frac{2\pi\beta}{\sqrt{\alpha}} g_0(t) e^{-x/\sqrt{\alpha}} = 0.$$

(The last equation follows from the residue theorem).

Similarly,

$$\left( \frac{\partial}{\partial t} - \alpha \frac{\partial^3}{\partial t \partial x^2} + \beta \frac{\partial}{\partial x} \right) \Phi_0(x,t) = \left( 1 - \alpha \frac{\partial^2}{\partial x^2} \right) \int\limits_{\lambda \in \mathcal{C}} e^{i\lambda x} \frac{1}{1 + \alpha\lambda^2} \hat{f}(1/\alpha\lambda, t) d\lambda = \int\limits_{\lambda \in \mathcal{C}} e^{i\lambda x} \hat{f}(1/\alpha\lambda, t) d\lambda = 0.$$

Therefore, in view of the above computations,

$$\left( \frac{\partial}{\partial t} - \alpha \frac{\partial^3}{\partial t \partial x^2} + \beta \frac{\partial}{\partial x} \right) u(x,t) = \frac{1}{2\pi} \left( 1 - \alpha \frac{\partial^2}{\partial x^2} \right) \int\limits_{\lambda = -\infty}^{\infty} e^{i\lambda x} \frac{1}{1 + \alpha\lambda^2} \hat{f}(\lambda, t) d\lambda = \frac{1}{2\pi} \int\limits_{\lambda = -\infty}^{\infty} e^{i\lambda x} \hat{f}(\lambda, t) d\lambda = f(x,t). \tag{2.23}$$

(The last integral in (2.23) is to be understood in the generalised sense, i.e., as limit of the form $\lim\limits_{\mathrm{A} \to \infty} \int_{\lambda = -\mathrm{A}}^{\mathrm{A}}$. Thus, this is justified, in part, in view of (2.19) and (2.22).)

***Step 5*** *Proof of (2.13)* It is obvious that

$$\lim_{t \to 0^+} \mathbb{G}_0(x,t) = 0, \ \lim_{t \to 0^+} \Phi(x,t) = 0 \text{ and } \lim_{t \to 0^+} \Phi_0(x,t) = 0, \tag{2.24}$$

since

$$\left. \tilde{g}_0(\omega(\lambda), t) \right|_{t=0} = 0, \ \left. \tilde{\hat{f}}(\lambda, \omega(\lambda), t) \right|_{t=0} = 0 \text{ and } \left. \tilde{\hat{f}}(1/(\alpha\lambda), \omega(\lambda), t) \right|_{t=0} = 0.$$

Also

$$\lim_{t \to 0^+} \mathbb{I}_0(x,t) = \int\limits_{\lambda \in \mathcal{C}} e^{i\lambda x} \frac{1}{\alpha\lambda^2} \hat{u}_0(1/(\alpha\lambda)) d\lambda = 0, \tag{2.25}$$

where the last equation follows from Cauchy’s theorem.

On the other hand, in view of (2.17) and (2.18), for $x > 0$ and $t > 0$,

$$\mathbb{I}(x,t) = \int\limits_{-1/\sqrt{\alpha}}^{1/\sqrt{\alpha}} e^{i\lambda x - \omega(\lambda)t} \hat{u}_0(\lambda) d\lambda + u_0(0) \int\limits_{\gamma} e^{i\lambda x - \omega(\lambda)t} \frac{d\lambda}{i\lambda} + \left( \int\limits_{-\infty}^{-1/\sqrt{\alpha}} + \int\limits_{1/\sqrt{\alpha}}^{\infty} \right) e^{i\lambda x - \omega(\lambda)t} (u_0\hat{'})(\lambda) \frac{d\lambda}{i\lambda}. \tag{2.26}$$

Therefore, for $x > 0$,

$$\lim_{t \to 0^+} \mathbb{I}(x,t) = \int\limits_{-1/\sqrt{\alpha}}^{1/\sqrt{\alpha}} e^{i\lambda x} \hat{u}_0(\lambda) d\lambda + u_0(0) \int\limits_{\gamma} e^{i\lambda x} \frac{d\lambda}{i\lambda} + \left( \int\limits_{-\infty}^{-1/\sqrt{\alpha}} + \int\limits_{1/\sqrt{\alpha}}^{\infty} \right) e^{i\lambda x} (u_0\hat{'})(\lambda) \frac{d\lambda}{i\lambda}$$

$$= \int\limits_{-1/\sqrt{\alpha}}^{1/\sqrt{\alpha}} e^{i\lambda x} \hat{u}_0(\lambda) d\lambda + u_0(0) \left( \int\limits_{-\infty}^{-1/\sqrt{\alpha}} + \int\limits_{1/\sqrt{\alpha}}^{\infty} \right) e^{i\lambda x} \frac{d\lambda}{i\lambda} + \left( \int\limits_{-\infty}^{-1/\sqrt{\alpha}} + \int\limits_{1/\sqrt{\alpha}}^{\infty} \right) e^{i\lambda x} (u_0\hat{'})(\lambda) \frac{d\lambda}{i\lambda}$$

$$= \int\limits_{-\infty}^{\infty} e^{i\lambda x} \hat{u}_0(\lambda) d\lambda = 2\pi u_0(x). \tag{2.27}$$

Finally, in view of (2.11),

$$\lim_{t\to 0^+} \varphi(x,t) = -2\pi e^{-x/\sqrt{\alpha}}, \textit{ hence } \lim_{t\to 0^+}\left[ e^{-x/\sqrt{\alpha}} g_0(t) + \frac{1}{2\pi} g_0(0)\varphi(x,t)\right] = 0. \tag{2.28}$$

Now, (2.13) follows easily from (2.24), (2.25), (2.27) and (2.28).

***Step 6*** *Proof of (2.14)* First we show that, for fixed $t > 0$,

$$\lim_{x\to 0^+}\left[\mathbb{I}(x,t) - \mathbb{I}_0(x,t) + g_0(0)\varphi(x,t)\right] = 2\pi[u_0(0) - g_0(0)], \tag{2.29}$$

$$\lim_{x\to 0^+} \mathbb{G}_0(x,t) = 0 \tag{2.30}$$

and

$$\lim_{x\to 0^+}\left[\Phi(x,t) - \Phi_0(x,t)\right] = 0. \tag{2.31}$$

To prove (2.29), we set $\mu = 1/(\alpha\lambda)$ and we obtain

$$\lim_{x\to 0^+} \mathbb{I}_0(x,t) = \int\limits_{\lambda\in\mathcal{C}} e^{-\omega(\lambda)t} \frac{1}{\alpha\lambda^2} \hat{u}_0(1/(\alpha\lambda))d\lambda = -\int\limits_{\mu\in\mathcal{C}^*} e^{-\omega(\mu)t}\hat{u}_0(\mu)d\mu, \tag{2.32}$$

where $\mathcal{C}^*$ is any simple closed curve, sufficiently small, surrounding the point $\mu = -i/\sqrt{\alpha}$, lying in the half-plane $\{\mu\in\mathbb{C}:\ \operatorname{Im}\mu < 0\}$ and oriented counterclockwise. (See fig. 4.)

Now, it follows from (2.26) that

$$\lim_{x\to 0^+} \mathbb{I}(x,t) = \int\limits_{-1/\sqrt{\alpha}}^{1/\sqrt{\alpha}} e^{-\omega(\lambda)t}\hat{u}_0(\lambda)d\lambda + u_0(0)\int\limits_{\gamma} e^{-\omega(\lambda)t}\frac{d\lambda}{i\lambda} + \left(\int\limits_{-\infty}^{-1/\sqrt{\alpha}} + \int\limits_{1/\sqrt{\alpha}}^{\infty}\right) e^{-\omega(\lambda)t}\frac{(u_0\text{'}\hat{)}(\lambda)}{i\lambda}d\lambda. \tag{2.33}$$

Similarly,

$$\int\limits_{\mu\in\mathcal{C}^*} e^{-\omega(\mu)t}\hat{u}_0(\mu)d\mu = -\int\limits_{-1/\sqrt{\alpha}}^{1/\sqrt{\alpha}} e^{-\omega(\mu)t}\hat{u}_0(\mu)d\mu + u_0(0)\int\limits_{\gamma^*} e^{-\omega(\mu)t}\frac{d\mu}{i\mu} - \left(\int\limits_{-\infty}^{-1/\sqrt{\alpha}} + \int\limits_{1/\sqrt{\alpha}}^{\infty}\right) e^{-\omega(\mu)t}\frac{(u_0\text{'}\hat{)}(\mu)}{i\mu}d\mu, \tag{2.34}$$

where $\gamma^*$ is a simple contour, which starts at the point $\lambda = -1/\sqrt{\alpha}$, ends at the point $\lambda = 1/\sqrt{\alpha}$ and lies (except its endpoints) in the domain $\{\operatorname{Im}\lambda < 0, |\lambda| > 1/\sqrt{\alpha}\}$. (See fig. 5.)

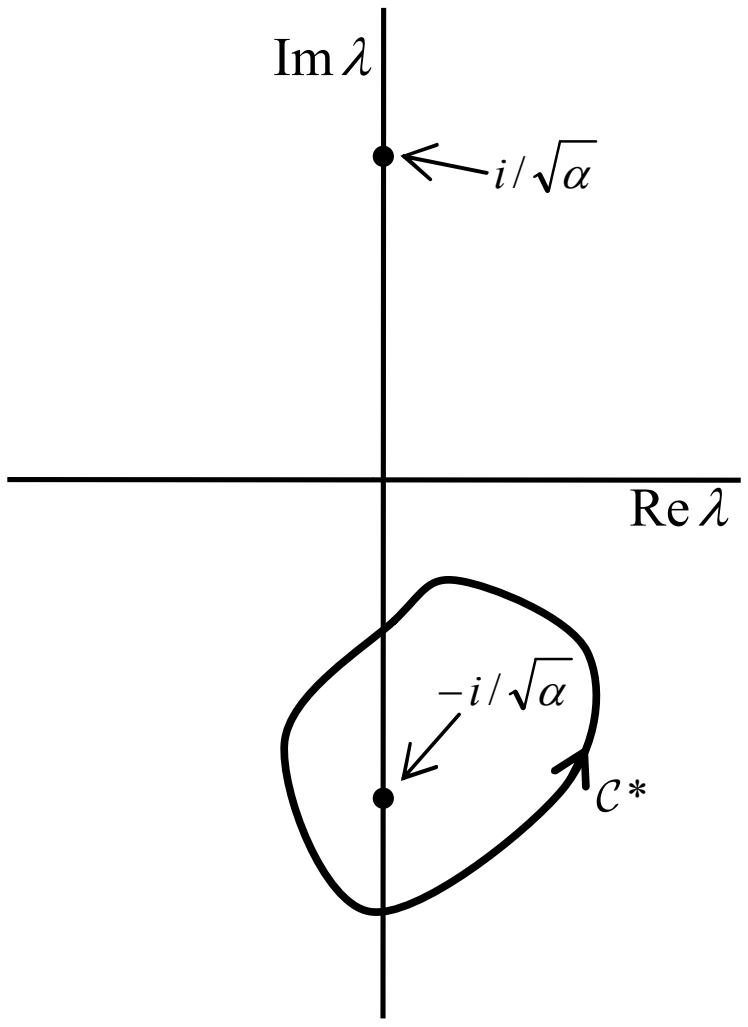

Figure 4 A typical contour $\mathcal{C}^*$

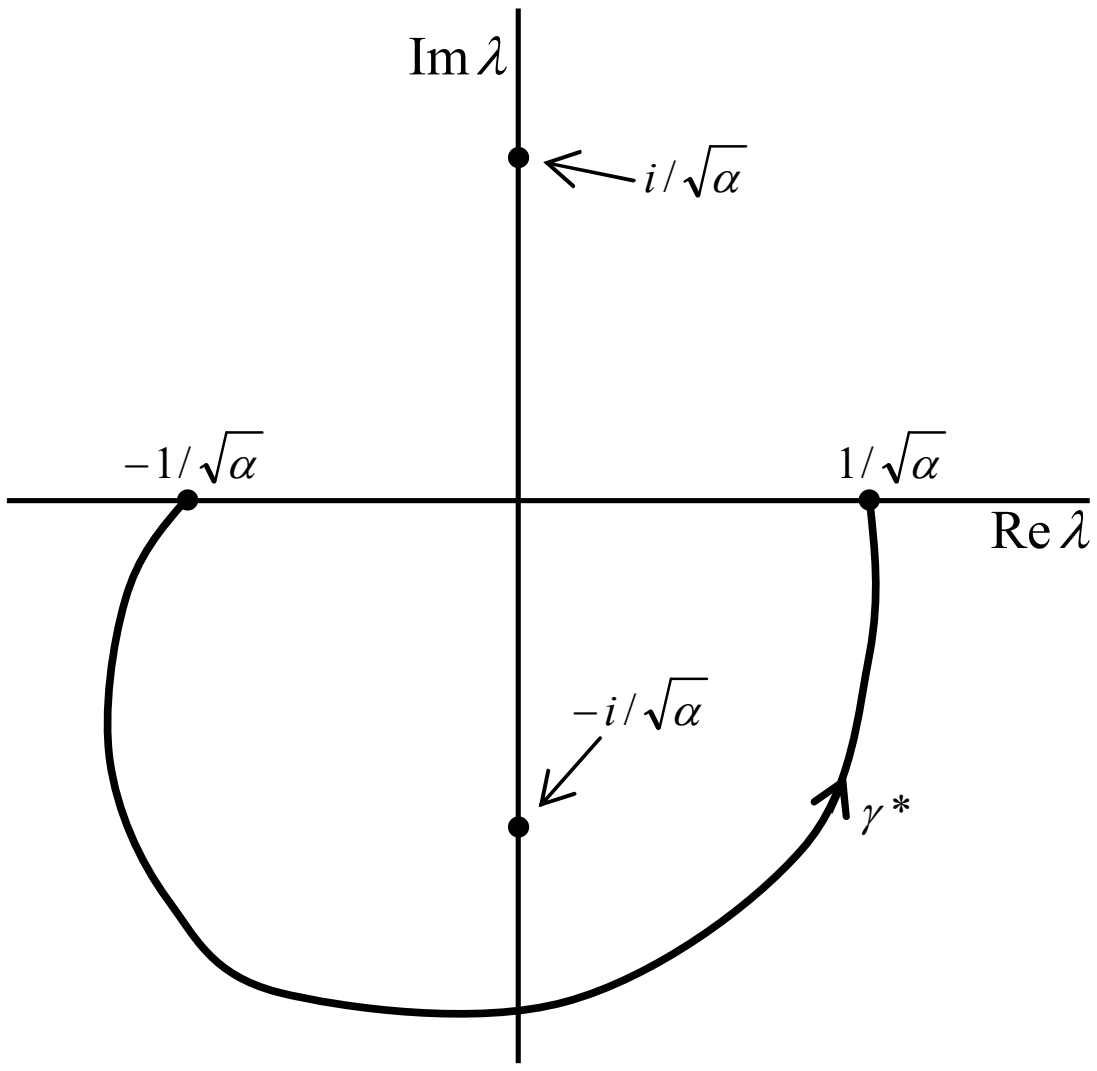

Figure 5 A typical contour $\gamma^*$

Thus, (2.32), (2.33) and (2.34) imply that

$$\begin{aligned}\lim_{x\to 0^+}\left[\mathbb{I}(x,t) - \mathbb{I}_0(x,t) + g_0(0)\varphi(x,t)\right] &= u_0(0)\int\limits_{\gamma} e^{-\omega(\lambda)t}\frac{d\lambda}{i\lambda} + u_0(0)\int\limits_{\gamma^*} e^{-\omega(\mu)t}\frac{d\mu}{i\mu} - g_0(0)i\int\limits_{\mathcal{C}}\frac{e^{-\omega(\lambda)t}(1-\alpha\lambda^2)d\lambda}{\lambda(1+\alpha\lambda^2)} \\ &= u_0(0)\chi_1(t) - g_0(0)\chi_2(t),\end{aligned} \tag{2.35}$$

where we have set

$$\chi_1(t) := \int\limits_{\gamma+\gamma^*} e^{-\omega(\lambda)t} \frac{d\lambda}{i\lambda} \text{ and } \chi_2(t) := i\int\limits_{\mathcal{C}} \frac{e^{-\omega(\lambda)t}(1-\alpha\lambda^2)d\lambda}{\lambda(1+\alpha\lambda^2)}.$$

We claim that

$$\frac{d\chi_1(t)}{dt} = -\beta \int\limits_{\gamma+\gamma^*} e^{-\omega(\lambda)t} \frac{i\lambda}{1+\alpha\lambda^2} \frac{d\lambda}{i\lambda} = 0, \text{ for every } t > 0, \tag{2.36}$$

and

$$\frac{d\chi_2(t)}{dt} = \beta \int\limits_{\mathcal{C}} \frac{e^{-\omega(\lambda)t}(1-\alpha\lambda^2)d\lambda}{(1+\alpha\lambda^2)^2} = 0, \text{ for every } t > 0. \tag{2.37}$$

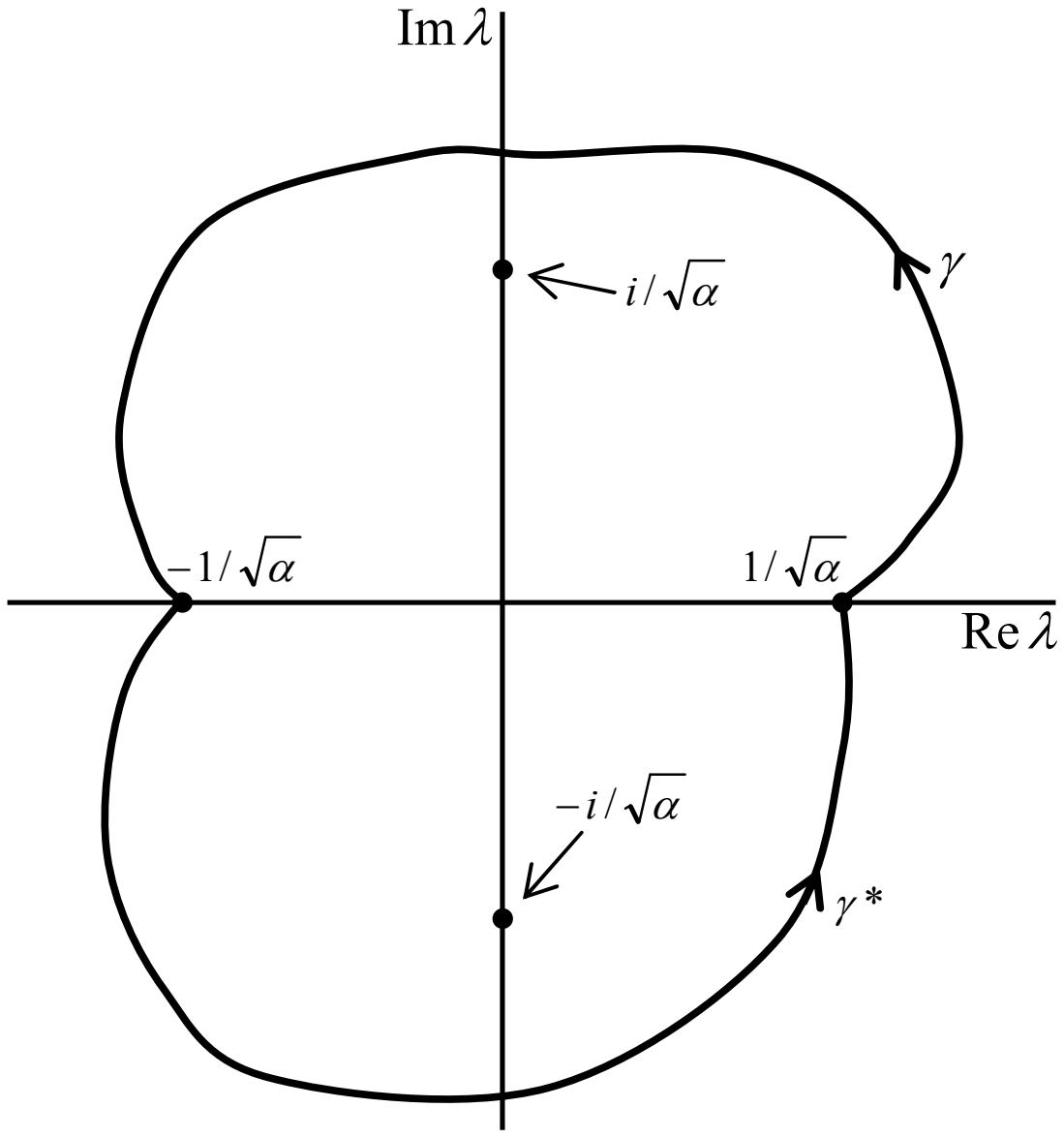

Figure 6 The contour $\gamma + \gamma^*$

Indeed, (2.36) follows from the fact that

$$\int\limits_{\gamma+\gamma^*} e^{-\omega(\lambda)t} \frac{d\lambda}{1+\alpha\lambda^2} = \sum_{N=0}^{\infty} \frac{1}{N!} \int\limits_{\gamma+\gamma^*} \frac{(-\beta i\lambda t)^N}{(1+\alpha\lambda^2)^{N+1}} d\lambda,$$

while (2.37) follows from the fact that

$$\int\limits_{\mathcal{C}} \frac{e^{-\omega(\lambda)t}(1-\alpha\lambda^2)d\lambda}{(1+\alpha\lambda^2)^2} = -\frac{1}{i\beta t} \int\limits_{\mathcal{C}} \frac{d}{d\lambda}[e^{-\omega(\lambda)t}]d\lambda.$$

Thus, in view of (2.36) and (2.37),

$$\chi_1(t) \equiv \chi_1(0) = \int\limits_{\gamma+\gamma^*} \frac{d\lambda}{i\lambda} = 2\pi \text{ and } \chi_2(t) \equiv \chi_2(0) = i\int\limits_{\mathcal{C}} \frac{1-\alpha\lambda^2}{\lambda(1+\alpha\lambda^2)} d\lambda = 2\pi. \tag{2.38}$$

Now (2.29) follows from (2.35) and (2.38).

To prove (2.30), we write the limit as follows:

$$\begin{aligned}
\int\limits_{\lambda\in\mathcal{C}} e^{-\omega(\lambda)t} \frac{1-\alpha\lambda^2}{(1+\alpha\lambda^2)^2} \tilde{g}_0(\omega(\lambda),t)d\lambda &= \int\limits_{\lambda=-\infty}^{\infty} e^{-\omega(\lambda)t} \frac{1-\alpha\lambda^2}{(1+\alpha\lambda^2)^2} \tilde{g}_0(\omega(\lambda),t)d\lambda \\
&= \int\limits_{\lambda=-\infty}^{-1/\sqrt{\alpha}} e^{-\omega(\lambda)t} \frac{1-\alpha\lambda^2}{(1+\alpha\lambda^2)^2} \tilde{g}_0(\omega(\lambda),t)d\lambda + \int\limits_{\lambda=-1/\sqrt{\alpha}}^{1/\sqrt{\alpha}} e^{-\omega(\lambda)t} \frac{1-\alpha\lambda^2}{(1+\alpha\lambda^2)^2} \tilde{g}_0(\omega(\lambda),t)d\lambda \\
&\quad + \int\limits_{\lambda=1/\sqrt{\alpha}}^{\infty} e^{-\omega(\lambda)t} \frac{1-\alpha\lambda^2}{(1+\alpha\lambda^2)^2} \tilde{g}_0(\omega(\lambda),t)d\lambda,
\end{aligned} \tag{2.39}$$

where we used Cauchy’s theorem and Jordan’s lemma.

Setting

$$\mu = \frac{\lambda}{1+\alpha\lambda^2}, \text{ with } d\mu = \frac{1-\alpha\lambda^2}{(1+\alpha\lambda^2)^2} d\lambda,$$

we obtain

$$\int_{\lambda=-\infty}^{-1/\sqrt{\alpha}} e^{-\omega(\lambda)t} \frac{1-\alpha\lambda^2}{(1+\alpha\lambda^2)^2} \tilde{g}_0(\omega(\lambda),t)d\lambda = - \int_{\mu=-1/(2\sqrt{\alpha})}^{0} e^{-i\beta\mu t} \left( \int_{\tau=0}^{t} e^{i\beta\mu\tau} g_0(\tau)d\tau \right) d\mu,$$

$$\int_{\lambda=-1/\sqrt{\alpha}}^{1/\sqrt{\alpha}} e^{-\omega(\lambda)t} \frac{1-\alpha\lambda^2}{(1+\alpha\lambda^2)^2} \tilde{g}_0(\omega(\lambda),t)d\lambda = \int_{\mu=-1/(2\sqrt{\alpha})}^{1/(2\sqrt{\alpha})} e^{-i\beta\mu t} \left( \int_{\tau=0}^{t} e^{i\beta\mu\tau} g_0(\tau)d\tau \right) d\mu,$$

$$\int_{\lambda=1/\sqrt{\alpha}}^{\infty} e^{-\omega(\lambda)t} \frac{1-\alpha\lambda^2}{(1+\alpha\lambda^2)^2} \tilde{g}_0(\omega(\lambda),t)d\lambda = - \int_{\mu=0}^{1/(2\sqrt{\alpha})} e^{-i\beta\mu t} \left( \int_{\tau=0}^{t} e^{i\beta\mu\tau} g_0(\tau)d\tau \right) d\mu,$$

and, therefore, (2.39) gives (2.30).

The limit in (2.31) is equal to

$$\int_{\lambda=-\infty}^{\infty} e^{-\omega(\lambda)t} \frac{1}{1+\alpha\lambda^2} \tilde{\hat{f}}(\lambda,\omega(\lambda),t)d\lambda - \int_{\lambda\in\mathcal{C}} e^{-\omega(\lambda)t} \frac{1}{1+\alpha\lambda^2} \tilde{\hat{f}}(1/(\alpha\lambda),\omega(\lambda),t)d\lambda. \tag{2.40}$$

Setting $\mu = 1/(\alpha\lambda)$, the second integral in (2.40) becomes

$$- \int_{\mu\in\mathcal{C}*} e^{-\omega(\mu)t} \frac{1}{1+\alpha\mu^2} \tilde{\hat{f}}(\mu,\omega(\mu),t)d\mu = -2\pi i Res\left( e^{-\omega(\mu)t} \frac{1}{1+\alpha\mu^2} \tilde{\hat{f}}(\mu,\omega(\mu),t), -i/\sqrt{\alpha} \right).$$

On the other hand, by Cauchy’s theorem and Jordan’s lemma in the half-plane $\{\lambda\in\mathbb{C}: \operatorname{Im}\lambda \le 0\}$,

$$\int_{\lambda=-\infty}^{\infty} e^{-\omega(\lambda)t} \frac{1}{1+\alpha\lambda^2} \tilde{\hat{f}}(\lambda,\omega(\lambda),t)d\lambda = -2\pi i Res\left( e^{-\omega(\lambda)t} \frac{1}{1+\alpha\lambda^2} \tilde{\hat{f}}(\lambda,\omega(\lambda),t), -i/\sqrt{\alpha} \right).$$

Therefore, the difference (2.40) is zero, and (2.31) follows.

Finally, it is easy to see that the convergence in (2.29), (2.30) and (2.31) is uniform for $0 < t \le T$.

**Theorem 2.2** *Assuming that the data* $u_0(x)$, $g_0(t)$ *and* $f(x,t)$ *satisfy (1.1), and that, in addition,* $u_0(0) = g_0(0)$, *the function* $u(x,t)$, *defined for* $(x,t)\in Q$, *by (2.12), satisfies the following:*

$1^{st}$ *The limits*

$$U_{n,m}(t) := \lim_{x\to 0^+} \frac{\partial^{n+m}u(x,t)}{\partial x^n \partial t^m}, \ n,m = 0,1,2,...,$$

*exist and are uniform for* $0 < t \le T$. *Moreover the functions* $U_{n,m}(t)$ *are* $C^\infty$ *for* $t\in(0,\infty)$.

$2^{nd}$ *The limits*

$$V_{n,m}(x) := \lim_{t\to 0^+} \frac{\partial^{n+m}u(x,t)}{\partial x^n \partial t^m}, \ n = 0,1,2,...,$$

*exist and are uniform for* $x > 0$. *Moreover the functions* $V_{n,m}(x)$ *are* $C^\infty$ *for* $x\in(0,\infty)$.

$3^{rd}$ *The function* $u(x,t)$, *extended to* $\overline{Q} - \{(0,0)\}$ *by setting*

$$u*(x,0) := u_0(x) \text{ for } x > 0 \text{ and } u*(0,t) := g_0(t) \text{ for } t > 0,$$

*is* $C^\infty$ *(in* $\overline{Q} - \{(0,0)\}$*).*

$4^{th}$ *The limit* $\lim\limits_{t\to 0^+} \dfrac{\partial^n u(x,t)}{\partial x^n} = \dfrac{d^n u_0(x)}{dx^n}$ *uniformly for* $x > 0$.

$5^{th}$ *The limit* $\lim\limits_{x\to 0^+} \dfrac{\partial^m u(x,t)}{\partial t^m} = \dfrac{d^m g_0(t)}{dt^m}$ *uniformly for* $0 < t \le T$.

$6^{th}$ *The limits*

$$C_{n,m} := \lim_{\substack{(x,t)\to(0,0) \\ (x,t)\in\overline{Q}-\{(0,0)\}}} \frac{\partial^{n+m}u*(x,t)}{\partial x^n \partial t^m}, \ n,m = 0,1,2,...,$$

*exist. Also* $C_{n,0} = u_0^{(n)}(0)$ *and* $C_{0,m} = g_0^{(m)}(0)$.

**Proof** The $1^{\text{st}}$ and $2^{\text{nd}}$ assertions follow from the results of steps 2 and 3, and in particular from the formulas (2.19) and (2.22).

Also, since the limits which define the functions $U_{n,m}(t)$ and $V_{n,m}(x)$ are uniform in $x$ and $t$, respectively, the $3^{\text{rd}}$ assertion follows, also in view of Theorem 2.1, and, in particular, from the formulas (2.13) and (2.14), given the assumption $u_0(0) = g_0(0)$.

The $4^{\text{th}}$ and $5^{\text{th}}$ assertions follow from the $3^{\text{rd}}$ conclusion.

Finally, the $6^{\text{th}}$ assertion follows from formulas (2.19) and (2.22), in combination with the $4^{\text{th}}$ and $5^{\text{th}}$ conclusions.

**Theorem 2.3** *Assuming that the data* $u_0(x)$, $g_0(t)$ *and* $f(x,t)$ *satisfy (1.1), the function* $u(x,t)$, *defined for* $(x,t) \in Q$, *by (2.12), satisfies the following: For* $T > 0$,

$$\lim_{x \to +\infty} \left( x^{\ell} \frac{\partial^{n+m} u(x,t)}{\partial x^n \partial t^m} \right) = 0, \tag{2.41}$$

*for nonnegative integers* $n$, $m$ *and* $\ell$, *uniformly for* $0 < t \leq T$.

***Step 1*** We claim that

$$\lim_{x \to +\infty} \frac{\partial^n u(x,t)}{\partial x^n} = 0. \tag{2.42}$$

First, we show that

$$\lim_{x \to \infty} \frac{\partial^n}{\partial x^n} \left[ \int_{\lambda=-\infty}^{\infty} e^{i\lambda x - \omega(\lambda)t} \hat{u}_0(\lambda) d\lambda \right] = 0. \tag{2.43}$$

In view of (2.19), it suffices to show that

$$\lim_{x \to \infty} \int_{-1/\sqrt{\alpha}}^{1/\sqrt{\alpha}} \lambda^n e^{i\lambda x - \omega t} \hat{u}_0(\lambda) d\lambda = 0 \tag{2.44}$$

$$\lim_{x \to \infty} \left( \int_{-\infty}^{-1/\sqrt{\alpha}} + \int_{1/\sqrt{\alpha}}^{\infty} \right) e^{i\lambda x - \omega t} (u_0^{(M)})\hat{\,}(\lambda) \frac{d\lambda}{(i\lambda)^{M-n}} = 0 \tag{2.45}$$

$$\lim_{x \to \infty} \int_{\lambda \in \gamma} e^{i\lambda x - \omega t} \frac{d\lambda}{(i\lambda)^{k-n}} = 0. \tag{2.46}$$

Equations (2.44) and (2.45) follow from the Riemann-Lebesgue lemma (choosing $M$ sufficiently large). To prove (2.46), it suffices to choose $\gamma$ to be the polygonal line

$$\gamma_0 := [1/\sqrt{\alpha}, (1+2i)/\sqrt{\alpha}] + [(1+2i)/\sqrt{\alpha}, (-1+2i)/\sqrt{\alpha}] + [(-1+2i)/\sqrt{\alpha}, -1/\sqrt{\alpha}]$$

(see fig. 7), and work with the integrals, taken on the four line segments, separately.

Next, choosing $\mathcal{C}$ to be the polygonal line

$$\mathcal{C}_0 := [-\tfrac{1}{\sqrt{\alpha}} + \tfrac{i}{2\sqrt{\alpha}}, \tfrac{1}{\sqrt{\alpha}} + \tfrac{i}{2\sqrt{\alpha}}] + [\tfrac{1}{\sqrt{\alpha}} + \tfrac{i}{2\sqrt{\alpha}}, \tfrac{1}{\sqrt{\alpha}} + \tfrac{2i}{\sqrt{\alpha}}] + [\tfrac{1}{\sqrt{\alpha}} + \tfrac{2i}{\sqrt{\alpha}}, -\tfrac{1}{\sqrt{\alpha}} + \tfrac{2i}{\sqrt{\alpha}}] + [-\tfrac{1}{\sqrt{\alpha}} + \tfrac{2i}{\sqrt{\alpha}}, -\tfrac{1}{\sqrt{\alpha}} + \tfrac{i}{2\sqrt{\alpha}}]$$

(see fig. 8), we easily see that

$$\lim_{x \to \infty} \int_{\lambda \in \mathcal{C}} \lambda^n e^{i\lambda x - \omega(\lambda)t} \frac{1-\lambda^2}{(1+\lambda^2)^2} \tilde{g}_0(\omega(\lambda), t) d\lambda = 0 \text{ and } \lim_{x \to \infty} \int_{\lambda \in \mathcal{C}} \lambda^n e^{i\lambda x - \omega(\lambda)t} \frac{1}{\lambda^2} \hat{u}_0(1/\lambda) d\lambda = 0. \tag{2.47}$$

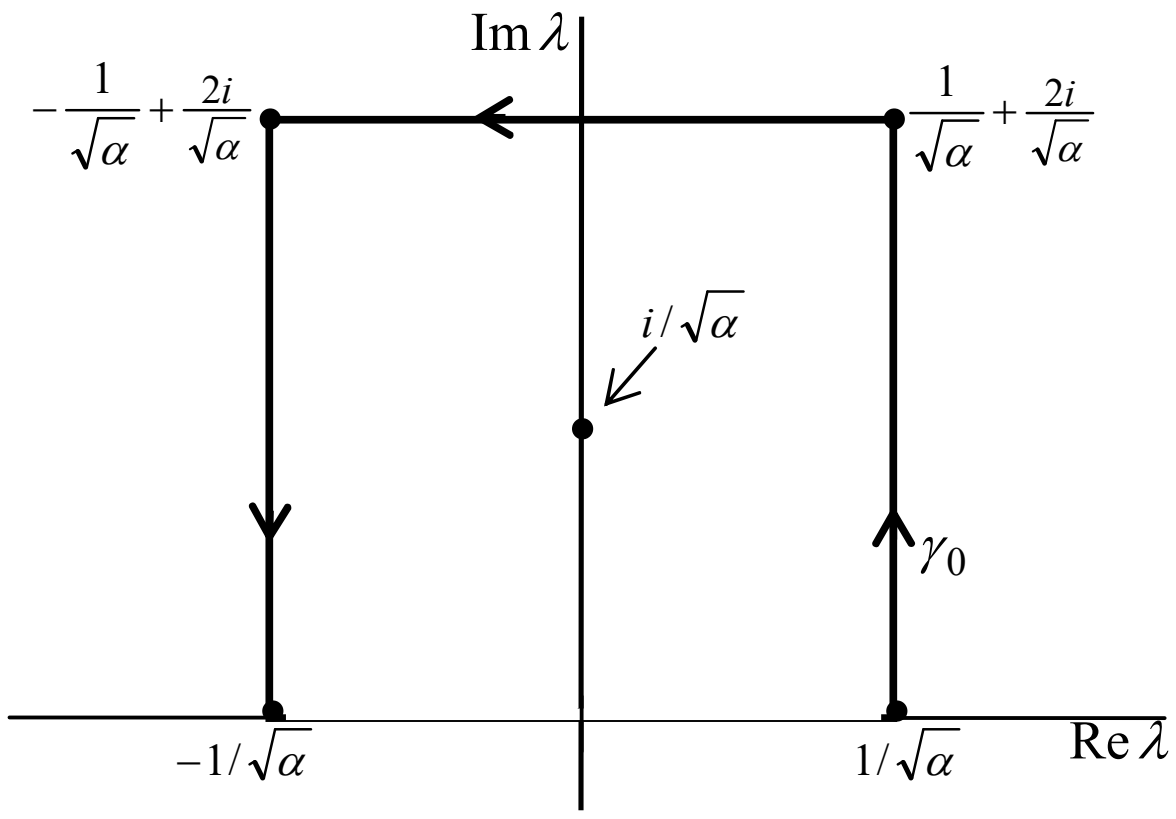

Fig. 7 The contour $\gamma_0$

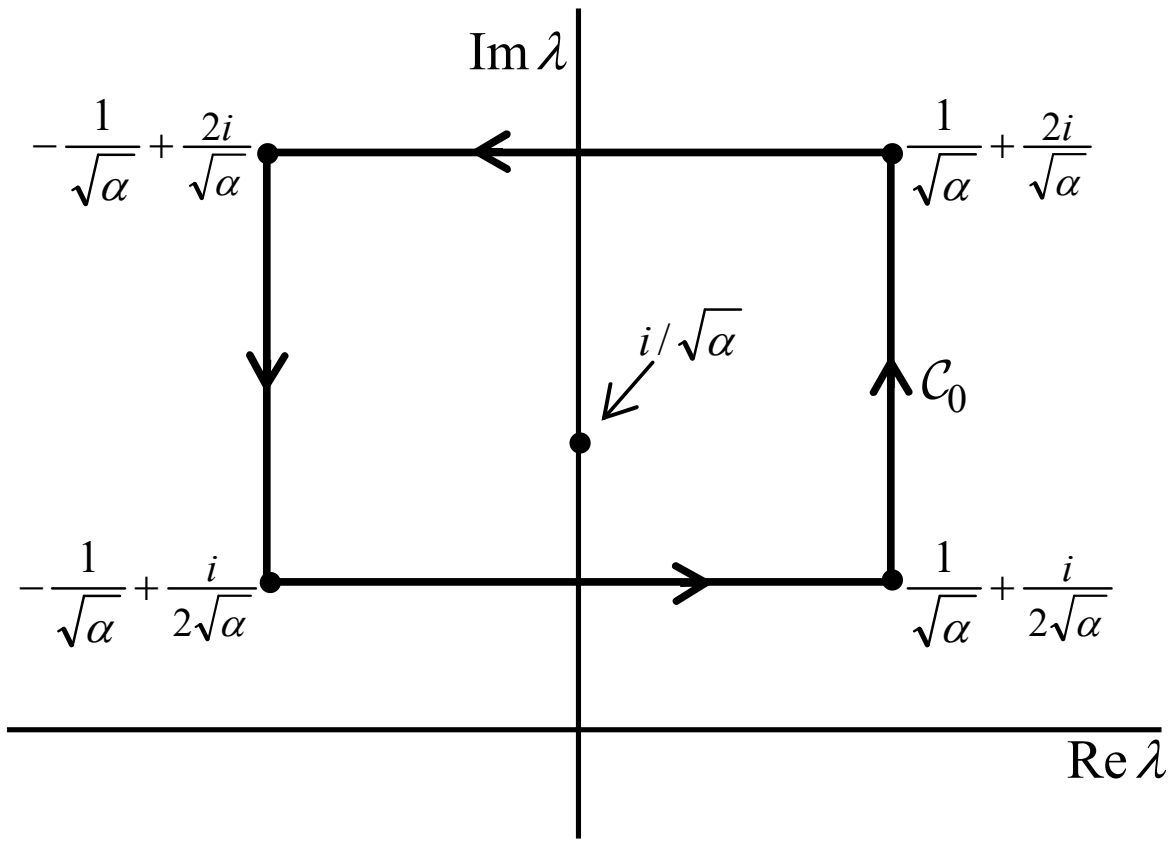

Fig. 8 The contour $\mathcal{C}_0$

Also

$$\lim_{x\to\infty}\frac{\partial^n}{\partial x^n}\left[\int_{\lambda=-\infty}^{\infty} e^{i\lambda x-\omega(\lambda)t}\frac{1}{1+\lambda^2}\tilde{\hat{f}}(\lambda,\omega(\lambda),t)d\lambda\right]=0 \tag{2.48}$$

and

$$\lim_{x\to\infty}\frac{\partial^n}{\partial x^n}\left[\int_{\lambda\in\mathcal{C}} e^{i\lambda x-\omega(\lambda)t}\frac{1}{1+\lambda^2}\tilde{\hat{f}}(1/\lambda,\omega(\lambda),t)d\lambda\right]=0. \tag{2.49}$$

Indeed, in view of (2.22), the proof of (2.48) is similar to the proof of (2.43). The proof of (2.49) is similar to the proof of the second formula in (2.47).

Thus, (2.43), (2.47), (2.48) and (2.49) imply (2.42).

***Step 2*** We claim that

$$\lim_{x\to+\infty}\left[x\frac{\partial^n u(x,t)}{\partial x^n}\right]=0. \tag{2.50}$$

First we show that

$$\lim_{x\to\infty}\left\{x\frac{\partial^n}{\partial x^n}\left[\int_{\lambda=-\infty}^{\infty} e^{i\lambda x-\omega(\lambda)t}\hat{u}_0(\lambda)d\lambda\right]\right\}=0. \tag{2.51}$$

Indeed, in view of (2.19),

$$\begin{aligned} ix\frac{\partial^n}{\partial x^n}&\left[\int_{\lambda=-\infty}^{\infty} e^{i\lambda x-\omega(\lambda)t}\hat{u}_0(\lambda)d\lambda\right]=\int_{-1/\sqrt{\alpha}}^{1/\sqrt{\alpha}}[\partial(e^{i\lambda x})/\partial\lambda](i\lambda)^n e^{-\omega t}\hat{u}_0(\lambda)d\lambda \\ &+\int_{\lambda\in\gamma}[\partial(e^{i\lambda x})/\partial\lambda](i\lambda)^n e^{-\omega t}\sigma_M(\lambda)d\lambda+\left(\int_{-\infty}^{-1/\sqrt{\alpha}}+\int_{1/\sqrt{\alpha}}^{\infty}\right)[\partial(e^{i\lambda x})/\partial\lambda](i\lambda)^n e^{-\omega t}[\hat{u}_0-\sigma_M](\lambda)d\lambda. \end{aligned} \tag{2.52}$$

Integrating by parts in the integrals of the RHS of (2.52), we obtain

$$\begin{aligned} ix\frac{\partial^n}{\partial x^n}&\left[\int_{\lambda=-\infty}^{\infty} e^{i\lambda x-\omega(\lambda)t}\hat{u}_0(\lambda)d\lambda\right]=-\int_{-1/\sqrt{\alpha}}^{1/\sqrt{\alpha}}e^{i\lambda x}\frac{d}{d\lambda}[(i\lambda)^n e^{-\omega t}\hat{u}_0(\lambda)]d\lambda \\ &-\int_{\lambda\in\gamma}e^{i\lambda x}\frac{d}{d\lambda}[(i\lambda)^n e^{-\omega t}\sigma_M(\lambda)]d\lambda-\left(\int_{-\infty}^{-1/\sqrt{\alpha}}+\int_{1/\sqrt{\alpha}}^{\infty}\right)[e^{i\lambda x}\frac{d}{d\lambda}\{[(i\lambda)^n e^{-\omega t}[\hat{u}_0-\sigma_M](\lambda)\}d\lambda, \end{aligned} \tag{2.53}$$

since the “intermediate boundary terms”, which appear in the integration by parts processes, cancel out pairwise.

By computations similar to the ones in step 1, the RHS of (2.53) tends to zero as $x\to\infty$, and this proves (2.51).

The remaining terms in $u(x,t)$ can be treated in a similar way, and this will lead to a proof of (2.50).

***Step 3*** *Proof of (2.41)* Working as in step 2, we show that, more generally,

$$\lim_{x\to+\infty}\left[x^{\ell}\,\frac{\partial^n u(x,t)}{\partial x^n}\right]=0.$$

Now the proof of (2.41) can easily be completed.

Having established the boundary behavior of the solution as this is described in Theorem 2.2 and its behavior as $x\to\infty$, described in Theorem 2.3, we can prove the following uniqueness theorem.

**Theorem 2.4** *With the assumptions as in Theorem 2.2, the solution $u$ of (2.1) is unique in the following sense: If $v$ is $C^3$ in $\overline{Q}-\{(0,0\}$, $v(x,t)$ satisfies (2.1), vanishes at x-infinity and, for every $T>0$, there exists a positive function $M_T(x)$ such that $\int\limits_0^\infty M_T(x)dx<+\infty$ and, for $0<t\leq T$,*

$$|v(x,t)|^2\leq M_T(x),\ |v_x(x,t)|^2\leq M_T(x),\ |v_t(x,t)|^2\leq M_T(x),\ |v_{xt}(x,t)|^2\leq M_T(x)\ (x>0), \tag{2.54}$$

*then $v\equiv u$, where $u$ is the solution given (2.12).*

**Proof** By Theorems 2.1, 2.3 and 2.4, and the assumptions on $v$, the difference

$$w(x,t):=v(x,t)-u(x,t)$$

satisfies the following:

$$w(x,0)=0 \text{ for } x>0,\ w_x(x,0)=0 \text{ for } x>0,\ w(0,t)=0 \text{ for } t>0,\ w_t-w_{xxt}+w_x=0,$$

and (2.54) holds with $u$ replaced by $v$ (by taking $M_T$ larger – if necessary).

(This last conclusion follows from the fact that the function $u$ is rapidly decreasing as $x\to\infty$, uniformly for $0<t\leq T$, by Theorem 2.3 and that $u$ and its derivatives are bounded near the point $(0,0)$, by Theorem 2.2.)

Therefore, the functions $ww_t$, $ww_{xxt}$ and $ww_x$ are absolutely integrable, with respect to $x$, in $[0,+\infty)$, and, for fixed $t>0$, by Lebesgue’s dominated convergence theorem, we obtain that

$$\int\limits_{x=0}^{\infty}(ww_t-ww_{xxt}+ww_x)dx=0\ \Rightarrow\ \frac{d}{dt}\left(\int\limits_{x=0}^{\infty}\tfrac12 w^2dx\right)-[ww_{xt}]\Big|_{x=0}^{\infty}+\int\limits_{x=0}^{\infty}w_xw_{xt}dx+[\tfrac12 w^2]\Big|_{x=0}^{\infty}=0$$

$$\Rightarrow\ \frac{d}{dt}\left(\int\limits_{x=0}^{\infty}\tfrac12(w^2+w_x^2)dx\right)+w(0,t)w_{xt}(0,t)-\tfrac12 w^2(0,t)=0$$

$$\Rightarrow\ \frac{d}{dt}\left(\int\limits_{x=0}^{\infty}\tfrac12(w^2+w_x^2)dx\right)=0\ \Rightarrow\ \int\limits_{x=0}^{\infty}[w^2(x,t)+w_x^2(x,t)]dx=constant.$$

Since the last equation holds for $t>0$, letting $t\to0^+$, we obtain

$$constant=\int\limits_{x=0}^{\infty}[w^2(x,0)+w_x^2(x,0)]dx=0.$$

Thus,

$$\int\limits_{x=0}^{\infty}[w^2(x,t)+w_x^2(x,t)]dx=0\ (\text{for } t>0)\ \Rightarrow\ w(x,t)\equiv0.$$

## 3. The Neumann problem

**1. *Problem*** *Given $u_0(x)$, $g_1(t)$ and $f(x,t)$, solve*

$$\begin{cases}\partial_t u-\alpha\partial^3_{xxt}u+\beta\partial_x u=f,\ (x,t)\in Q:=\mathbb{R}^+\times\mathbb{R}^+\\ u(x,0)=u_0(x),\ x\in\mathbb{R}^+\\ u_x(0,t)=g_1(t),\ t\in\mathbb{R}^+,\end{cases} \tag{3.1}$$

*for* $u = u(x,t)$.

**2. *Derivation of the solution*** Substituting $(g_1{}'\tilde{)}(\omega,t) = e^{\omega t} g_1(t) - g_1(0) - \omega \tilde{g}_1(\omega,t)$ in (2.4), we obtain, for $\operatorname{Im}\lambda \le 0$,

$$
\begin{aligned}
\hat{u}(\lambda,t) = {} & \hat{u}_0(\lambda)e^{-\omega t} + \frac{\beta}{(1+\alpha\lambda^2)^2} e^{-\omega t}\tilde{g}_0(\omega,t) - \frac{i\alpha\lambda}{1+\alpha\lambda^2} g_0(t) + \frac{i\alpha\lambda e^{-\omega t}}{1+\alpha\lambda^2} g_0(0) \\
& + \frac{i\alpha\beta\lambda e^{-\omega t}}{(1+\alpha\lambda^2)^2}\tilde{g}_1(\omega,t) - \frac{\alpha}{1+\alpha\lambda^2} g_1(t) + \frac{\alpha e^{-\omega t}}{1+\alpha\lambda^2} g_1(0) + \frac{e^{-\omega t}\tilde{\hat{f}}(\lambda,\omega,t)}{1+\alpha\lambda^2}.
\end{aligned} \tag{3.2}
$$

(Here $g_1(t) = u_x(0,t)$ is datum and $g_0(t) := u(0,t)$ will serve as an auxiliary function.)

Setting $1/(\alpha\lambda)$ in place of $\lambda$, (3.2) gives, for $\operatorname{Im}\lambda \ge 0$,

$$
\begin{aligned}
\hat{u}(1/(\alpha\lambda),t) = {} & \hat{u}_0(1/(\alpha\lambda))e^{-\omega t} + \frac{\alpha^2\beta\lambda^4}{(1+\alpha\lambda^2)^2} e^{-\omega t}\tilde{g}_0(\omega,t) - \frac{i\alpha\lambda}{1+\alpha\lambda^2} g_0(t) + \frac{i\alpha\lambda e^{-\omega t}}{1+\alpha\lambda^2} g_0(0) \\
& + \frac{i\alpha^2\beta\lambda^3 e^{-\omega t}}{(1+\alpha\lambda^2)^2}\tilde{g}_1(\omega,t) - \frac{\alpha^2\lambda^2}{1+\alpha\lambda^2} g_1(t) + \frac{\alpha^2\lambda^2 e^{-\omega t}}{1+\alpha\lambda^2} g_1(0) + \frac{e^{-\omega t}\alpha\lambda^2\tilde{\hat{f}}(1/(\alpha\lambda),\omega,t)}{1+\alpha\lambda^2}.
\end{aligned} \tag{3.3}
$$

Dividing by $\alpha^2\lambda^4$, (3.3) becomes

$$
\begin{aligned}
\frac{1}{\alpha^2\lambda^4}\hat{u}(1/(\alpha\lambda),t) = {} & \frac{1}{\alpha^2\lambda^4}\hat{u}_0(1/(\alpha\lambda))e^{-\omega t} + \frac{\beta}{(1+\alpha\lambda^2)^2} e^{-\omega t}\tilde{g}_0(\omega,t) - \frac{i}{\alpha\lambda^3(1+\alpha\lambda^2)} g_0(t) + \frac{ie^{-\omega t}}{\alpha\lambda^3(1+\alpha\lambda^2)} g_0(0) \\
& + \frac{i\beta e^{-\omega t}}{\lambda(1+\alpha\lambda^2)^2}\tilde{g}_1(\omega,t) - \frac{1}{\lambda^2(1+\alpha\lambda^2)} g_1(t) + \frac{e^{-\omega t}}{\lambda^2(1+\alpha\lambda^2)} g_1(0) + \frac{e^{-\omega t}\tilde{\hat{f}}(1/(\alpha\lambda),\omega,t)}{\alpha\lambda^2(1+\alpha\lambda^2)}.
\end{aligned} \tag{3.4}
$$

Now (3.2) gives

$$
\begin{aligned}
2\pi u(x,t) = {} & \int_{-\infty}^{\infty} e^{i\lambda x}\hat{u}(\lambda,t)d\lambda \\
= {} & \int_{-\infty}^{\infty} e^{i\lambda x-\omega t}\hat{u}_0(\lambda)d\lambda + \beta\int_{-\infty}^{\infty}\frac{e^{i\lambda x-\omega t}}{(1+\alpha\lambda^2)^2}\tilde{g}_0(\omega,t)d\lambda - g_0(t)\int_{-\infty}^{\infty}\frac{i\alpha\lambda e^{i\lambda x}}{1+\alpha\lambda^2}d\lambda + g_0(0)\int_{-\infty}^{\infty}\frac{i\alpha\lambda e^{i\lambda x-\omega t}}{1+\alpha\lambda^2}d\lambda \\
& + i\alpha\beta\int_{-\infty}^{\infty}\frac{\lambda e^{i\lambda x-\omega t}}{(1+\alpha\lambda^2)^2}\tilde{g}_1(\omega,t)d\lambda - g_1(t)\int_{-\infty}^{\infty}\frac{\alpha e^{i\lambda x}}{1+\alpha\lambda^2}d\lambda + g_1(0)\int_{-\infty}^{\infty}\frac{\alpha e^{i\lambda x-\omega t}}{1+\alpha\lambda^2}d\lambda + \int_{-\infty}^{\infty}\frac{e^{i\lambda x-\omega t}\tilde{\hat{f}}(\lambda,\omega,t)}{1+\alpha\lambda^2}d\lambda.
\end{aligned} \tag{3.5}
$$

Similarly, (3.4) gives

$$
\begin{aligned}
0 = {} & \int_{\mathcal{C}}\frac{e^{i\lambda x}}{\alpha^2\lambda^4}\hat{u}(1/(\alpha\lambda),t)d\lambda \\
= {} & \int_{\mathcal{C}}\frac{1}{\alpha^2\lambda^4}\hat{u}_0(1/(\alpha\lambda))e^{i\lambda x-\omega t}d\lambda + \beta\int_{\mathcal{C}}\frac{e^{i\lambda x-\omega t}}{(1+\alpha\lambda^2)^2}\tilde{g}_0(\omega,t)d\lambda - g_0(t)\int_{\mathcal{C}}\frac{ie^{i\lambda x}}{\alpha\lambda^3(1+\alpha\lambda^2)}d\lambda + g_0(0)\int_{\mathcal{C}}\frac{ie^{i\lambda x-\omega t}}{\alpha\lambda^3(1+\alpha\lambda^2)}d\lambda \\
& + \int_{\mathcal{C}}\frac{i\beta e^{i\lambda x-\omega t}}{\lambda(1+\alpha\lambda^2)^2}\tilde{g}_1(\omega,t)d\lambda - g_1(t)\int_{\mathcal{C}}\frac{e^{i\lambda x}d\lambda}{\lambda^2(1+\alpha\lambda^2)} + g_1(0)\int_{\mathcal{C}}\frac{e^{i\lambda x-\omega t}}{\lambda^2(1+\alpha\lambda^2)}d\lambda + \int_{\mathcal{C}}\frac{e^{i\lambda x-\omega t}\tilde{\hat{f}}(1/(\alpha\lambda),\omega,t)}{\alpha\lambda^2(1+\alpha\lambda^2)}d\lambda.
\end{aligned} \tag{3.6}
$$

Deforming the contours in (3.5) (except the ones of the integrals involving $\hat{u}_0(\lambda)$ and $\tilde{\hat{f}}(\lambda,\omega,t)$) and subtracting (3.6), we obtain

$$
\begin{aligned}
2\pi u(x,t) = {} & \int_{-\infty}^{\infty} e^{i\lambda x-\omega t}\hat{u}_0(\lambda)d\lambda - \int_{\mathcal{C}}\frac{1}{\alpha^2\lambda^4}\hat{u}_0(1/(\alpha\lambda))e^{i\lambda x-\omega t}d\lambda - i\beta\int_{\mathcal{C}}\frac{(1-\alpha\lambda^2)e^{i\lambda x-\omega t}}{\lambda(1+\alpha\lambda^2)^2}\tilde{g}_1(\omega,t)d\lambda \\
& - g_1(t)\int_{\mathcal{C}}\frac{(1-\alpha\lambda^2)e^{i\lambda x}}{\lambda^2(1+\alpha\lambda^2)}d\lambda + g_1(0)\int_{\mathcal{C}}\frac{(1-\alpha\lambda^2)e^{i\lambda x-\omega t}}{\lambda^2(1+\alpha\lambda^2)}d\lambda + g_0(0)i\int_{\mathcal{C}}\frac{(\alpha\lambda^2-1)e^{i\lambda x-\omega t}}{\alpha\lambda^3}d\lambda \\
& + \int_{-\infty}^{\infty}\frac{e^{i\lambda x-\omega t}\tilde{\hat{f}}(\lambda,\omega,t)}{1+\alpha\lambda^2}d\lambda - \int_{\mathcal{C}}\frac{e^{i\lambda x-\omega t}\tilde{\hat{f}}(1/(\alpha\lambda),\omega,t)}{\alpha\lambda^2(1+\alpha\lambda^2)}d\lambda,
\end{aligned} \tag{3.7}
$$

where we also used the equation

$$
\int_{-\infty}^{\infty}\frac{i\alpha\lambda e^{i\lambda x}}{1+\alpha\lambda^2}d\lambda - \int_{\mathcal{C}}\frac{ie^{i\lambda x}}{\alpha\lambda^3(1+\alpha\lambda^2)}d\lambda = i\int_{\mathcal{C}}\frac{(\alpha^2\lambda^4-1)e^{i\lambda x}}{\alpha\lambda^3(1+\alpha\lambda^2)}d\lambda = i\int_{\mathcal{C}}\frac{(\alpha\lambda^2-1)e^{i\lambda x}}{\alpha\lambda^3}d\lambda = 0.
$$

Setting

$$\mathbb{I}_1(x,t) := \int_{\mathcal{C}} \frac{1}{\alpha^2\lambda^4} \hat{u}_0(1/(\alpha\lambda)) e^{i\lambda x - \omega(\lambda)t} d\lambda, \quad \mathbb{G}_1(x,t) := i\int_{\mathcal{C}} \frac{(1-\alpha\lambda^2)e^{i\lambda x-\omega(\lambda)t}}{\lambda(1+\alpha\lambda^2)^2} \tilde{g}_1(\omega(\lambda),t) d\lambda,$$

$$\psi_0(x,t) := i\int_{\mathcal{C}} \frac{(\alpha\lambda^2-1)e^{i\lambda x-\omega t}}{\alpha\lambda^3} d\lambda, \quad \psi_1(x,t) := \int_{\mathcal{C}} \frac{(1-\alpha\lambda^2)e^{i\lambda x-\omega t}}{\lambda^2(1+\alpha\lambda^2)} d\lambda = \frac{\beta}{\alpha}\frac{\partial\psi_0(x,t)}{\partial x},$$

$$\Phi_1(x,t) := \int_{\mathcal{C}} \frac{e^{i\lambda x-\omega t}\tilde{\hat{f}}(1/(\alpha\lambda),\omega,t)}{\alpha\lambda^2(1+\alpha\lambda^2)} d\lambda$$

and computing

$$\int_{\mathcal{C}} \frac{(1-\alpha\lambda^2)e^{i\lambda x}}{\lambda^2(1+\alpha\lambda^2)} d\lambda = 2\pi\sqrt{\alpha}e^{-x/\sqrt{\alpha}},$$

we may write (3.7) in the following way:

$$u(x,t) = \frac{1}{2\pi}\left[\mathbb{I}(x,t) - \mathbb{I}_1(x,t)\right] - \frac{1}{2\pi}\left[\beta\mathbb{G}_1(x,t) + 2\pi\sqrt{\alpha}e^{-x/\sqrt{\alpha}}g_1(t) - g_1(0)\psi_1(x,t) - g_0(0)\psi_0(x,t)\right]$$

$$+ \frac{1}{2\pi}\left[\Phi(x,t) - \Phi_1(x,t)\right]. \quad (3.8)$$

*Comment* We will show that the function $u(x,t)$, given by (3.8), solves problem (3.1) if and only if $u_0(0) = g_0(0)$ and $u_0'(0) = g_1(0)$. Let us point out that $g_0(0)$ is not part of the data, but if $u(x,t)$ is to solve (3.1), then $u_0(0) = g_0(0)$. Thus, redefining $u(x,t)$ by the formula

$$u(x,t) = \frac{1}{2\pi}\left[\mathbb{I}(x,t) - \mathbb{I}_1(x,t) + u_0(0)\psi_0(x,t)\right] - \frac{1}{2\pi}\left[\beta\mathbb{G}_1(x,t) + 2\pi\sqrt{\alpha}e^{-x/\sqrt{\alpha}}g_1(t) - g_1(0)\psi_1(x,t)\right]$$

$$+ \frac{1}{2\pi}\left[\Phi(x,t) - \Phi_1(x,t)\right], \quad (3.9)$$

where we have replaced $g_0(0)$, in (3.8), by $u_0(0)$, we see that the function $u(x,t)$, given by (3.9), solves the problem (3.1) if and only if $u_0'(0) = g_1(0)$. More precisely we will prove the following theorem.

**Theorem 3.1** *Assuming that the data $u_0(x)$, $g_1(t)$ and $f(x,t)$ satisfy (1.1), the function $u(x,t)$, defined by (3.8), is $C^\infty$ (jointly) in $(x,t) \in Q$, satisfies the differential equation in (3.1),*

$$\lim_{t\to 0^+} u(x,t) = u_0(x), \textit{ uniformly for } x > 0, \quad (3.10)$$

*and, for every $T > 0$,*

$$\lim_{x\to 0^+} \frac{\partial u(x,t)}{\partial x} = g_1(t) + \frac{\beta}{\alpha}[u_0(0) - g_0(0)]t + [u_0'(0) - g_1(0)], \textit{ uniformly for } 0 < t \leq T. \quad (3.11)$$

*In particular, for the function $u(x,t)$, given by (3.8), we have*

$$\lim_{x\to 0^+} \frac{\partial u(x,t)}{\partial x} = g_1(t) \Leftrightarrow [u_0(0) = g_0(0) \textit{ and } u_0'(0) = g_1(0)],$$

*and, the function $u(x,t)$, given by (3.9), solves (3.1) if and only if $u_0'(0) = g_1(0)$.*

*Furthermore,*

$$\lim_{x\to +\infty} \left( x^\ell \frac{\partial^{n+m}u(x,t)}{\partial x^n \partial t^m} \right) = 0, \quad (3.12)$$

*for nonnegative integers $n$, $m$ and $\ell$, uniformly for $0 < t \leq T$.*

**Proof** The proof of most parts of the theorem is similar or even reduced to the proof of the corresponding parts of Theorem 2.1, and will give some details for the proof of (3.11).

We claim that, for $x > 0$ and $t > 0$,

$$\frac{\partial \mathbb{I}(x,t)}{\partial x} = \int_{-1/\sqrt{\alpha}}^{1/\sqrt{\alpha}} i\lambda e^{i\lambda x-\omega(\lambda)t}\hat{u}_0(\lambda)d\lambda + u_0(0)\int_{\gamma} e^{i\lambda x-\omega(\lambda)t}d\lambda + u_0{}'(0)\int_{\gamma} e^{i\lambda x-\omega(\lambda)t}\frac{d\lambda}{i\lambda}$$

$$+\left(\int_{-\infty}^{-1/\sqrt{\alpha}} + \int_{1/\sqrt{\alpha}}^{\infty}\right) e^{i\lambda x-\omega(\lambda)t}(u_0{}''\hat{)}(\lambda)\frac{d\lambda}{i\lambda}. \quad (3.13)$$

Indeed, the proof of (3.13) is similar to the proof of (2.26). Therefore,

$$\lim_{x\to 0^+}\frac{\partial \mathbb{I}(x,t)}{\partial x} = \int_{-1/\sqrt{\alpha}}^{1/\sqrt{\alpha}} i\lambda e^{-\omega(\lambda)t}\hat{u}_0(\lambda)d\lambda + u_0(0)\int_{\gamma} e^{-\omega(\lambda)t}d\lambda + u_0{}'(0)\int_{\gamma} e^{-\omega(\lambda)t}\frac{d\lambda}{i\lambda}$$

$$+\left(\int_{-\infty}^{-1/\sqrt{\alpha}} + \int_{1/\sqrt{\alpha}}^{\infty}\right) e^{-\omega(\lambda)t}(u_0{}''\hat{)}(\lambda)\frac{d\lambda}{i\lambda}. \quad (3.14)$$

Also, setting $\mu = 1/(\alpha\lambda)$, we have

$$\lim_{x\to 0^+}\frac{\partial \mathbb{I}_1(x,t)}{\partial x} = \int_{\mathcal{C}} \frac{i}{\alpha^2\lambda^3}\hat{u}_0(1/(\alpha\lambda))e^{-\omega(\lambda)t}d\lambda = -\int_{\mathcal{C}^*} i\mu\hat{u}_0(\mu)e^{-\omega(\mu)t}d\mu$$

$$= \int_{-1/\sqrt{\alpha}}^{1/\sqrt{\alpha}} i\mu e^{-\omega(\mu)t}\hat{u}_0(\mu)d\mu - u_0(0)\int_{\gamma^*} e^{-\omega(\mu)t}d\mu - u_0{}'(0)\int_{\gamma^*} e^{-\omega(\mu)t}\frac{d\mu}{i\mu} + \left(\int_{-\infty}^{-1/\sqrt{\alpha}} + \int_{1/\sqrt{\alpha}}^{\infty}\right) e^{-\omega(\mu)t}(u_0{}''\hat{)}(\mu)\frac{d\mu}{i\mu}. \quad (3.15)$$

It follows from (3.14) and (3.15) that

$$\lim_{x\to 0^+}\left[\frac{\partial \mathbb{I}(x,t)}{\partial x} - \frac{\partial \mathbb{I}_1(x,t)}{\partial x}\right] = u_0(0)\int_{\gamma+\gamma^*} e^{-\omega(\lambda)t}d\lambda + u_0{}'(0)\int_{\gamma+\gamma^*} e^{-\omega(\lambda)t}\frac{d\lambda}{i\lambda}. \quad (3.16)$$

On the other hand,

$$\lim_{x\to 0^+}\frac{\partial}{\partial x}\left[g_1(0)\psi_1(x,t) + g_0(0)\psi_0(x,t)\right] = g_1(0)i\int_{\mathcal{C}}\frac{(1-\alpha\lambda^2)e^{-\omega t}}{\lambda(1+\alpha\lambda^2)}d\lambda - g_0(0)\int_{\mathcal{C}}\frac{(\alpha\lambda^2-1)e^{-\omega t}}{\alpha\lambda^2}d\lambda. \quad (3.17)$$

Setting

$$\chi_3(t) := \int_{\gamma+\gamma^*} e^{-\omega(\lambda)t}d\lambda \ \text{ and } \ \chi_4(t) := \int_{\mathcal{C}}\frac{(\alpha\lambda^2-1)e^{-\omega(\lambda)t}}{\alpha\lambda^2}d\lambda,$$

we have

$$\lim_{x\to 0^+}\frac{\partial}{\partial x}\left[\mathbb{I}(x,t) - \mathbb{I}_1(x,t) + g_1(0)\psi_1(x,t) + g_0(0)\psi_0(x,t)\right] = u_0(0)\chi_3(t) + u_0{}'(0)\chi_1(t) - g_1(0)\chi_2(t) - g_0(0)\chi_4(t). \quad (3.18)$$

Now

$$\chi_3(t) = \int_{\gamma+\gamma^*} e^{-\omega(\lambda)t}d\lambda = t\int_{\gamma+\gamma^*}\frac{-\beta i\lambda}{1+\alpha\lambda^2}d\lambda = \frac{2\pi\beta}{\alpha}t$$

and

$$\frac{d\chi_4(t)}{dt} = -\frac{\beta i}{\alpha}\int_{\mathcal{C}}\frac{(\alpha\lambda^2-1)e^{-\omega(\lambda)t}}{\lambda(1+\alpha\lambda^2)}d\lambda = \frac{\beta}{\alpha}\chi_2(t) = \frac{\beta}{\alpha}2\pi \ \Rightarrow \ \chi_4(t) = \frac{2\pi\beta}{\alpha}t + \chi_4(0) = \frac{2\pi\beta}{\alpha}t.$$

Therefore,

$$\lim_{x\to 0^+}\frac{\partial}{\partial x}\left[\mathbb{I}(x,t) - \mathbb{I}_1(x,t) + g_1(0)\psi_1(x,t) + g_0(0)\psi_0(x,t)\right] = \frac{\beta}{\alpha}[u_0(0) - g_0(0)]t + [u_0{}'(0) - g_1(0)]. \quad (3.19)$$

Now, (3.19) easily implies (3.11).

The analogue of Theorem 2.2, in this case, holds with the following modifications:

**Theorem 3.2** *Assuming that the data* $u_0(x)$, $g_1(t)$ *and* $f(x,t)$ *satisfy (1.1) and* $u_0{}'(0) = g_1(0)$, *the function* $u(x,t)$, *defined by (3.9), extends to a* $C^\infty$ *function* $u^*(x,t)$ *on* $\overline{Q} - \{(0,0)\}$, *for which we have:* $(u^*)_x(0,t) = g_1(t)$ *for* $t > 0$, $\lim_{x\to 0^+}\frac{\partial^m u_x(x,t)}{\partial t^m} = \frac{d^m g_1(t)}{dt^m}$ *uniformly for* $0 < t \le A$, *and*

$$\lim_{\substack{(x,t)\to(0,0)\\(x,t)\in\overline{Q}-\{(0,0)\}}} \frac{\partial^m (u*)_x(x,t)}{\partial t^m} = g_1^{(m)}(0), \ m = 0,1,2,\ldots .$$

Also the analogue of the uniqueness statement is the following theorem.

**Theorem 3.3** *With the assumptions as in Theorem 3.2, the solution $u$ of (3.1) is unique in the following sense: If $v$ is $C^4$ in $\overline{Q}-\{(0,0\}$, $v(x,t)$ satisfies (3.1), its x-derivative vanishes at infinity and, for every $T>0$, there exists a positive function $M_T(x)$ such that $\int\limits_0^\infty M_T(x)dx < +\infty$ and, for $0<t\le T$,*

$$|v_x(x,t)|^2 \le M_T(x),\ |v_{xx}(x,t)|^2 \le M_T(x),\ |v_{xt}(x,t)|^2 \le M_T(x),\ |v_{xxt}(x,t)|^2 \le M_T(x)\ (x>0), \tag{3.20}$$

*then $v \equiv u$, where $u$ is given by (3.9).*

**Proof** Since the function $u(x,t)$ satisfies (3.1), it follows (also in view of Theorems 3.1 and 3.2) that its derivative $u_x(x,t)$ satisfies

$$\begin{cases} \partial_t(u_x) - \partial_{xxt}(u_x) + \partial_x(u_x) = f_x,\ (x,t)\in Q := \mathbb{R}^+\times\mathbb{R}^+ \\ (u_x)(x,0) = u_0{}'(x),\ x\in\mathbb{R}^+ \\ (u_x)(0,t) = g_1(t),\ t\in\mathbb{R}^+, \end{cases} \tag{3.21}$$

and so does $v_x(x,t)$ (because of the assumptions). Moreover (3.20) holds with $u$ in place of $v$. Therefore, by Theorem 2.4, $v_x \equiv u_x$. It follows that the difference $v-u$ is a function of $t$ only:

$$v(x,t)-u(x,t) =: \phi(t) \text{ for } (x,t)\in\overline{Q}-\{(0,0)\}.$$

It follows that

$$\phi_t = \phi_t - \phi_{xxt} + \phi_x = 0 \ \Rightarrow\ \phi \equiv constant \ \Rightarrow\ v(x,t)-u(x,t) \equiv constant,$$

and letting $t\to 0^+$, we find that the above constant is equal to $v(x,0)-u(x,0) = u_0(x)-u_0(x) = 0$, i.e., $v\equiv u$.

## 4. The Robin problem

***Problem*** *Given $u_0(x)$, $g_{A,B}(t)$ and $f(x,t)$, solve*

$$\begin{cases} \partial_t u - \alpha\partial^3_{xxt}u + \beta\partial_x u = f,\ (x,t)\in Q := \mathbb{R}^+\times\mathbb{R}^+ \\ u(x,0) = u_0(x),\ x\in\mathbb{R}^+ \\ Au(0,t) + Bu_x(0,t) = g_{A,B}(t),\ t\in\mathbb{R}^+, \end{cases} \tag{4.1}$$

*for $u = u(x,t)$.*

**Theorem 4.1** *Assuming that the data $u_0(x)$, $g_{A,B}(t)$ and $f(x,t)$ satisfy (1.1), let us define, for $x>0$ and $t>0$,*

$$\begin{aligned} u(x,t) = {} & \frac{1}{2\pi}\int\limits_{\lambda=-\infty}^{\infty} e^{i\lambda x-\omega(\lambda)t}\hat{u}_0(\lambda)d\lambda - \frac{1}{2\pi}\int\limits_{\lambda\in\mathcal{C}} e^{i\lambda x-\omega(\lambda)t}\frac{\alpha A\lambda+Bi}{A+iB\lambda}\frac{1}{\alpha^2\lambda^3}\hat{u}_0(1/(\alpha\lambda))d\lambda \\ & + \frac{\beta}{2\pi}\int\limits_{\lambda\in\mathcal{C}} e^{i\lambda x-\omega(\lambda)t}\frac{1-\alpha\lambda^2}{(1+\alpha\lambda^2)^2}\frac{1}{A+iB\lambda}\tilde{g}_{A,B}(\omega(\lambda),t)d\lambda \\ & + \frac{i}{2\pi}g_{A,B}(t)\int\limits_{\lambda\in\mathcal{C}} e^{i\lambda x}\frac{1-\alpha\lambda^2}{\lambda(1+\alpha\lambda^2)}\frac{1}{A+iB\lambda}d\lambda - \frac{i}{2\pi}g_{A,B}(0)\int\limits_{\lambda\in\mathcal{C}} e^{i\lambda x-\omega(\lambda)t}\frac{1-\alpha\lambda^2}{\lambda(1+\alpha\lambda^2)}\frac{1}{A+iB\lambda}d\lambda \\ & - \frac{1}{2\pi\beta}(g_{A,B})'(t)\int\limits_{\lambda\in\mathcal{C}} e^{i\lambda x}\frac{1-\alpha\lambda^2}{\lambda^2(A+iB\lambda)}d\lambda + \frac{B}{2\pi}u_0(0)\int\limits_{\lambda\in\mathcal{C}} e^{i\lambda x-\omega(\lambda)t}\frac{1-\alpha\lambda^2}{\alpha\lambda^2}\frac{1}{A+iB\lambda}d\lambda \end{aligned}$$

$$+\frac{1}{2\pi}\int_{-\infty}^{\infty}\frac{e^{i\lambda x-\omega t}}{1+\alpha\lambda^2}\tilde{\hat{f}}(\lambda,\omega(\lambda),t)d\lambda-\frac{1}{2\pi}\int_{\mathcal{C}}\frac{e^{i\lambda x-\omega t}}{\alpha\lambda(1+\alpha\lambda^2)}\frac{\alpha A\lambda+Bi}{A+iB\lambda}\tilde{\hat{f}}(1/(\alpha\lambda),\omega(\lambda),t)d\lambda$$

$$+\frac{1}{2\pi}\int_{\mathcal{C}}\frac{e^{i\lambda x}}{\alpha\beta i\lambda^2}\frac{\alpha A\lambda+Bi}{A+iB\lambda}\hat{f}(1/(\alpha\lambda),t)d\lambda. \tag{4.2}$$

*Then the following hold:*

*1st In the case* $B\neq\sqrt{\alpha}A$ *and with the contour* $\mathcal{C}$ *sufficiently small so that* $\frac{Ai}{B}\notin\mathcal{C}\cup interior(\mathcal{C})$*, the function* $u(x,t)$*, given by (4.2), is* $C^\infty$ *(jointly) in* $(x,t)\in Q$*, satisfies the differential equation in (4.1), and*

$$\lim_{t\to0^+}u(x,t)=u_0(x)\text{, uniformly for } x>0. \tag{4.3}$$

*Furthermore, for every* $T>0$*,*

$$\lim_{x\to0^+}\left[Au(x,t)+B\frac{\partial u(x,t)}{\partial x}\right]=g_{A,B}(t)+\left\{[Au_0(0)+Bu_0'(0)]-g_{A,B}(0)\right\}\text{, uniformly for } 0<t\leq T, \tag{4.4}$$

*and, in particular, in this case,* $u(x,t)$ *solves (4.1) if and only if* $Au_0(0)+Bu_0'(0)=g_{A,B}(0)$.

*2nd In the case* $B=\sqrt{\alpha}A$*, i.e., when* $A+iB\lambda=i\sqrt{\alpha}A\left[\lambda-\frac{i}{\sqrt{\alpha}}\right]$*,* $u(x,t)$ *is* $C^\infty$ *for* $(x,t)\in Q$*, satisfies (4.4) and the differential equation in (4.1), and*

$$\lim_{t\to0^+}u(x,t)=u_0(x)+\mathfrak{C}(u_0,g_{A,B},f)e^{-x/\sqrt{\alpha}}\text{, uniformly for } x>0, \tag{4.5}$$

*where*

$$\mathfrak{C}(u_0,g_{A,B},f):=2u_0(0)+\frac{2\sqrt{\alpha}}{\beta A}(g_{A,B})'(0)+\frac{1+\alpha}{\alpha\sqrt{\alpha}}\int_0^\infty e^{-\sqrt{\alpha}y}u_0(y)dy-\frac{2}{\beta}\int_0^\infty e^{-y/\sqrt{\alpha}}f(y,0)dy.$$

*In particular, in this case,* $u(x,t)$ *solves (4.1) if and only if* $Au_0(0)+Bu_0'(0)=g_{A,B}(0)$ *and* $\mathfrak{C}(u_0,g_{A,B},f)=0$.

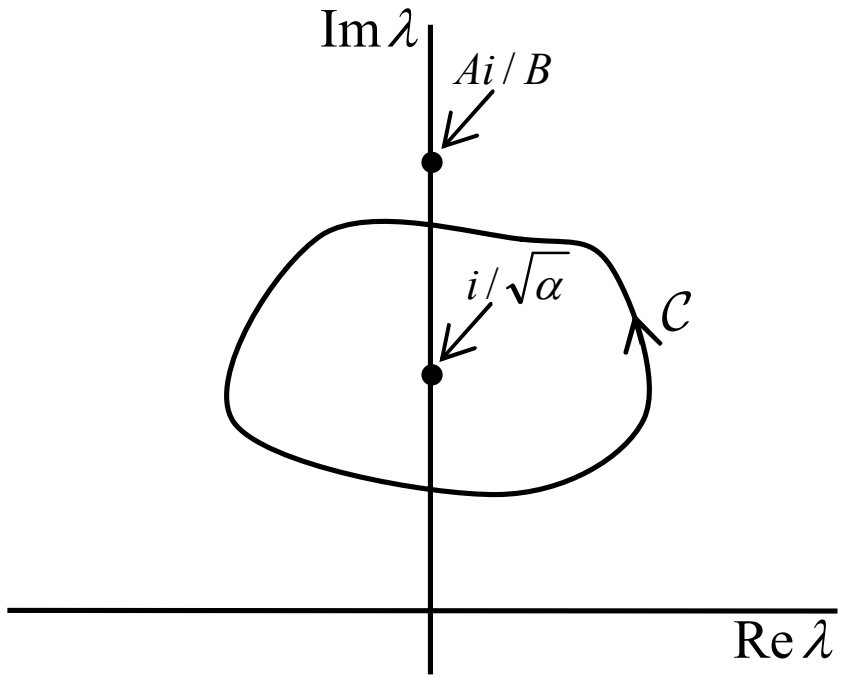

Figure 9 A typical contour $\mathcal{C}$ when $B\neq\sqrt{\alpha}A$

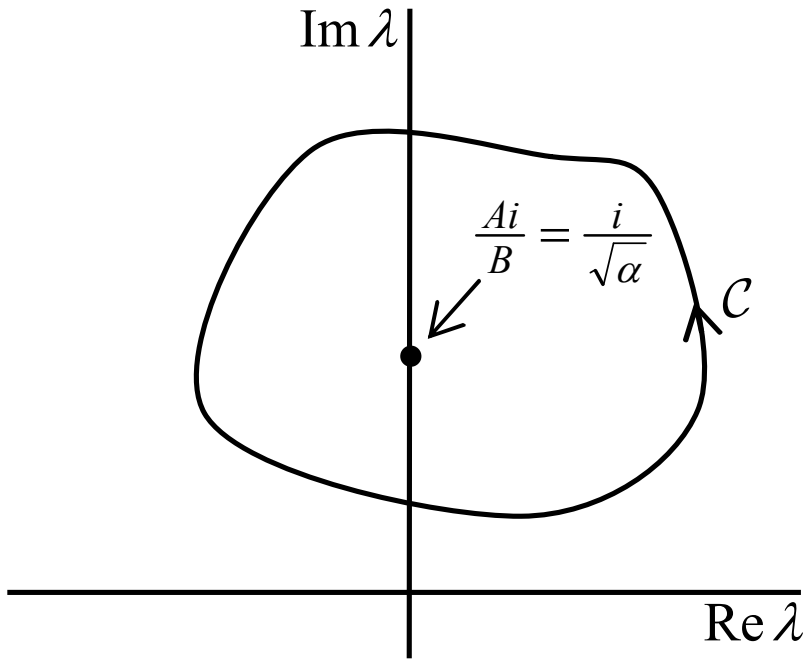

Figure 10 A typical contour $\mathcal{C}$ when $B=\sqrt{\alpha}A$

***Remarks*** (1) In the case $B\neq\sqrt{\alpha}A$, the solution (4.2) becomes

$$u(x,t)=\frac{1}{2\pi}\int_{\lambda=-\infty}^{\infty}e^{i\lambda x-\omega(\lambda)t}\hat{u}_0(\lambda)d\lambda-\frac{1}{2\pi}\int_{\lambda\in\mathcal{C}}e^{i\lambda x-\omega(\lambda)t}\frac{\alpha A\lambda+Bi}{A+iB\lambda}\frac{1}{\alpha^2\lambda^3}\hat{u}_0(1/(\alpha\lambda))d\lambda$$

$$+\frac{B}{2\pi}u_0(0)\int_{\lambda\in\mathcal{C}}e^{i\lambda x-\omega(\lambda)t}\frac{1-\alpha\lambda^2}{\alpha\lambda^2}\frac{1}{A+iB\lambda}d\lambda$$

$$+\frac{\beta}{2\pi}\int_{\lambda\in\mathcal{C}}e^{i\lambda x-\omega(\lambda)t}\frac{1-\alpha\lambda^2}{(1+\alpha\lambda^2)^2}\frac{1}{A+iB\lambda}\tilde{g}_{A,B}(\omega(\lambda),t)d\lambda+\frac{\sqrt{\alpha}}{A\sqrt{\alpha}-B}g_{A,B}(t)e^{-x/\sqrt{\alpha}}$$

$$-\frac{i}{2\pi}g_{A,B}(0)\int_{\lambda\in\mathcal{C}}e^{i\lambda x-\omega(\lambda)t}\frac{1-\alpha\lambda^2}{\lambda(1+\alpha\lambda^2)}\frac{1}{A+iB\lambda}d\lambda$$

$$+\frac{1}{2\pi}\int_{-\infty}^{\infty}\frac{e^{i\lambda x-\omega t}}{1+\alpha\lambda^2}\tilde{\hat{f}}(\lambda,\omega(\lambda),t)d\lambda-\frac{1}{2\pi}\int_{\mathcal{C}}\frac{e^{i\lambda x-\omega t}}{\alpha\lambda(1+\alpha\lambda^2)}\frac{\alpha A\lambda+Bi}{A+iB\lambda}\tilde{\hat{f}}(1/(\alpha\lambda),\omega(\lambda),t)d\lambda. \tag{4.6}$$

(2) In the case $B=\sqrt{\alpha}A$, the solution (4.2) becomes

$$
\begin{aligned}
u(x,t) = {} & \frac{1}{2\pi} \int_{\lambda=-\infty}^{\infty} e^{i\lambda x-\omega(\lambda)t} \hat{u}_0(\lambda) d\lambda - \frac{i}{2\pi\alpha^{3/2}} \int_{\lambda\in\mathcal{C}} e^{i\lambda x-\omega(\lambda)t} \frac{1-i\sqrt{\alpha}\lambda}{1+i\sqrt{\alpha}\lambda} \frac{1}{\lambda^3} \hat{u}_0(1/(\alpha\lambda)) d\lambda \\
& + \frac{1}{2\pi\sqrt{\alpha}} u_0(0) \int_{\lambda\in\mathcal{C}} e^{i\lambda x-\omega(\lambda)t} \frac{1-\alpha\lambda^2}{\lambda^2} \frac{1}{1+i\sqrt{\alpha}\lambda} d\lambda \\
& + \frac{\beta}{2\pi A} \int_{\lambda\in\mathcal{C}} e^{i\lambda x-\omega(\lambda)t} \frac{1-\alpha\lambda^2}{(1+\alpha\lambda^2)^2} \frac{1}{1+i\sqrt{\alpha}\lambda} \tilde{g}_{A,B}(\omega(\lambda),t) d\lambda + \frac{1}{A}\left(\frac{x}{\sqrt{\alpha}}+\frac{1}{2}\right) g_{A,B}(t) e^{-x/\sqrt{\alpha}} \\
& - \frac{i}{2\pi A} g_{A,B}(0) \int_{\lambda\in\mathcal{C}} e^{i\lambda x-\omega(\lambda)t} \frac{1-\alpha\lambda^2}{\lambda(1+\alpha\lambda^2)} \frac{1}{1+i\sqrt{\alpha}\lambda} d\lambda + \frac{2\sqrt{\alpha}}{\beta A} (g_{A,B})'(t) e^{-x/\sqrt{\alpha}} - \frac{2}{\beta} e^{-x/\sqrt{\alpha}} \int_{0}^{\infty} e^{-y/\sqrt{\alpha}} f(y,t) dy \\
& + \frac{1}{2\pi} \int_{-\infty}^{\infty} \frac{e^{i\lambda x-\omega t}}{1+\alpha\lambda^2} \tilde{\hat{f}}(\lambda,\omega(\lambda),t) d\lambda - \frac{i}{2\pi\sqrt{\alpha}} \int_{\mathcal{C}} \frac{e^{i\lambda x-\omega t}}{\lambda(1+\alpha\lambda^2)} \frac{1-i\sqrt{\alpha}\lambda}{1+i\sqrt{\alpha}\lambda} \tilde{\hat{f}}(1/(\alpha\lambda),\omega(\lambda),t) d\lambda .
\end{aligned} \tag{4.7}
$$

**Proof of Theorem 4.1** Since the proof of most parts is analogous to the proof of the corresponding parts of Theorems 2.1 and 3.1, we give only the necessary modifications in order to carry out the proof in this more general case too.

***Step 1*** First, let us notice that

$$
\lim_{t\to 0^+} \left[ \frac{1}{2\pi} \int_{\lambda\in\mathcal{C}} e^{i\lambda x-\omega(\lambda)t} \frac{\alpha A\lambda+Bi}{A+iB\lambda} \frac{1}{\alpha^2\lambda^3} \hat{u}_0(1/(\alpha\lambda)) d\lambda \right] = \begin{cases} 0 & if \ B \neq \sqrt{\alpha} A \\ \dfrac{1+\alpha}{\alpha\sqrt{\alpha}} \hat{u}_0(-i\sqrt{\alpha}) e^{-x/\sqrt{\alpha}} & if \ B = \sqrt{\alpha} A \end{cases} \tag{4.8}
$$

$$
\lim_{t\to 0^+} \left[ -\frac{1}{2\pi\beta} (g_{A,B})'(t) \int_{\lambda\in\mathcal{C}} e^{i\lambda x} \frac{1-\alpha\lambda^2}{\lambda^2(A+iB\lambda)} d\lambda \right] = \begin{cases} 0 & if \ B \neq \sqrt{\alpha} A \\ \dfrac{2\sqrt{\alpha}}{\beta A} (g_{A,B})'(0) e^{-x/\sqrt{\alpha}} & if \ B = \sqrt{\alpha} A \end{cases} \tag{4.9}
$$

$$
\lim_{t\to 0^+} \left[ \frac{B}{2\pi} u_0(0) \int_{\lambda\in\mathcal{C}} e^{i\lambda x-\omega(\lambda)t} \frac{1-\alpha\lambda^2}{\alpha\lambda^2} \frac{1}{A+iB\lambda} d\lambda \right] = \begin{cases} 0 & if \ B \neq \sqrt{\alpha} A \\ 2u_0(0) e^{-x/\sqrt{\alpha}} & if \ B = \sqrt{\alpha} A. \end{cases} \tag{4.10}
$$

and

$$
\lim_{t\to 0^+} \left[ -\frac{1}{2\pi} \int_{\mathcal{C}} \frac{e^{i\lambda x}}{\alpha\beta i\lambda^2} \frac{\alpha A\lambda+Bi}{A+iB\lambda} \hat{f}(1/(\alpha\lambda),t) d\lambda \right] = \begin{cases} 0 & if \ B \neq \sqrt{\alpha} A \\ -\dfrac{2}{\beta} \hat{f}(-i/\sqrt{\alpha},0) e^{-x/\sqrt{\alpha}} & if \ B = \sqrt{\alpha} A. \end{cases} \tag{4.11}
$$

Using (4.8) – (4.11), we easily obtain (4.3) and (4.5).

***Step 2*** Straightforward computations give the following:

$$
\begin{aligned}
& \left( \frac{\partial}{\partial t} - \alpha \frac{\partial^3}{\partial t \partial x^2} + \beta \frac{\partial}{\partial x} \right) \left[ \beta \int_{\lambda\in\mathcal{C}} e^{i\lambda x-\omega(\lambda)t} \frac{1-\alpha\lambda^2}{(1+\alpha\lambda^2)^2} \frac{1}{A+iB\lambda} \tilde{g}_{A,B}(\omega(\lambda),t) d\lambda \right] \\
& \qquad = \beta g_{A,B}(t) \int_{\lambda\in\mathcal{C}} e^{i\lambda x} \frac{1-\alpha\lambda^2}{1+\alpha\lambda^2} \frac{1}{A+iB\lambda} d\lambda ,
\end{aligned} \tag{4.12}
$$

$$
\begin{aligned}
& \left( \frac{\partial}{\partial t} - \alpha \frac{\partial^3}{\partial t \partial x^2} + \beta \frac{\partial}{\partial x} \right) \left[ i g_{A,B}(t) \int_{\lambda\in\mathcal{C}} e^{i\lambda x} \frac{1-\alpha\lambda^2}{\lambda(1+\alpha\lambda^2)} \frac{1}{A+iB\lambda} d\lambda \right] \\
& \qquad = i(g_{A,B})'(t) \int_{\lambda\in\mathcal{C}} e^{i\lambda x} \frac{1-\alpha\lambda^2}{\lambda} \frac{1}{A+iB\lambda} d\lambda - \beta g_{A,B}(t) \int_{\lambda\in\mathcal{C}} e^{i\lambda x} \frac{1-\alpha\lambda^2}{1+\alpha\lambda^2} \frac{1}{A+iB\lambda} d\lambda ,
\end{aligned} \tag{4.13}
$$

$$
\begin{aligned}
& \left( \frac{\partial}{\partial t} - \alpha \frac{\partial^3}{\partial t \partial x^2} + \beta \frac{\partial}{\partial x} \right) \left[ -\frac{1}{\beta} (g_{A,B})'(t) \int_{\lambda\in\mathcal{C}} e^{i\lambda x} \frac{1-\alpha\lambda^2}{\lambda^2(A+iB\lambda)} d\lambda \right] \\
& \qquad = -\frac{1}{\beta} (g_{A,B})''(t) \int_{\lambda\in\mathcal{C}} e^{i\lambda x} (1+\alpha\lambda^2) \frac{1-\alpha\lambda^2}{\lambda^2(A+iB\lambda)} d\lambda - i(g_{A,B})'(t) \int_{\lambda\in\mathcal{C}} e^{i\lambda x} \frac{1-\alpha\lambda^2}{\lambda(A+iB\lambda)} d\lambda ,
\end{aligned} \tag{4.14}
$$

$$\left(\frac{\partial}{\partial t}-\alpha\frac{\partial^3}{\partial t\partial x^2}+\beta\frac{\partial}{\partial x}\right)\left[-\int_{\mathcal{C}}\frac{e^{i\lambda x-\omega t}}{\alpha\lambda(1+\alpha\lambda^2)}\frac{\alpha A\lambda+Bi}{A+iB\lambda}\tilde{\hat{f}}(1/(\alpha\lambda),\omega(\lambda),t)d\lambda\right]=-\int_{\mathcal{C}}\frac{e^{i\lambda x}}{\alpha\lambda}\frac{\alpha A\lambda+Bi}{A+iB\lambda}\hat{f}(1/(\alpha\lambda),t)d\lambda, \tag{4.15}$$

$$\begin{aligned}
&\left(\frac{\partial}{\partial t}-\alpha\frac{\partial^3}{\partial t\partial x^2}+\beta\frac{\partial}{\partial x}\right)\left[\int_{\mathcal{C}}\frac{e^{i\lambda x}}{\alpha\beta i\lambda^2}\frac{\alpha A\lambda+Bi}{A+iB\lambda}\hat{f}(1/(\alpha\lambda),t)d\lambda\right]\\
&\qquad=\int_{\mathcal{C}}\frac{e^{i\lambda x}}{\alpha\lambda}\frac{\alpha A\lambda+Bi}{A+iB\lambda}\hat{f}(1/(\alpha\lambda),t)d\lambda+\int_{\mathcal{C}}\frac{e^{i\lambda x}}{\alpha\beta i\lambda^2}(1+\alpha\lambda^2)\frac{\alpha A\lambda+Bi}{A+iB\lambda}\frac{\partial\hat{f}(1/(\alpha\lambda),t)}{\partial t}d\lambda.
\end{aligned} \tag{4.16}$$

Also, in both cases,

$$\int_{\lambda\in\mathcal{C}}e^{i\lambda x}(1+\alpha\lambda^2)\frac{1-\alpha\lambda^2}{\lambda^2(A+iB\lambda)}d\lambda=0 \text{ and } \int_{\mathcal{C}}\frac{e^{i\lambda x}}{\lambda^2}(1+\alpha\lambda^2)\frac{\alpha A\lambda+Bi}{A+iB\lambda}\frac{\partial\hat{f}(1/(\alpha\lambda),t)}{\partial t}d\lambda=0.$$

Thus, it follows easily from (4.12) – (4.16) that the function $u(x,t)$, in both cases, satisfies the differential equation in (4.1).

***Step 3*** For $x>0$ and $t>0$, we have

$$\begin{aligned}
Au(x,t)+B\frac{\partial u(x,t)}{\partial x}=&\frac{1}{2\pi}\left[A\int_{\lambda=-\infty}^{\infty}e^{i\lambda x-\omega(\lambda)t}\hat{u}_0(\lambda)d\lambda+B\frac{\partial}{\partial x}\left(\int_{\lambda=-\infty}^{\infty}e^{i\lambda x-\omega(\lambda)t}\hat{u}_0(\lambda)d\lambda\right)\right]\\
&-\frac{1}{2\pi}\int_{\lambda\in\mathcal{C}}e^{i\lambda x-\omega(\lambda)t}(\alpha A\lambda+Bi)\frac{1}{\alpha^2\lambda^3}\hat{u}_0(1/(\alpha\lambda))d\lambda+\frac{\beta}{2\pi}\int_{\lambda\in\mathcal{C}}e^{i\lambda x-\omega(\lambda)t}\frac{1-\alpha\lambda^2}{(1+\alpha\lambda^2)^2}\tilde{g}_{A,B}(\omega(\lambda),t)d\lambda\\
&+\frac{i}{2\pi}g_{A,B}(t)\int_{\lambda\in\mathcal{C}}e^{i\lambda x}\frac{1-\alpha\lambda^2}{\lambda(1+\alpha\lambda^2)}d\lambda-\frac{i}{2\pi}g_{A,B}(0)\int_{\lambda\in\mathcal{C}}e^{i\lambda x-\omega(\lambda)t}\frac{1-\alpha\lambda^2}{\lambda(1+\alpha\lambda^2)}d\lambda\\
&-\frac{1}{2\pi\beta}(g_{A,B})'(t)\int_{\lambda\in\mathcal{C}}e^{i\lambda x}\frac{1-\alpha\lambda^2}{\lambda^2}d\lambda+\frac{B}{2\pi}u_0(0)\int_{\lambda\in\mathcal{C}}e^{i\lambda x-\omega(\lambda)t}\frac{1-\alpha\lambda^2}{\alpha\lambda^2}d\lambda\\
&+\frac{1}{2\pi}\int_{-\infty}^{\infty}\frac{e^{i\lambda x-\omega t}}{1+\alpha\lambda^2}\tilde{\hat{f}}(\lambda,\omega(\lambda),t)d\lambda-\frac{1}{2\pi}\int_{\mathcal{C}}\frac{e^{i\lambda x-\omega t}}{\alpha\lambda(1+\alpha\lambda^2)}(\alpha A\lambda+Bi)\tilde{\hat{f}}(1/(\alpha\lambda),\omega(\lambda),t)d\lambda\\
&+\frac{1}{2\pi}\int_{\mathcal{C}}\frac{e^{i\lambda x}}{\alpha\beta i\lambda^2}(\alpha A\lambda+Bi)\hat{f}(1/(\alpha\lambda),t)d\lambda.
\end{aligned} \tag{4.17}$$

Also,

$$-\frac{1}{2\pi\beta}(g_{A,B})'(t)\int_{\lambda\in\mathcal{C}}e^{i\lambda x}\frac{1-\alpha\lambda^2}{\lambda^2}d\lambda=0. \tag{4.18}$$

Using (4.17) and (4.18), we see that (4.4) follows, in both cases, by combining the proofs of (2.14) and (3.11).

**Theorem 4.2** *With the assumptions as in Theorem 4.1, the solution $u$ of (4.1) is unique in the following sense: If $v$ is $C^4$ in $\overline{Q}-\{(0,0\}$, $v(x,t)$ satisfies (4.1), $Av+Bv_x$ vanishes at x-infinity and, for every $T>0$, there exists a positive function $M_T(x)$ such that $\int_0^\infty M_T(x)dx<+\infty$ and, for $0<t\le T$, and $x>0$,*

$$\left|(Av+Bv_x)(x,t)\right|^2\le M_T(x),\ \left|(Av_x+Bv_{xx})(x,t)\right|^2\le M_T(x),$$

$$\left|(Av_t+Bv_{xt})(x,t)\right|^2\le M_T(x),\ \left|(Av_{xt}+Bv_{xxt})(x,t)\right|^2\le M_T(x),$$

*then $v\equiv u$, where $u$ is the function given by (4.2).*

**Proof** Setting $w=(Av+Bv_x)-(Au+Bu_x)$, we have that

$$w_t-w_{xxt}+w_x=0,\ w(x,0)=0 \text{ and } w(0,t)=0.$$

Thus, as in the proof of Theorem 3.3, we obtain that $w\equiv 0$, i.e., $A\xi+B\xi_x\equiv 0$, where we have set $\xi(x,t)=v(x,t)-u(x,t)$. Since the case $B=0$ was covered by Theorem 2.4, we may assume that $B\ne 0$, in which case we see that the function $\zeta(x,t)=:\xi(x,t)\exp[Ax/B]$ satisfies the equation $\zeta_x\equiv 0$. Hence $\zeta(x,t)=\phi(t)$ and $\xi(x,t)=\phi(t)\exp[-Ax/B]$. Then $\phi(0)=0$ and

$$\xi_t - \xi_{xxt} + \xi_x = \phi'(t)e^{-Ax/B} - \frac{A^2}{B^2}\phi'(t)e^{-Ax/B} - \frac{A}{B}\phi(t)e^{-Ax/B} = 0 \;\Rightarrow\; \left(1 - \frac{A^2}{B^2}\right)\phi'(t) - \frac{A}{B}\phi(t) = 0.$$

Therefore $\phi \equiv 0$, i.e., $v \equiv u$.

## 5. Long-time asymptotics

***Notation*** For a function $w(x,t)$, defined for $(x,t) \in Q$, we will write $w(x,t) \in \mathcal{S}(\{x = ct\})$, for a fixed $c > 0$, if

$$\sup_{t>0}\left| t^{\ell} \left.\frac{\partial^{n+m} w(x,t)}{\partial x^n \partial t^m}\right|_{x=ct} \right| < \infty, \text{ for every nonnegative integers } n,\ m \text{ and } \ell.$$

In this section we will assume that $f = f(x,t) \in \mathcal{S}([0,\infty) \times [0,\infty))$, i.e.,

$$\sup\left\{ x^k t^{\ell} \left| \frac{\partial^{n+m} f(x,t)}{\partial x^n \partial t^m} \right| : x > 0, t > 0 \right\} < \infty, \text{ for all nonnegative integers } n,\ m, k \text{ and } \ell.$$

***Preliminary remarks*** (1) Setting $\lambda = re^{i\theta}$ and $\Omega(\lambda) := \lambda c - \dfrac{\beta\lambda}{1 + \alpha\lambda^2}$, $c > 0$, we have

$$\begin{aligned}
\left| e^{it\Omega(\lambda)} \right| = \left| e^{i\lambda ct - \omega(\lambda)t} \right| &= \exp\left[ -ctr\sin\theta + \frac{\beta r(1 - \alpha r^2)t\sin\theta}{1 + \alpha^2 r^4 + 2\alpha r^2\cos(2\theta)} \right] \\
&= \exp\left[ -tr\sin\theta\left( c - \frac{\beta(1 - \alpha r^2)}{1 + \alpha^2 r^4 + 2\alpha r^2\cos(2\theta)} \right) \right].
\end{aligned} \tag{5.1}$$

(2) It follows from (5.1) that

$$[\, c > 0,\ \lambda \in \mathbb{R} \text{ or } (\, r > 1/\sqrt{\alpha} \text{ and } 0 \le \theta \le \pi \,)] \;\Rightarrow\; \left| e^{it\Omega(\lambda)} \right| \le 1 \ (\forall t > 0). \tag{5.2}$$

Also

$$c > \beta,\ 0 < r \le r_0 := \sqrt{\frac{1}{\alpha}\left(1 - \frac{\beta}{c}\right)} \text{ and } 0 \le \theta \le \pi \;\Rightarrow\; \left| e^{it\Omega(\lambda)} \right| \le 1 \ (\forall t > 0). \tag{5.3}$$

To prove (5.3), it suffices to notice that

$$c - \frac{\beta(1 - \alpha r^2)}{1 + \alpha^2 r^4 + 2\alpha r^2\cos(2\theta)} \ge c - \frac{\beta(1 - \alpha r^2)}{1 + \alpha^2 r^4 - 2\alpha r^2} = c - \frac{\beta}{1 - \alpha r^2} \ge c - \frac{\beta}{1 - \alpha r_0^2} = 0.$$

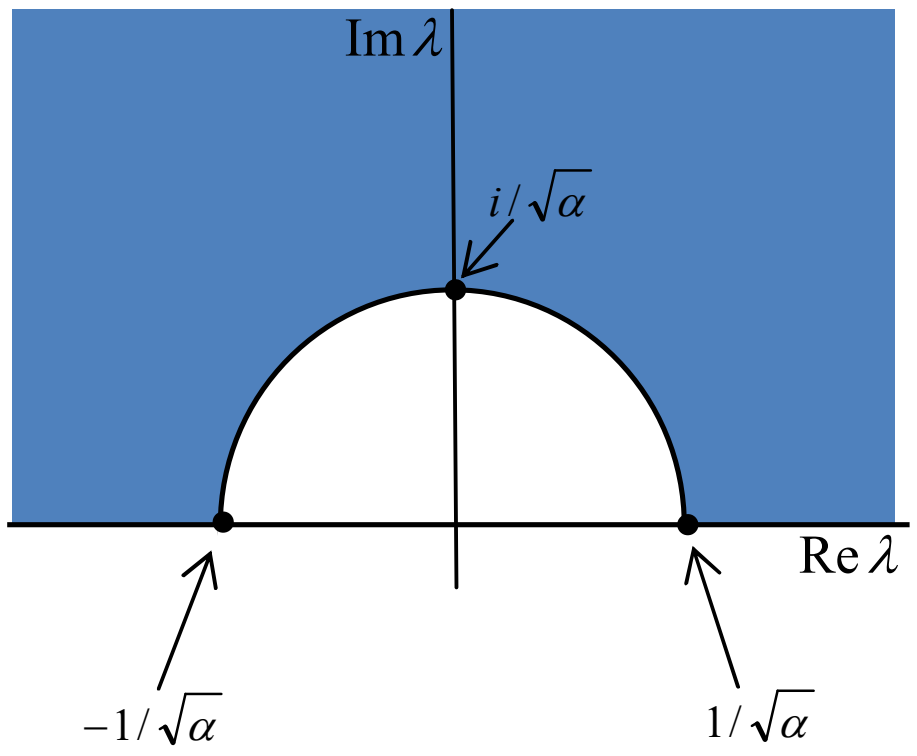

In the shaded area, $\left| e^{it\Omega(\lambda)} \right| \le 1$, according to (5.2)

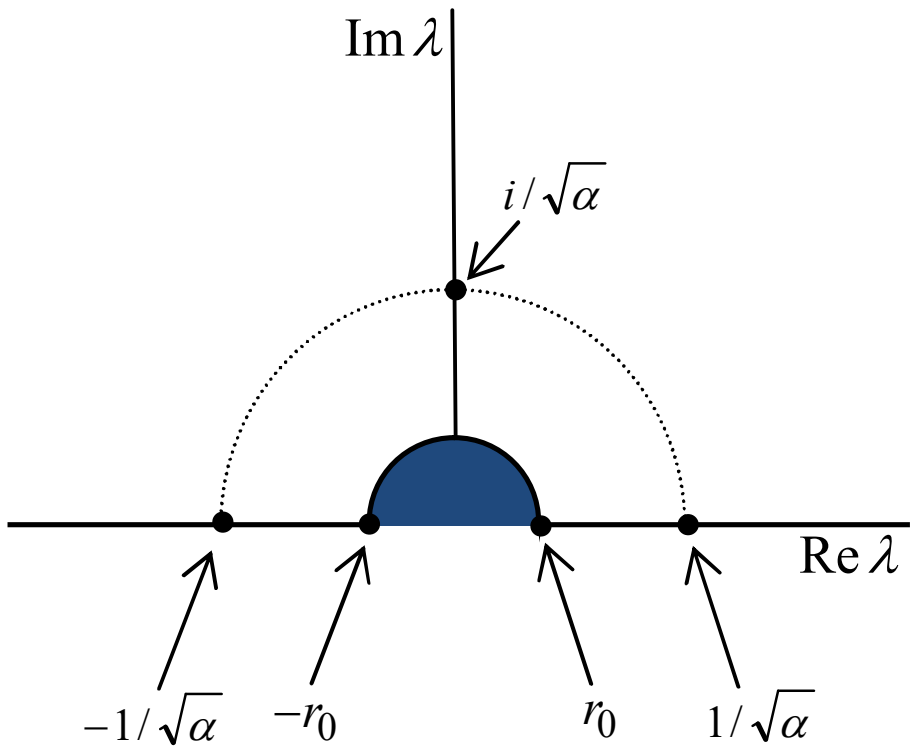

If $c > \beta$, in the shaded semi-disk, $\left| e^{it\Omega(\lambda)} \right| \le 1$, according to (5.3)

(3) We have

$$\frac{d\Omega(\lambda)}{d\lambda} = c - \frac{\beta - \alpha\beta\lambda^2}{(1+\alpha\lambda^2)^2} = \frac{(c\alpha^2)\lambda^4 + \alpha(2c+\beta)\lambda^2 + (c-\beta)}{(1+\alpha\lambda^2)^2}.$$

It follows that

$$c > \beta \;\Rightarrow\; \frac{d\Omega(\lambda)}{d\lambda} > 0 \text{ for } \lambda \in \mathbb{R}.$$

(4) If $0 < c < \beta$ then the function $\dfrac{d\Omega(\lambda)}{d\lambda}$ has exactly two real zeros,

these are the numbers $\lambda_0$ and $-\lambda_0$, where $\lambda_0 := \sqrt{\dfrac{\sqrt{\beta(\beta+8c)} - \beta - 2c}{2\alpha c}}$, and $0 < \lambda_0 < 1/\sqrt{\alpha}$.

Also

$$\frac{d^2\Omega(\lambda)}{d\lambda^2} = -\frac{d}{d\lambda}\left[\frac{\beta - \alpha\beta\lambda^2}{(1+\alpha\lambda^2)^2}\right] = \frac{2\alpha\beta\lambda(3-\alpha\lambda^2)}{(1+\alpha\lambda^2)^3} \text{ and } \Omega''(\lambda_0) = -\Omega''(-\lambda_0) > 0.$$

(5) If $c = \beta$, i.e., with $\Omega(\lambda) = \lambda\beta - \dfrac{\beta\lambda}{1+\alpha\lambda^2} = \dfrac{\alpha\beta\lambda^3}{1+\alpha\lambda^2}$, we have

$$\Omega'(0) = \Omega''(0) = 0,\ \Omega'''(0) = 6\alpha\beta \text{ and } \Omega'(\lambda) \neq 0 \text{ for } \lambda \in \mathbb{R}. \tag{5.4}$$

(6) With $0 < c < \beta$ and $\lambda_0$ as in (4), let $0 < \varepsilon_0 < \lambda_0$. Then

$$r \leq \varepsilon_0 \text{ and } \pi \leq \theta \leq 2\pi \;\Rightarrow\; c - \frac{\beta(1-\alpha r^2)}{1+\alpha^2 r^4 + 2\alpha r^2\cos(2\theta)} \leq c - \frac{\beta(1-\alpha r^2)}{1+\alpha^2 r^4 + 2\alpha r^2} < 0.$$

Therefore,

$$|\lambda| \leq \varepsilon_0 \text{ and } \pi \leq \theta \leq 2\pi \;\Rightarrow\; \left|e^{it\Omega(\lambda)}\right| \leq 1. \tag{5.5}$$

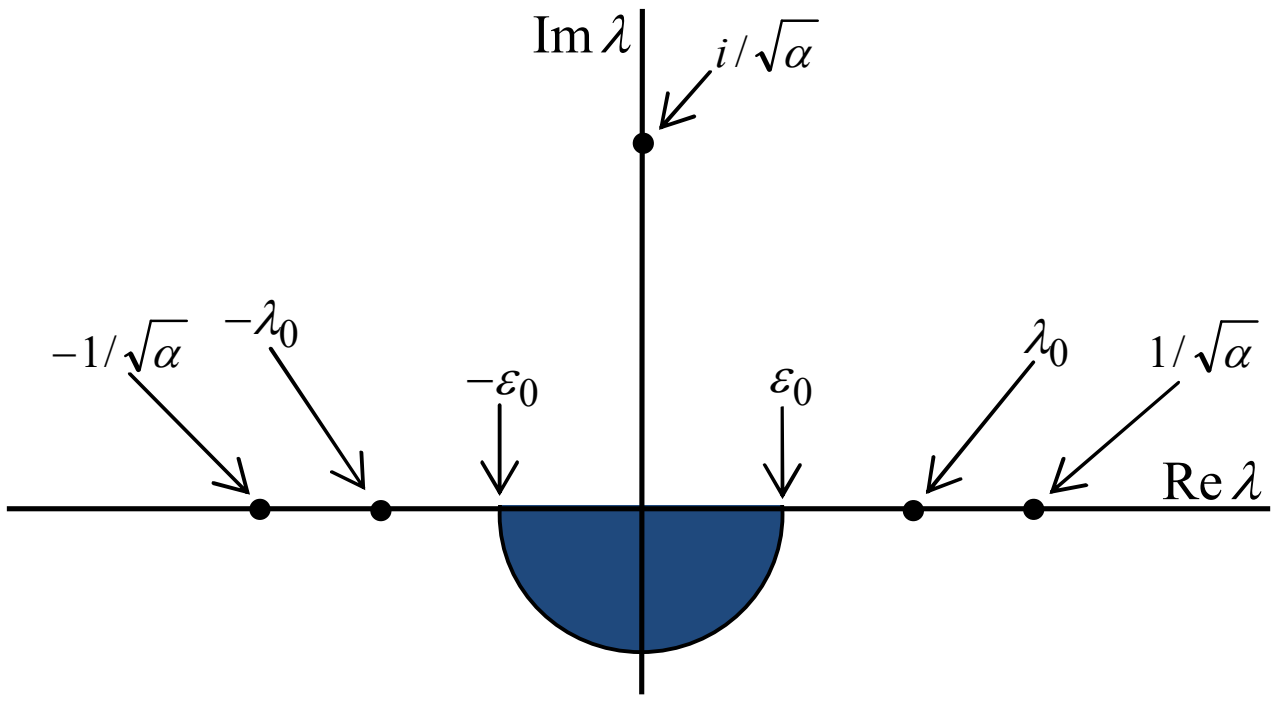

If $c < \beta$, in the shaded semi-disk, $\left|e^{it\Omega(\lambda)}\right| \leq 1$, according to (5.5)

Keeping in mind the above remarks, we procced with the following lemmas concerning the asymptotic behavior of the integrals in the formulas (2.12), (3.9) and (4.2), as $t \to \infty$. We will see that the behavior of the solutions on the lines $\{x = ct\}$ depends on whether $c > \beta$, $c = \beta$ or $c < \beta$. We will study also the behavior of the solutions on the lines $\{x = x_0\}$, for a fixed $x_0 > 0$.

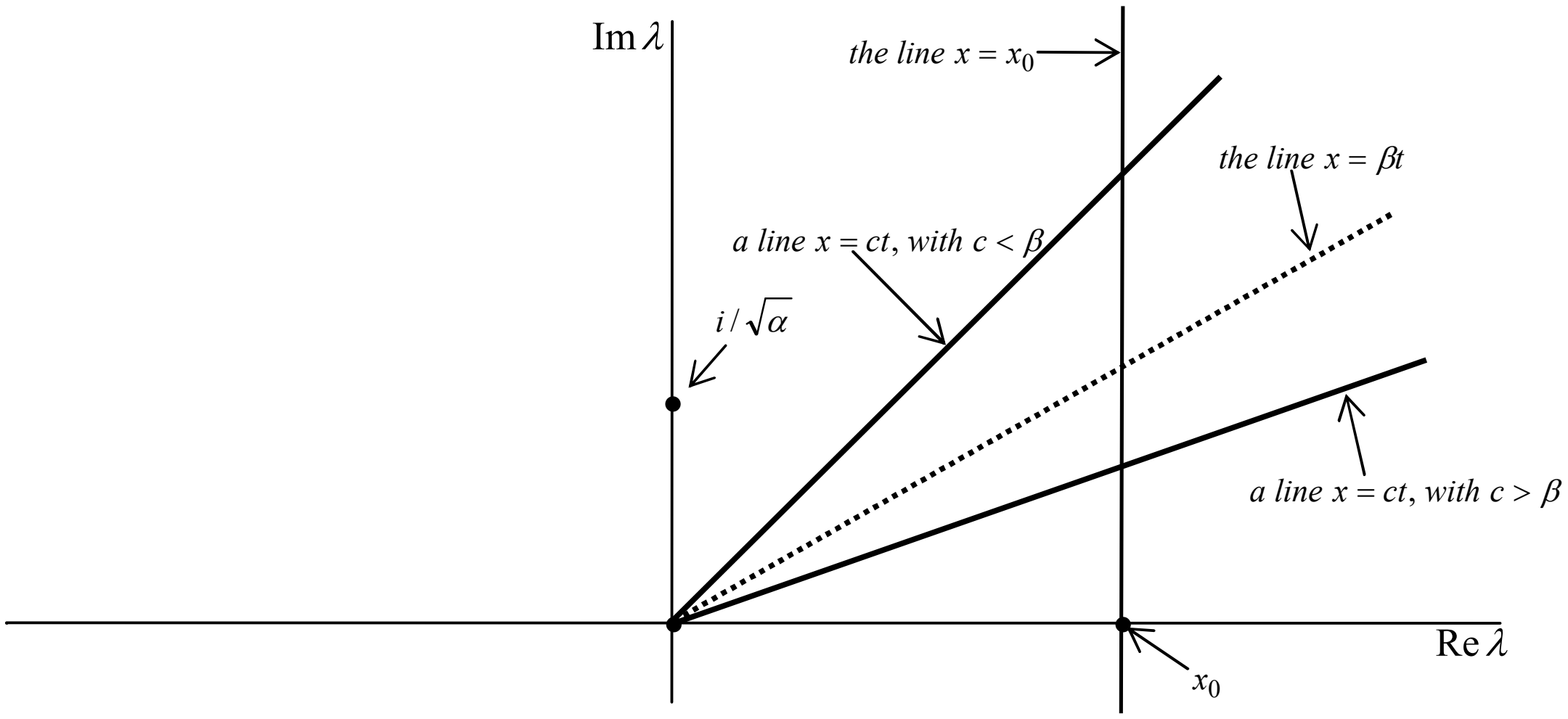

**Lemma 5.1** *For the function* $\mathbb{I}(x,t) = \int_{-\infty}^{\infty} e^{i\lambda x - \omega(\lambda)t} \hat{u}_0(\lambda) d\lambda$, *we have*

*1st If* $c > \beta$ *then* $\mathbb{I}(x,t) \in \mathcal{S}(\{x = ct\})$. (5.6)

*2nd If* $0 < c < \beta$ *then*

$$\mathbb{I}(x,t)\Big|_{x=ct} = \frac{2\sqrt{2\pi}}{\sqrt{\Omega''(\lambda_0)}} \operatorname{Re}\{\hat{u}_0(\lambda_0) e^{i[t\Omega(\lambda_0)+\pi/4]}\} \frac{1}{\sqrt{t}} + \mathrm{O}(1/t), \text{ as } t \to \infty. \tag{5.7}$$

*More generally, for every* $n$, $m$,

$$\left.\frac{\partial^{n+m}\mathbb{I}(x,t)}{\partial x^n \partial t^m}\right|_{x=ct} = \frac{2\sqrt{2\pi}}{\sqrt{\Omega''(\lambda_0)}} \frac{(-\beta)^m \lambda_0^{n+m}}{(1+\alpha\lambda_0^2)^m} \operatorname{Re}\{i^{n+m}\hat{u}_0(\lambda_0) e^{i[t\Omega(\lambda_0)+\pi/4]}\} \frac{1}{\sqrt{t}} + \mathrm{O}(1/t). \tag{5.8}$$

*3rd*

$$\mathbb{I}(x,t)\Big|_{x=\beta t} = \frac{\sqrt{3}\Gamma(4/3)}{\sqrt[3]{\alpha\beta}} \left[\int_0^{\infty} u_0(y)dy\right] \frac{1}{t^{1/3}} + \mathrm{O}(1/t^{2/3}). \tag{5.9}$$

*4th For fixed* $x_0 > 0$ *and for every* $n$, $m$,

$$\left.\frac{\partial^{n+m}\mathbb{I}(x,t)}{\partial x^n \partial t^m}\right|_{x=x_0} = \frac{\sqrt{\pi}}{\sqrt{\beta\sqrt{\alpha}}} \frac{(-\beta)^m}{2^{m-2}\alpha^{(n+m)/2}} \operatorname{Re}\{i^{n+m}\hat{u}_0(1/\sqrt{\alpha}) e^{i\{(x_0/\sqrt{\alpha})+[-\beta t/(2\sqrt{\alpha})]+(\pi/4)\}}\} \frac{1}{\sqrt{t}} + \mathrm{O}(1/t). \tag{5.10}$$

**Proof of 1st part** In view of (2.19), and with $M$ sufficiently large,

$$\begin{aligned}
(it)\left.\frac{\partial^{n+m}\mathbb{I}(x,t)}{\partial x^n \partial t^m}\right|_{x=ct} &= \int_{-1/\sqrt{\alpha}}^{1/\sqrt{\alpha}} \frac{d}{d\lambda}[e^{it\Omega(\lambda)}][\rho(\lambda)(i\lambda)^n(-\omega)^m \hat{u}_0(\lambda)]d\lambda \\
&\quad + \sum_{k=1}^{M} u_0^{(k-1)}(0) \int_{\lambda\in\gamma} \frac{d}{d\lambda}[e^{it\Omega(\lambda)}]\left[\rho(\lambda)\frac{(-\omega)^m}{(i\lambda)^{k-n}}\right]d\lambda \\
&\quad + \left(\int_{-\infty}^{-1/\sqrt{\alpha}} + \int_{1/\sqrt{\alpha}}^{\infty}\right) \frac{d}{d\lambda}[e^{it\Omega(\lambda)}]\left[\rho(\lambda)(-\omega)^m (u_0^{(M)})\hat{\ }(\lambda)\frac{1}{(i\lambda)^{M-n}}\right]d\lambda,
\end{aligned} \tag{5.11}$$

where we have set

$$\rho(\lambda) := \frac{1}{\frac{d}{d\lambda}[\Omega(\lambda)]} = \frac{(1+\alpha\lambda^2)^2}{(c\alpha^2)\lambda^4 + \alpha(2c+\beta)\lambda^2 + (c-\beta)}.$$

(Since $c > \beta$, $(c\alpha^2)\lambda^4 + \alpha(2c+\beta)\lambda^2 + (c-\beta) \neq 0$ for $\lambda \in \mathbb{R} \cup \gamma$, with an appropriate choice of $\gamma$.)

Integrating by parts, we obtain

$$(it)\left.\frac{\partial^{n+m}\mathbb{I}(x,t)}{\partial x^n \partial t^m}\right|_{x=ct} = -\int_{-1/\sqrt{\alpha}}^{1/\sqrt{\alpha}} [e^{it\Omega(\lambda)}]\frac{d}{d\lambda}[\rho(\lambda)(i\lambda)^n(-\omega)^m \hat{u}_0(\lambda)]d\lambda$$

$$-\sum_{k=1}^{M} u_0^{(k-1)}(0) \int_{\lambda\in\gamma} [e^{it\Omega(\lambda)}] \frac{d}{d\lambda}\left[\rho(\lambda)\frac{(-\omega)^m}{(i\lambda)^{k-n}}\right] d\lambda$$

$$-\left(\int_{-\infty}^{-1/\sqrt{\alpha}} + \int_{1/\sqrt{\alpha}}^{\infty}\right)[e^{it\Omega(\lambda)}]\frac{d}{d\lambda}\left[\rho(\lambda)(-\omega)^m (u_0^{(M)}\hat{)}(\lambda)\frac{1}{(i\lambda)^{M-n}}\right]d\lambda . \tag{5.12}$$

(It is important to notice that, in the integration by parts processes, the terms, which come from the intermediate evaluations at the endpoints, cancel each other.)

Since, in view of (5.2), $\left|e^{it\Omega(\lambda)}\right| \le 1$ for $\lambda \in \mathbb{R} \cup \gamma$, (5.12) implies

$$\sup_{t>0}\left|(it)\left.\frac{\partial^{n+m}\mathbb{I}(x,t)}{\partial x^n \partial t^m}\right|_{x=ct}\right| < \infty .$$

The general case of (5.6) follows by repeated integration by parts.

**Proof of 2nd part** Here $c < \beta$. Let us write

$$\left.\mathbb{I}(x,t)\right|_{x=ct} = \int_{-1/\sqrt{\alpha}}^{0} e^{it\Omega(\lambda)}\hat{u}_0(\lambda)d\lambda + \int_{0}^{1/\sqrt{\alpha}} e^{it\Omega(\lambda)}\hat{u}_0(\lambda)d\lambda + u_0(0)\int_{\gamma} e^{it\Omega(\lambda)}\frac{d\lambda}{i\lambda} + \left(\int_{-\infty}^{-1/\sqrt{\alpha}} + \int_{1/\sqrt{\alpha}}^{\infty}\right) e^{it\Omega(\lambda)}(u_0'\hat{)}(\lambda)\frac{d\lambda}{i\lambda} . \tag{5.13}$$

Integrating by parts, we obtain

$$\left(\int_{-\infty}^{-1/\sqrt{\alpha}} + \int_{1/\sqrt{\alpha}}^{\infty}\right) e^{it\Omega(\lambda)}(u_0'\hat{)}(\lambda)\frac{d\lambda}{i\lambda} = \frac{1}{it}\left(\int_{-\infty}^{-1/\sqrt{\alpha}} + \int_{1/\sqrt{\alpha}}^{\infty}\right)\frac{d}{d\lambda}[e^{it\Omega(\lambda)}]\left[\rho(\lambda)\frac{(u_0'\hat{)}(\lambda)}{i\lambda}\right]d\lambda = \mathrm{O}(1/t), \tag{5.14}$$

where we used the fact that $\left|e^{it\Omega(\lambda)}\right| \le 1$, for $\lambda \in \mathbb{R}$.

Similarly, since $\left|e^{it\Omega(\lambda)}\right| \le 1$ for $\lambda \in \gamma$,

$$\int_{\gamma} e^{it\Omega(\lambda)}\frac{d\lambda}{i\lambda} = \mathrm{O}(1/t) . \tag{5.15}$$

On the other hand, since

$$\Omega'(\pm\lambda_0) = 0,\ \ \Omega'(\lambda) \ne 0 \text{ for } \lambda \in \left[-\tfrac{1}{\sqrt{\alpha}}, \tfrac{1}{\sqrt{\alpha}}\right] - \{\pm\lambda_0\},\ \Omega''(\lambda_0) > 0 \text{ and } \Omega''(-\lambda_0) = -\Omega''(\lambda_0) < 0,$$

by the stationary phase method (see (5.17), below), we find that

$$\int_{-1/\sqrt{\alpha}}^{0} e^{it\Omega(\lambda)}\hat{u}_0(\lambda)d\lambda \approx \frac{\sqrt{2\pi}\hat{u}_0(-\lambda_0)}{\sqrt{\Omega''(\lambda_0)}}\frac{1}{\sqrt{t}}e^{-i[t\Omega(\lambda_0)+\pi/4]} \text{ and } \int_{0}^{1/\sqrt{\alpha}} e^{it\Omega(\lambda)}\hat{u}_0(\lambda)d\lambda \approx \frac{\sqrt{2\pi}\hat{u}_0(\lambda_0)}{\sqrt{\Omega''(\lambda_0)}}\frac{1}{\sqrt{t}}e^{i[t\Omega(\lambda_0)+\pi/4]} . \tag{5.16}$$

Thus, (5.7) follows from (5.13), (5.14), (5.15) and (5.16).

Similarly, to prove (5.8), we use (2.19), with sufficiently large $M$, we set $x = ct$, we integrate by parts in the integrals $\int\limits_{\lambda\in\gamma} \cdots d\lambda$, $\int\limits_{-\infty}^{-1/\sqrt{\alpha}} \cdots d\lambda$ and $\int\limits_{1/\sqrt{\alpha}}^{\infty} \cdots d\lambda$, and we apply the stationary phase method to the integrals $\int\limits_{-1/\sqrt{\alpha}}^{0} \cdots d\lambda$ and $\int\limits_{0}^{1/\sqrt{\alpha}} \cdots d\lambda$.

*Riminder* The version of the stationary phase method that we used is the following:

If $I$ is a finite open interval, $\mu_0 \in I$, $\Omega'(\mu) \ne 0$ for $\mu \in \bar{I} - \{\mu_0\}$, $\Omega'(\mu_0) = 0$ and $\Omega''(\mu_0) \ne 0$, then

$$\int_{I} e^{it\Omega(\mu)}h(\mu)d\mu = \sqrt{2\pi}\,\frac{h(\mu_0)e^{sign[\Omega''(\mu_0)]i\pi/4}}{\left|\Omega''(\mu_0)\right|^{1/2}}e^{it\Omega(\mu_0)}\frac{1}{\sqrt{t}} + \mathrm{O}(1/t),\ \ t \to +\infty . \tag{5.17}$$

The function $h$ is assumed to be sufficiently smooth in $\bar{I} = closure(I)$.

**Proof of 3rd part** This time $\left.\mathbb{I}(x,t)\right|_{x=\beta t} = \int_{-\infty}^{\infty} e^{i\lambda\beta t - \omega(\lambda)t}\hat{u}_0(\lambda)d\lambda$ and the phase function is $\Omega(\lambda) = \lambda\beta - \dfrac{\beta\lambda}{1+\alpha\lambda^2}$. Thus the proof is similar to the proof of the 2nd part, using the following version of the stationary phase method, with $\mu_0 = 0$: If $I$ is a finite open interval, $\mu_0 \in I$, $\Omega'(\mu) \ne 0$ for $\mu \in \bar{I} - \{\mu_0\}$, $\Omega'(\mu_0) = \Omega''(\mu_0) = 0$ and $\Omega'''(\mu_0) > 0$, then

$$\int_I e^{it\Omega(\mu)} h(\mu) d\mu = \sqrt{3}\Gamma(4/3) \left[ \frac{6}{\Omega'''(\mu_0)} \right]^{1/3} h(\mu_0) e^{it\Omega(\mu_0)} \frac{1}{t^{1/3}} + O(1/t^{2/3}), \quad t \to +\infty. \tag{5.18}$$

The function $h$ is assumed to be sufficiently smooth in $\bar{I} = closure(I)$.
(In this case, (5.18) is applied with $\mu_0 = 0$, in view of (5.4).)

**Proof of 4th part** Let us write the following version of (2.19), with sufficiently large $M$ :

$$\left. \frac{\partial^{n+m} \mathbb{I}(x,t)}{\partial x^n \partial t^m} \right|_{x=x_0} = \left( \int_{-2/\sqrt{\alpha}}^{0} + \int_{0}^{2/\sqrt{\alpha}} \right) e^{-\omega(\lambda)t} [e^{i\lambda x_0} (i\lambda)^n (-\omega)^m \hat{u}_0(\lambda)] d\lambda$$

$$+ \sum_{k=1}^{M} u_0^{(k-1)}(0) \int_{\mathcal{K}} e^{-\omega(\lambda)t} \left[ \frac{e^{i\lambda x_0} (-\omega)^m}{(i\lambda)^{k-n}} \right] d\lambda + \left( \int_{-\infty}^{-2/\sqrt{\alpha}} + \int_{2/\sqrt{\alpha}}^{\infty} \right) e^{-\omega(\lambda)t} \left[ (u_0^{(M)})\hat{\ }(\lambda) \frac{e^{i\lambda x_0} (-\omega)^m}{(i\lambda)^{M-n}} \right] d\lambda, \tag{5.19}$$

where $\mathcal{K}$ is a simple contour, which starts at the point $\lambda = 2/\sqrt{\alpha}$, ends at the point $\lambda = -2/\sqrt{\alpha}$ and lies in the domain $\{\operatorname{Im}\lambda > 0, |\lambda| > 1/\sqrt{\alpha}\}$.

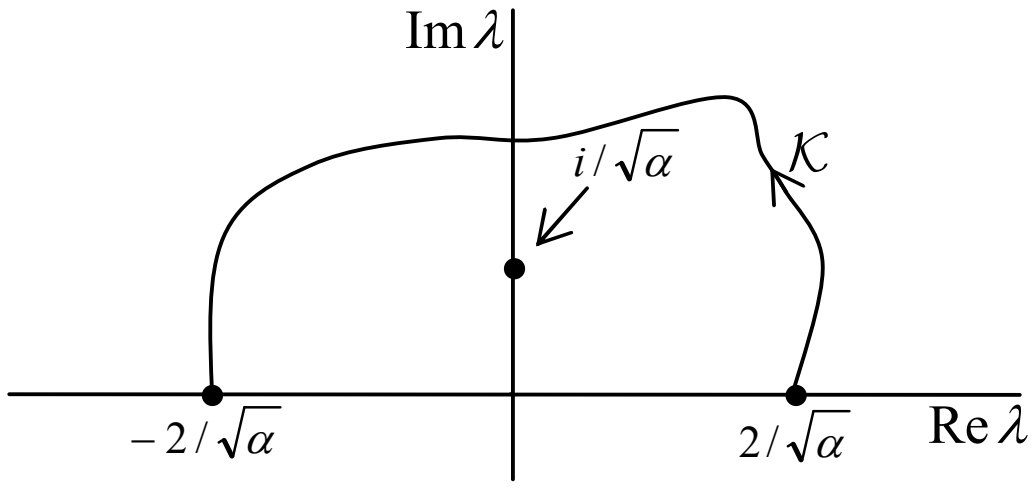

Figure 11 A typical contour $\mathcal{K}$

Integrating by parts in the integrals $\int_{\mathcal{K}} \cdots d\lambda$, $\int_{-\infty}^{-2/\sqrt{\alpha}} \cdots d\lambda$ and $\int_{2/\sqrt{\alpha}}^{\infty} \cdots d\lambda$, and applying the stationary phase method (formula (5.17)) to the integrals $\int_{-2/\sqrt{\alpha}}^{0} \cdots d\lambda$ and $\int_{0}^{2/\sqrt{\alpha}} \cdots d\lambda$, with phase function $\phi(\lambda) := -\omega(\lambda)/i = -\beta\lambda/(1+\alpha\lambda^2)$, we easily obtain (5.10). In this respect, let us notice also that

$$\phi'(\lambda) = \frac{-\beta(1-\alpha\lambda^2)}{(1+\alpha\lambda^2)^2}, \ \phi''(\lambda) = \frac{2\alpha\beta\lambda(3-\alpha\lambda^2)}{(1+\alpha\lambda^2)^3}, \ \phi'(\lambda) = 0 \Leftrightarrow \lambda = \pm 1/\sqrt{\alpha}, \ \phi''(1/\sqrt{\alpha}) = \frac{\beta\sqrt{\alpha}}{2}, \ \phi(1/\sqrt{\alpha}) = \frac{-\beta}{2\sqrt{\alpha}}.$$

**Lemma 5.2** *For the function* $\mathbb{I}_0(x,t) = \int_{\mathcal{C}} \frac{e^{i\lambda x - \omega(\lambda)t}}{\alpha\lambda^2} \hat{u}_0(1/(\alpha\lambda)) d\lambda$, *we have*

*1st For* $c > \beta$, $\mathbb{I}_0(x,t) \in \mathcal{S}(\{x = ct\})$. (5.20)

*2nd For* $0 < c < \beta$,

$$\left. \mathbb{I}_0(x,t) \right|_{x=ct} = -2\pi u_0(0) + \frac{2\sqrt{2\pi}}{\alpha\lambda_0^2 \sqrt{\Omega''(\lambda_0)}} \operatorname{Re}\{\hat{u}_0(1/(\alpha\lambda_0)) e^{i[t\Omega(\lambda_0)+\pi/4]}\} \frac{1}{\sqrt{t}} + O(1/t) \tag{5.21}$$

*and, if* $n \geq 1$ *or* $m \geq 1$,

$$\left. \frac{\partial^{n+m} \mathbb{I}_0(x,t)}{\partial x^n \partial t^m} \right|_{x=ct} = \frac{2\sqrt{2\pi}}{\alpha\sqrt{\Omega''(\lambda_0)}} \frac{(-\beta)^m \lambda_0^{n+m-2}}{(1+\alpha\lambda_0^2)^m} \operatorname{Re}\{i^{n+m} \hat{u}_0(1/(\alpha\lambda_0)) e^{i[t\Omega(\lambda_0)+\pi/4]}\} \frac{1}{\sqrt{t}} + O(1/t). \tag{5.22}$$

*3rd*
$$\left. \mathbb{I}_0(x,t) \right|_{x=\beta t} = -2\pi u_0(0) - \frac{\sqrt{3}\Gamma(4/3)}{\sqrt[3]{\alpha\beta}} \alpha u_0'(0) \frac{1}{t^{1/3}} + O(1/t^{2/3}). \tag{5.23}$$

*4th For fixed* $x_0 > 0$,

$$\left. \mathbb{I}_0(x,t) \right|_{x=x_0} = -2\pi u_0(0) + \frac{4\sqrt{\pi}}{\sqrt{\beta\sqrt{\alpha}}} \operatorname{Re}\left[ \hat{u}_0(1/(\sqrt{\alpha})) e^{i\{(x_0/\sqrt{\alpha})+[-\beta t/(2\sqrt{\alpha})]+(\pi/4)\}} \right] \frac{1}{\sqrt{t}} + O(1/t) \tag{5.24}$$

*and, if* $n \geq 1$ *or* $m \geq 1$,

$$\left.\frac{\partial^{n+m}\mathbb{I}_0(x,t)}{\partial x^n \partial t^m}\right|_{x=x_0} = \frac{\sqrt{\pi}}{\sqrt{\beta\sqrt{\alpha}}} \frac{(-\beta)^m}{2^{m-2}\alpha^{(n+m)/2}} \operatorname{Re}\left[ i^{n+m}\hat{u}_0(1/(\sqrt{\alpha}))e^{i\{(x_0/\sqrt{\alpha})+[-\beta t/(2\sqrt{\alpha})]+(\pi/4)\}} \right] \frac{1}{\sqrt{t}} + \mathrm{O}(1/t). \quad (5.25)$$

**Proof** Since the integrand of $\mathbb{I}_0(x,t)$ is singular at the point $\lambda = 0$, we choose the contour

$$\mathcal{C} = \left[-\tfrac{2}{\sqrt{\alpha}}, -\varepsilon\right] - \eta_\varepsilon + \left[\varepsilon, \tfrac{2}{\sqrt{\alpha}}\right] + \mathcal{K} \text{ (fig. 12)}$$

where $\eta_\varepsilon$ is the semicircle $\eta_\varepsilon = \varepsilon e^{i\theta}$, $0 \le \theta \le \pi$, with $\varepsilon > 0$ and sufficiently small, and $\mathcal{K}$ is as in the proof of Lemma 5.1, and we write

$$\left.\mathbb{I}_0(x,t)\right|_{x=ct} = \left( \int_{-2/\sqrt{\alpha}}^{-\varepsilon} + \int_{\varepsilon}^{2/\sqrt{\alpha}} \right) \left[ e^{it\Omega(\lambda)} \frac{1}{\alpha\lambda^2} \hat{u}_0(1/(\alpha\lambda))d\lambda \right] - \int_{\eta_\varepsilon} e^{it\Omega(\lambda)} \frac{1}{\alpha\lambda^2} \hat{u}_0(1/(\alpha\lambda))d\lambda$$

$$+ \int_{\mathcal{K}} e^{it\Omega(\lambda)} \frac{1}{\alpha\lambda^2} \hat{u}_0(1/(\alpha\lambda))d\lambda. \quad (5.26)$$

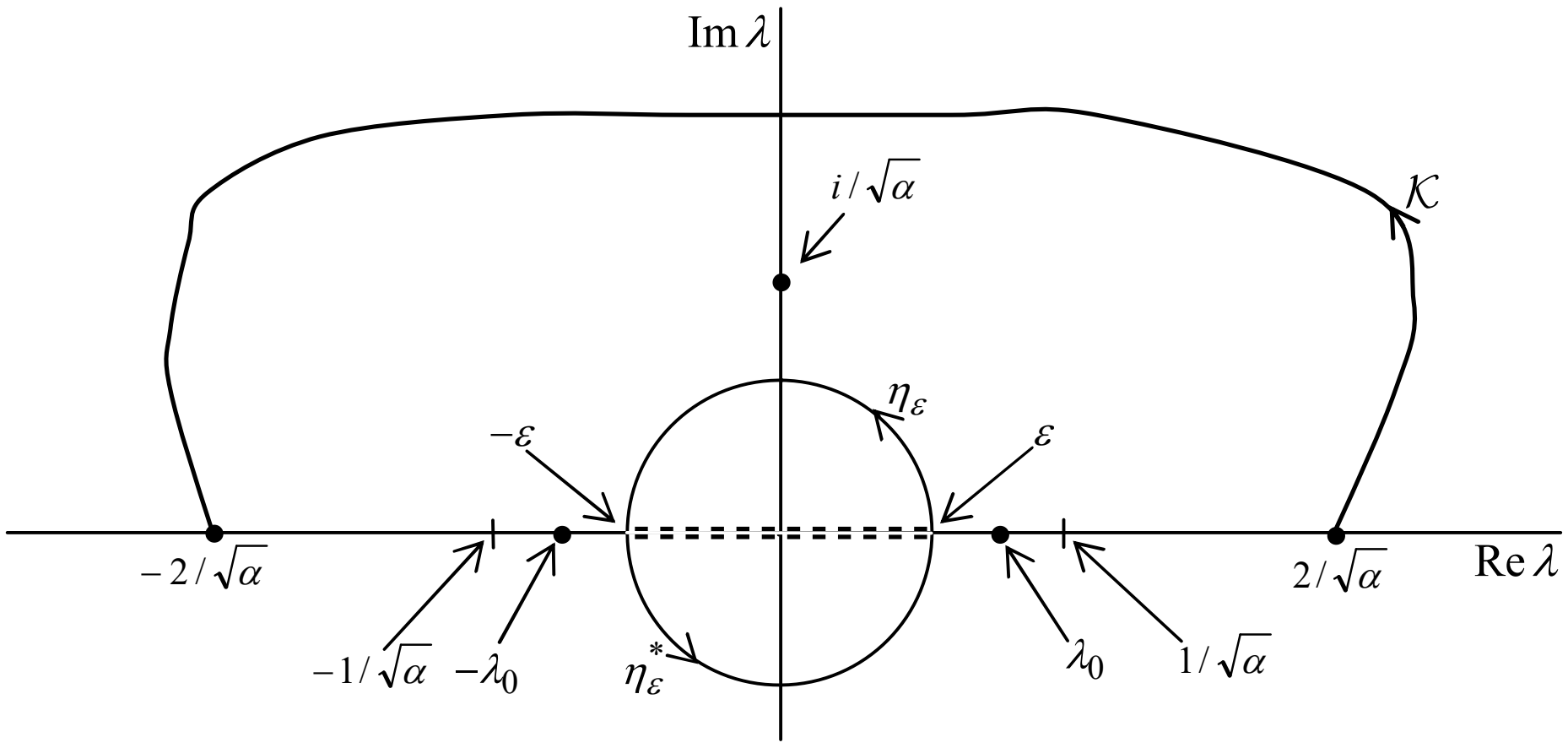

Figure 12 The contour $\mathcal{C} = \left[-\tfrac{2}{\sqrt{\alpha}}, -\varepsilon\right] - \eta_\varepsilon + \left[\varepsilon, \tfrac{2}{\sqrt{\alpha}}\right] + \mathcal{K}$ used in (5.26), while the semicircle $\eta_\varepsilon^*$ is used in (5.28)

**Proof of 1$^{st}$ part** Choosing $0 < \varepsilon < r_0$ ($r_0$ is as in (5.3)), using (5.26), (5.2) and (5.3), the proof of (5.20) is similar to the proof of (5.6).

**Proof of 2$^{nd}$ part** For $\operatorname{Im}\mu \le 0$, $\mu \ne 0$,

$$\hat{u}_0(\mu) = \frac{u_0(0)}{i\mu} + \frac{u_0'(0)}{(i\mu)^2} + \frac{1}{(i\mu)^2} \int_{y=0}^{\infty} e^{-i\mu y} u_0^{(2)}(y)dy.$$

It follows that, for $\operatorname{Im}\lambda \ge 0$, $\lambda \ne 0$,

$$\frac{1}{a\lambda^2}\hat{u}_0(1/(\alpha\lambda)) = -i\frac{u_0(0)}{\lambda} - \alpha u_0'(0) - \alpha \int_{y=0}^{\infty} e^{-iy/(\alpha\lambda)} u_0^{(2)}(y)dy$$

$$= -i\frac{u_0(0)}{\lambda} - \alpha u_0'(0) - \alpha\xi_0(\lambda), \quad (5.27)$$

where

$$\xi_0(\lambda) := \begin{cases} \int_0^\infty e^{-iy/(\alpha\lambda)} u_0^{(2)}(y)dy & \textit{if } \lambda \ne 0, \operatorname{Im}\lambda \ge 0 \\ 0 & \textit{if } \lambda = 0. \end{cases}$$

It is easy to see that $\xi_0(\lambda)$ is $C^\infty$ in $\{\lambda \in \mathbb{C}: \operatorname{Im}\lambda \ge 0\}$ and analytic in $\{\lambda \in \mathbb{C}: \operatorname{Im}\lambda > 0\}$.
Now, in view of (5.27),

$$\int_{\eta_\varepsilon} e^{it\Omega(\lambda)} \frac{1}{\alpha\lambda^2} \hat{u}_0(1/(\alpha\lambda))d\lambda = 2\pi u_0(0) + \int_{-\varepsilon}^{\varepsilon} e^{it\Omega(\lambda)} [\alpha u_0'(0) + \alpha\xi_0(\lambda)]d\lambda - \int_{\eta_\varepsilon^*} e^{it\Omega(\lambda)} \left[ -i\frac{u_0(0)}{\lambda} \right] d\lambda, \quad (5.28)$$

where $\eta_\varepsilon^*$ is the semicircle $\eta_\varepsilon^* = \varepsilon e^{i\theta}$, $\pi \le \theta \le 2\pi$. Substituting (5.28) in (5.26), we obtain

$$\mathbb{I}_0(x,t)\Big|_{x=ct} = -2\pi u_0(0) + \left( \int_{-2/\sqrt{\alpha}}^{-\varepsilon} + \int_{\varepsilon}^{2/\sqrt{\alpha}} \right) e^{it\Omega(\lambda)} \frac{1}{\alpha\lambda^2} \hat{u}_0(1/(\alpha\lambda)) d\lambda - \int_{-\varepsilon}^{\varepsilon} e^{it\Omega(\lambda)} [\alpha u_0{}'(0) + \alpha \xi_0(\lambda)] d\lambda$$

$$+ \int_{\eta_\varepsilon^*} e^{it\Omega(\lambda)} \left[ -i \frac{u_0(0)}{\lambda} \right] d\lambda + \int_{\mathcal{K}} e^{it\Omega(\lambda)} \frac{1}{\alpha\lambda^2} \hat{u}_0(1/(\alpha\lambda)) d\lambda . \quad (5.29)$$

Now choosing $\varepsilon < \varepsilon_0$, integrating by parts in the integrals $\int_{-\varepsilon}^{\varepsilon} \cdots d\lambda$, $\int_{\eta_\varepsilon^*} \cdots d\lambda$, $\int_{\mathcal{K}} \cdots d\lambda$, using (5.2) and (5.5), and applying the stationary phase method to the integrals $\int_{-2/\sqrt{\alpha}}^{-\varepsilon} \cdots d\lambda$ and $\int_{\varepsilon}^{2/\sqrt{\alpha}} \cdots d\lambda$, we see that (5.29) implies (5.21).

The proof of (5.22) is similar.

**Proof of $3^{rd}$ part** It is similar to the proof of the $2^{nd}$ part, it is based on (5.27) and uses the stationary phase method as in the proof of the $3^{rd}$ part of Lemma 5.1.

**Proof of $4^{th}$ part** It is similar to the proof of the $4^{th}$ part of Lemma 5.1 and it is based, in part, on (5.27) and a formula for $\mathbb{I}_0(x,t)\big|_{x=x_0}$, analogous to (5.29). This time it suffices to choose $\varepsilon < 1/\sqrt{\alpha}$, so that $\left| e^{-\omega(\lambda)t} \right| \le 1$ for $\lambda \in \eta_\varepsilon^*$.

**Lemma 5.3** *For the function* $\mathbb{G}_0(x,t) = \int_{\mathcal{C}} e^{i\lambda x - \omega(\lambda)t} \frac{1-\alpha\lambda^2}{(1+\alpha\lambda^2)^2} \tilde{g}_0(\omega(\lambda),t) d\lambda$, *we have*

$1^{st}$ *If* $c > \beta$ *and* $\int_0^\infty t^\ell |g_0(t)| dt < \infty$, *for some* $\ell \in \mathbb{N} \cup \{0\}$, *then*

$$\sup_{t>0} \left| t^k \mathbb{G}_0(x,t)\Big|_{x=ct} \right| < \infty, \text{ for } k = 0,1,2,...,\ell . \quad (5.30)$$

$2^{nd}$ *If* $c > \beta$ *and* $g_0(t) \in \mathcal{S}([0,\infty))$ *then* $\mathbb{G}_0(x,t) \in \mathcal{S}(\{x = ct\})$. (5.31)

$3^{rd}$ *If* $c < \beta$ *and* $support(g_0) \subset [0,T]$ *then*

$$\frac{\partial^{n+m} \mathbb{G}_0(x,t)}{\partial x^n \partial t^m}\Bigg|_{x=ct} = \frac{2\sqrt{2\pi}}{\sqrt{\Omega''(\lambda_0)}} \frac{(1-\alpha\lambda_0^2)(-\beta)^m \lambda_0^{n+m}}{(1+\alpha\lambda_0^2)^{m+2}} \operatorname{Re} \left\{ i^{n+m} e^{i[t\Omega(\lambda_0)+\pi/4]} \int_0^T g_0(\tau) e^{\omega(\lambda_0)} d\tau \right\} \frac{1}{\sqrt{t}} + \mathrm{O}(1/t) . \quad (5.32)$$

$4^{th}$ *If* $support(g_0) \subset [0,T]$ *then*

$$\mathbb{G}_0(x,t)\Big|_{x=\beta t} = \frac{\sqrt{3}\Gamma(4/3)}{\sqrt[3]{\alpha\beta}} \left[ \int_0^T g_0(\tau) d\tau \right] \frac{1}{t^{1/3}} + \mathrm{O}(1/t^{2/3}) . \quad (5.33)$$

$5^{th}$ *If* $support(g_0) \subset [0,T]$ *then, for fixed* $x_0 > 0$,

$$\frac{\partial^{n+m} \mathbb{G}_0(x,t)}{\partial x^n \partial t^m}\Bigg|_{x=x_0} = \mathrm{O}(1/t) . \quad (5.34)$$

**Proof of $1^{st}$ part** ***Step 1*** We consider first the case $\ell = 0$ and we write

$$\mathbb{G}_0(x,t)\Big|_{x=ct} = \int_{\mathcal{C}} e^{i\lambda ct} \frac{1-\alpha\lambda^2}{(1+\alpha\lambda^2)^2} \left[ \int_0^t e^{-\omega(\lambda)(t-\tau)} g_0(\tau) d\tau \right] d\lambda . \quad (5.35)$$

Choosing $\mathcal{C} = [-\frac{2}{\sqrt{\alpha}}, \frac{2}{\sqrt{\alpha}}] + \mathcal{K}$ (where $\mathcal{K}$ is as in Lemma 5.1, fig. 11), and noticing that

$$\left| e^{-\omega(\lambda)(t-\tau)} \right| \le 1, \text{ for } \lambda \in \mathcal{C} \text{ and } \tau \le t ,$$

we see that the absolute value of the integral in the RHS of (5.35) is

$$\le \int_{\mathcal{C}} \left| \frac{1-\alpha\lambda^2}{(1+\alpha\lambda^2)^2} \right| \left[ \int_{\tau=0}^{\infty} |g_0(\tau)| d\tau \right] |d\lambda| = \left[ \int_0^\infty |g_0(\tau)| d\tau \right] \left[ \int_{\mathcal{C}} \left| \frac{1-\alpha\lambda^2}{(1+\alpha\lambda^2)^2} \right| |d\lambda| \right] ,$$

and this is (5.30) when $\ell = 0$.

***Step 2*** We consider now the case $\ell = 1$ and $k = 1$, and we write – integrating by parts –

$$
\begin{aligned}
it\mathbb{G}_0(x,t)\Big|_{x=ct} &= \int_{\mathcal{C}} \frac{d}{d\lambda}[e^{it\Omega(\lambda)}]\left[\rho(\lambda)\frac{1-\alpha\lambda^2}{(1+\alpha\lambda^2)^2}\int_0^t e^{\omega(\lambda)\tau}g_0(\tau)d\tau d\lambda\right] \\
&= -\int_{\mathcal{C}} e^{it\Omega(\lambda)}\frac{d}{d\lambda}\left\{\rho(\lambda)\frac{1-\alpha\lambda^2}{(1+\alpha\lambda^2)^2}\right\}\int_0^t e^{\omega(\lambda)\tau}g_0(\tau)d\tau d\lambda \\
&\qquad\qquad -\int_{\mathcal{C}} e^{it\Omega(\lambda)}\rho(\lambda)\frac{1-\alpha\lambda^2}{(1+\alpha\lambda^2)^2}\frac{d\omega(\lambda)}{d\lambda}\int_0^t e^{\omega(\lambda)\tau}\tau g_0(\tau)d\tau d\lambda .
\end{aligned}
$$

Noticing that

$$
\left|e^{it\Omega(\lambda)}\int_0^t e^{\omega(\lambda)\tau}\tau g_0(\tau)d\tau d\lambda\right| \le \left(\sup_{\lambda\in\mathcal{C}} e^{-ctr\sin\theta}\right)\int_0^t \left|e^{-\omega(\lambda)(t-\tau)}\right|\left|\tau g_0(\tau)\right|d\tau \le \int_0^\infty \left|\tau g_0(\tau)\right|d\tau \text{, for } t>0 \text{ and } \lambda\in\mathcal{C},
$$

we easily obtain (5.30) when $\ell = 1$ and $k = 1$.

***Step 3*** Continuing in this way, we easily complete the proof of (5.30) in the general case.

**Proof of $2^{nd}$ part** The assumption on $g_0(t)$ implies, in particular, that

$$
\sup_{t>0}\left|\frac{d^m g_0(t)}{dt^m}\right| < \infty \text{ and } \int_0^\infty t^\ell \left|g_0(t)\right|dt < \infty \textit{, for every } m \textit{ and } \ell . \tag{5.36}
$$

Using (5.36), we can make estimations similar to the ones made in the $1^{st}$ part, and then (5.31) follows analogously.

**Proof of $3^{rd}$ part** The proof of (5.32) is similar to the proofs of (5.7) and (5.8).

**Proof of $4^{th}$ part** It is similar to the proof of (5.32) and it is based on the stationary phase method as in the proof of the $3^{rd}$ part of Lemma 5.1.

**Proof of $5^{th}$ part** Noticing that

$$
\left.\frac{1-\alpha\lambda^2}{(1+\alpha\lambda^2)^2}\right|_{\lambda=\pm 1/\sqrt{\alpha}} = 0,
$$

we see that the proof of (5.34) is similar to the proof of (5.10).

**Lemma 5.4** *For the function* $\mathbb{I}_1(x,t) = \int_{\mathcal{C}} e^{i\lambda x-\omega(\lambda)t}\frac{1}{\alpha^2\lambda^4}\hat{u}_0(1/(\alpha\lambda))d\lambda$ *, we have*

$1^{st}$ *For* $c > \beta$, $\mathbb{I}_1(x,t)\in\mathcal{S}(\{x=ct\})$. (5.37)

$2^{nd}$ *For* $c < \beta$,

$$
\begin{aligned}
\mathbb{I}_1(x,t)\Big|_{x=ct} &= \frac{\pi(\beta-c)^2}{\alpha}u_0(0)t^2 + 2\pi(\beta-c)u_0'(0)t + 2\pi\alpha u_0''(0) \\
&\qquad + \frac{2\sqrt{2\pi}}{\alpha^2\lambda_0^4\sqrt{\Omega''(\lambda_0)}}\operatorname{Re}\{\hat{u}_0(1/(\alpha\lambda_0))e^{i[t\Omega(\lambda_0)+\pi/4]}\}\frac{1}{\sqrt{t}} + \mathrm{O}(1/t).
\end{aligned} \tag{5.38}
$$

$3^{rd}$

$$
\mathbb{I}_1(x,t)\Big|_{x=\beta t} = 2\pi\alpha u_0''(0) + \frac{\sqrt{3}\Gamma(4/3)}{\sqrt[3]{\alpha\beta}}\alpha^2 u_0'''(0)\frac{1}{t^{1/3}} + \mathrm{O}(1/t^{2/3}). \tag{5.39}
$$

$4^{th}$ *For fixed* $x_0 > 0$,

$$
\begin{aligned}
\mathbb{I}_1(x,t)\Big|_{x=x_0} &= \frac{\pi}{\alpha}u_0(0)(\beta t-x_0)^2 + 2\pi u_0'(0)(\beta t-x_0) + 2\pi\alpha u_0''(0) \\
&\qquad + \frac{4\sqrt{\pi}}{\sqrt{\beta\sqrt{\alpha}}}\operatorname{Re}\{\hat{u}_0(1/\sqrt{\alpha})e^{i\{(x_0/\sqrt{\alpha})+[(-\beta t)/(2\sqrt{\alpha})]+(\pi/4)\}}\}\frac{1}{\sqrt{t}} + \mathrm{O}(1/t).
\end{aligned} \tag{5.40}
$$

**Proof of $1^{st}$ part** It is similar to the proof of the $1^{st}$ part of Lemma 5.2.

**Proof of $2^{nd}$ part** For $\operatorname{Im}\mu \le 0$, $\mu \ne 0$,

$$\hat{u}_0(\mu) = \frac{u_0(0)}{i\mu} + \frac{u_0'(0)}{(i\mu)^2} + \frac{u_0''(0)}{(i\mu)^3} + \frac{u_0'''(0)}{(i\mu)^4} + \frac{1}{(i\mu)^4} \int_{y=0}^{\infty} e^{-i\mu y} u_0^{(4)}(y)dy .$$

It follows that, for $\operatorname{Im}\lambda \geq 0$, $\lambda \neq 0$,

$$\frac{1}{\alpha^2\lambda^4}\hat{u}_0(1/(\alpha\lambda)) = -i\frac{u_0(0)}{\alpha\lambda^3} - \frac{u_0'(0)}{\lambda^2} + i\alpha\frac{u_0''(0)}{\lambda} + \alpha^2 u_0'''(0) + \alpha^2\xi_1(\lambda) \tag{5.41}$$

where

$$\xi_1(\lambda) := \begin{cases} \int_0^{\infty} e^{-iy/(\alpha\lambda)} u_0^{(4)}(y)dy & if \ \lambda \neq 0, \operatorname{Im}\lambda \geq 0 \\ 0 & if \ \lambda = 0. \end{cases}$$

The function $\xi_1(\lambda)$ is $C^\infty$ in $\{\lambda \in \mathbb{C}: \operatorname{Im}\lambda \geq 0\}$ and analytic in $\{\lambda \in \mathbb{C}: \operatorname{Im}\lambda > 0\}$.

Now, using (5.41) and making computations similar to ones in the proof of the $2^{\text{nd}}$ part of Lemma 5.2, we can prove (5.38).

**Proof of $3^{\text{rd}}$ part** It follows from (5.41) and the stationary phase method as in the proof of the $3^{\text{rd}}$ part of Lemma 5.2.

**Proof of $4^{\text{th}}$ part** It is similar to the proof of the $3^{\text{rd}}$ part of Lemma 5.2 and it is based, in part, on (5.41). This time it suffices to choose $\varepsilon < 1/\sqrt{\alpha}$, so that $\left|e^{-\omega(\lambda)t}\right| \leq 1$ for $\lambda \in \eta_\varepsilon^*$.

**Lemma 5.5** *For the function* $\mathbb{G}_1(x,t) = i\int\limits_{\mathcal{C}} e^{i\lambda x - \omega(\lambda)t} \frac{1-\alpha\lambda^2}{\lambda(1+\alpha\lambda^2)^2} \tilde{g}_1(\omega(\lambda),t)d\lambda$, *with* $support(g_1) \subset [0,T]$, *we have*

*$1^{st}$ If $c > \beta$ then* $\mathbb{G}_1(x,t) \in \mathcal{S}(\{x = ct\})$. (5.42)

*$2^{nd}$ If $c < \beta$ then*

$$\mathbb{G}_1(x,t)\Big|_{x=ct} = 2\pi\int_0^T g_1(\tau)d\tau - \frac{2\sqrt{2\pi}}{\sqrt{\Omega''(\lambda_0)}} \frac{1-\alpha\lambda_0^2}{\lambda_0(1+\alpha\lambda_0^2)^2} \operatorname{Im}\left\{ e^{i[t\Omega(\lambda_0)+\pi/4]} \int_{\tau=0}^T g_0(\tau)e^{\omega(\lambda_0)\tau}d\tau \right\} \frac{1}{\sqrt{t}} + \mathrm{O}(1/t). \tag{5.43}$$

*$3^{rd}$*

$$\mathbb{G}_1(x,t)\Big|_{x=\beta t} = 2\pi\int_0^T g_1(\tau)d\tau + \mathrm{O}(1/t). \tag{5.44}$$

*$4^{th}$ If* $support(g_0) \subset [0,T]$ *then, for fixed* $x_0 > 0$,

$$\mathbb{G}_1(x,t)\Big|_{x=x_0} = 2\pi\int_0^T g_1(\tau)d\tau + \mathrm{O}(1/t). \tag{5.45}$$

**Proof of $1^{\text{st}}$ part** Choosing

$$\mathcal{C} = \left[-\tfrac{2}{\sqrt{\alpha}}, -\varepsilon\right] - \eta_\varepsilon + \left[\varepsilon, \tfrac{2}{\sqrt{\alpha}}\right] + \mathcal{K} \text{ (fig. 12), with } 0 < \varepsilon < r_0,$$

as in the proof of the $1^{\text{st}}$ part of Lemma 5.2, and noticing that $\left|e^{i\lambda ct - \omega(\lambda)t}\right| \leq 1$, for $\lambda \in \mathcal{C}$, we obtain

$$\sup_{t>0}\left|\mathbb{G}_1(x,t)\Big|_{x=ct}\right| \leq \sup_{\substack{\lambda\in\mathcal{C} \\ 0\leq t\leq T}} \left|\tilde{g}_1(\omega(\lambda),t)\right| \int\limits_{\lambda\in\mathcal{C}} \left|\frac{1-\alpha\lambda^2}{\lambda(1+\alpha\lambda^2)^2}\right| |d\lambda|. \tag{5.46}$$

The general case follows by integrating by parts, as in the proof of the $1^{\text{st}}$ part of Lemma 5.1, and making estimations similar to (5.46).

**Proof of $2^{\text{nd}}$ part** Let us choose

$$\mathcal{C} = \left[-\tfrac{2}{\sqrt{\alpha}}, -\varepsilon\right] - \eta_\varepsilon + \left[\varepsilon, \tfrac{2}{\sqrt{\alpha}}\right] + \mathcal{K}, \text{ with } 0 < \varepsilon < \varepsilon_0,$$

so that $\left|e^{i\lambda ct - \omega(\lambda)t}\right| \leq 1$, for $\lambda \in \mathcal{C}' := [-\tfrac{2}{\sqrt{\alpha}}, -\varepsilon] + \eta_\varepsilon^* + [\varepsilon, \tfrac{2}{\sqrt{\alpha}}] + \mathcal{K}$. ($\eta_\varepsilon^*$ is as in the proof of Lemma 5.2.) Writing a formula for $\mathbb{G}_1(x,t)\Big|_{x=ct}$, analogous to (5.29), we can prove (5.43), by replacing the integral $\int_{\eta_\varepsilon} \cdots d\lambda$ by the quantity

$$\int\limits_{\eta_\varepsilon} e^{it\Omega(\lambda)} \frac{1-\alpha\lambda^2}{\lambda(1+\alpha\lambda^2)^2} \tilde{g}_1(\omega(\lambda),t)d\lambda = 2\pi i Res\left[ e^{it\Omega(\lambda)} \frac{1-\alpha\lambda^2}{\lambda(1+\alpha\lambda^2)^2} \tilde{g}_1(\omega(\lambda),t), \lambda = 0 \right]$$

$$-\int_{\eta_\varepsilon^*} e^{it\Omega(\lambda)} \frac{1-\alpha\lambda^2}{\lambda(1+\alpha\lambda^2)^2} \tilde{g}_1(\omega(\lambda),t)d\lambda = 2\pi i \int_0^T g_1(\tau)d\tau - \int_{\eta_\varepsilon^*} e^{it\Omega(\lambda)} \frac{1-\alpha\lambda^2}{\lambda(1+\alpha\lambda^2)^2} \tilde{g}_1(\omega(\lambda),t)d\lambda .$$

**Proof of $3^{rd}$ part** It follows from the Laurent expansion

$$\frac{1-\alpha\lambda^2}{\lambda(1+\alpha\lambda^2)^2} = \frac{1}{\lambda} - 3\alpha\lambda + 5\alpha^2\lambda^3 - 7\alpha^3\lambda^5 + \cdots$$

and the stationary phase method, as in the proof of the $3^{rd}$ part of Lemma 5.1.

**Proof of $4^{th}$ part** It is similar to the proof of the $2^{nd}$ part and the proof of (5.34). This time it suffices to choose $\varepsilon < 1/\sqrt{\alpha}$, so that $\left|e^{-\omega(\lambda)t}\right| \le 1$ for $\lambda \in \eta_\varepsilon^*$.

**Lemma 5.6** *For the function* $\varphi(x,t) = -i\int_{\mathcal{C}} \frac{e^{i\lambda x-\omega(\lambda)t}(1-\alpha\lambda^2)d\lambda}{\lambda(1+\alpha\lambda^2)}$, *we have*

$1^{st}$ *For* $c > \beta$, $\varphi(x,t) \in \mathcal{S}(\{x = ct\})$. (5.47)

$2^{nd}$ *For* $0 < c < \beta$,

$$\varphi(x,t)\big|_{x=ct} = -2\pi + \frac{2\sqrt{2\pi}}{\sqrt{\Omega''(\lambda_0)}} \frac{(1-\alpha\lambda_0^2)}{\lambda_0(1+\alpha\lambda_0^2)} \sin[t\Omega(\lambda_0)+\pi/4]\frac{1}{\sqrt{t}} + \mathrm{O}(1/t) \tag{5.48}$$

*and, if* $n \ge 1$ *or* $m \ge 1$,

$$\left.\frac{\partial^{n+m}\varphi(x,t)}{\partial x^n \partial t^m}\right|_{x=ct} = -\frac{2\sqrt{2\pi}}{\sqrt{\Omega''(\lambda_0)}} \frac{(-\beta)^m \lambda_0^{n+m-1}(1-\alpha\lambda_0^2)}{(1+\alpha\lambda_0^2)^{m+1}} \mathrm{Re}\{i^{n+m+1}e^{i[t\Omega(\lambda_0)+\pi/4]}\}\frac{1}{\sqrt{t}} + \mathrm{O}(1/t). \tag{5.49}$$

$3^{rd}$

$$\varphi(x,t)\big|_{x=\beta t} = -2\pi + \mathrm{O}(1/t). \tag{5.50}$$

$4^{th}$ *For fixed* $x_0 > 0$,

$$\varphi(x,t)\big|_{x=x_0} = -2\pi + \mathrm{O}(1/t) \tag{5.51}$$

*and, if* $n \ge 1$ *or* $m \ge 1$,

$$\left.\frac{\partial^{n+m}\varphi(x,t)}{\partial x^n \partial t^m}\right|_{x=x_0} = \mathrm{O}(1/t). \tag{5.52}$$

**Lemma 5.7** *For the function* $\psi_0(x,t) = i\int_{\mathcal{C}} \frac{(\alpha\lambda^2-1)e^{i\lambda x-\omega t}}{\alpha\lambda^3}d\lambda$, *we have*

$1^{st}$ *For* $c > \beta$, $\psi_0(x,t) \in \mathcal{S}(\{x = ct\})$. (5.53)

$2^{nd}$ *For* $0 < c < \beta$,

$$\psi_0(x,t)\big|_{x=ct} = \frac{\pi(\beta-c)^2}{\alpha}t^2 + 2\pi + \frac{2\sqrt{2\pi}}{\sqrt{\Omega''(\lambda_0)}} \frac{(1-\alpha\lambda_0^2)}{\alpha\lambda_0^3} \sin[t\Omega(\lambda_0)+\pi/4]\frac{1}{\sqrt{t}} + \mathrm{O}(1/t). \tag{5.54}$$

$3^{rd}$

$$\psi_0(x,t)\big|_{x=\beta t} = 2\pi + \mathrm{O}(1/t). \tag{5.55}$$

$4^{th}$ *For fixed* $x_0 > 0$,

$$\psi_0(x,t)\big|_{x=x_0} = \frac{\pi}{\alpha}(\beta t - x_0)^2 + \mathrm{O}(1/t). \tag{5.56}$$

**Lemma 5.8** *For the function* $\psi_1(x,t) = \int_{\mathcal{C}} \frac{(1-\alpha\lambda^2)e^{i\lambda x-\omega t}}{\lambda^2(1+\alpha\lambda^2)}d\lambda$, *we have*

$1^{st}$ *For* $c > \beta$, $\psi_1(x,t) \in \mathcal{S}(\{x = ct\})$. (5.57)

$2^{nd}$ *For* $0 < c < \beta$,

$$\psi_1(x,t)\big|_{x=ct} = 2\pi(\beta-c) - \frac{2\sqrt{2\pi}}{\sqrt{\Omega''(\lambda_0)}} \frac{1-\alpha\lambda_0^2}{\lambda_0^2(1+\alpha\lambda_0^2)^2} \sin[t\Omega(\lambda_0)+\pi/4]\frac{1}{\sqrt{t}} + \mathrm{O}(1/t). \tag{5.58}$$

$3^{rd}$

$$\psi_1(x,t)\big|_{x=\beta t} = 2\pi + \mathrm{O}(1/t). \tag{5.59}$$

*4$^{th}$ For fixed* $x_0 > 0$,

$$\psi_1(x,t)\Big|_{x=x_0} = (\beta t - x_0) + \mathrm{O}(1/t). \tag{5.60}$$

**Lemma 5.9** *Let* $\Phi(x,t)$ *and* $\Phi_0(x,t)$ *be as in (2.12). Then*

*1$^{st}$ If* $c > \beta$ *and* $f(x,t) \in \mathcal{S}\big([0,\infty)\times[0,\infty)\big)$ *then* $\Phi(x,t), \Phi_0(x,t) \in \mathcal{S}\big(\{x = ct\}\big)$.

*2$^{nd}$ If* $0 < c < \beta$ *and, for some* $T > 0$, ($[\,t \geq T \ \text{and}\ x \geq 0\,] \Rightarrow f(x,t) = 0$) *then*

$$\Phi(x,t)\Big|_{x=ct} = \frac{2\sqrt{2\pi}}{\sqrt{\Omega''(\lambda_0)}} \operatorname{Re}\{\mathcal{F}(\lambda_0)e^{i[t\Omega(\lambda_0)+\pi/4]}\}\frac{1}{\sqrt{t}} + \mathrm{O}(1/t) \tag{5.61}$$

*where* $\mathcal{F}(\lambda) := \tilde{\hat{f}}(\lambda,\omega(\lambda),T)/(1+\alpha\lambda^2)$, *and*

$$\Phi_0(x,t)\Big|_{x=ct} = \frac{2\sqrt{2\pi}}{\sqrt{\Omega''(\lambda_0)}} \operatorname{Re}\{\mathcal{F}_0(\lambda_0)e^{i[t\Omega(\lambda_0)+\pi/4]}\}\frac{1}{\sqrt{t}} + \mathrm{O}(1/t) \tag{5.62}$$

*where* $\mathcal{F}_0(\lambda) := \tilde{\hat{f}}(1/(\alpha\lambda),\omega(\lambda),T)/(1+\alpha\lambda^2)$.

*3$^{rd}$ If, for some* $T > 0$, ($[\,t \geq T \ \text{and}\ x \geq 0\,] \Rightarrow f(x,t) = 0$), *then*

$$\Phi(x,t)\Big|_{x=\beta t} = \frac{\sqrt{3}\Gamma(4/3)}{\sqrt[3]{\alpha\beta}}\left[\int_0^T\!\!\int_0^\infty f(y,\tau)dyd\tau\right]\frac{1}{t^{1/3}} + \mathrm{O}(1/t^{2/3}) \tag{5.63}$$

*and*

$$\Phi_0(x,t)\Big|_{x=\beta t} = \mathrm{O}(1/t^{2/3}). \tag{5.64}$$

*4$^{th}$ If, for some* $T > 0$, ($[\,t \geq T \ \text{and}\ x \geq 0\,] \Rightarrow f(x,t) = 0$), *then, for a fixed* $x_0 > 0$,

$$\Phi(x,t)\Big|_{x=x_0} = \frac{8\sqrt{\pi}}{\sqrt{\beta\sqrt{\alpha}}}\operatorname{Re}\left[\mathcal{F}(1/(\sqrt{\alpha}))e^{i\{(x_0/\sqrt{\alpha})+[-\beta t/(2\sqrt{\alpha})]+(\pi/4)\}}\right]\frac{1}{\sqrt{t}} + \mathrm{O}(1/t) \tag{5.65}$$

*and*

$$\Phi_0(x,t)\Big|_{x=x_0} = \frac{8\sqrt{\pi}}{\sqrt{\beta\sqrt{\alpha}}}\operatorname{Re}\left[\mathcal{F}_0(1/(\sqrt{\alpha}))e^{i\{(x_0/\sqrt{\alpha})+[-\beta t/(2\sqrt{\alpha})]+(\pi/4)\}}\right]\frac{1}{\sqrt{t}} + \mathrm{O}(1/t). \tag{5.66}$$

**Proof of 1$^{st}$ part** For the function $\Phi(x,t)$, we can work as in the proof of the 1$^{st}$ part of Lemma 5.1, using (2.22).

For $\Phi_0(x,t)$, we have to observe that the function $\tilde{\hat{f}}(1/(\alpha\lambda),\omega(\lambda),t)$, which is analytic for $\operatorname{Im}\lambda > 0$, extends to a $C^\infty$ function in $\{\lambda \in \mathbb{C} : \operatorname{Im}\lambda \geq 0\}$, by setting $\tilde{\hat{f}}(1/(\alpha\lambda),\omega(\lambda),t)\Big|_{\lambda=0} := 0$ (for each fixed $t$). Then the proof of $\Phi_0(x,t) \in \mathcal{S}\big(\{x = ct\}\big)$ can be carried out using the contour $\mathcal{C} = [-\frac{2}{\sqrt{\alpha}}, \frac{2}{\sqrt{\alpha}}] + \mathcal{K}$, as in Lemma 5.1.

**Proof of 2$^{nd}$ part** Using the assumption ($[\,t \geq T \ \text{and}\ x \geq 0\,] \Rightarrow f(x,t) = 0$), we can write

$$\tilde{\hat{f}}(\lambda,\omega(\lambda),t) = \int_{\tau=0}^{T} e^{\omega(\lambda)\tau}\hat{f}(\lambda,\tau)d\tau = \int_{\tau=0}^{T} e^{\omega(\lambda)\tau}\left[\int_{y=0}^{\infty} e^{-i\lambda y}f(y,\tau)dy\right]d\tau, \text{ for } t \geq T. \tag{5.67}$$

Thus,

$$\Phi(x,t) = \int_{-\infty}^{\infty}\frac{e^{i\lambda x-\omega(\lambda)t}}{1+\alpha\lambda^2}\int_{\tau=0}^{T} e^{\omega(\lambda)\tau}\hat{f}(\lambda,\tau)d\tau d\lambda, \text{ for } x > 0 \text{ and } t \geq T. \tag{5.68}$$

It follows from (2.22), as in the proof of Lemma 5.1, that (5.67) implies

$$\Phi(x,t)\Big|_{x=ct} = \int_{-1/\sqrt{\alpha}}^{1/\sqrt{\alpha}}\frac{e^{it\Omega(\lambda)}}{1+\alpha\lambda^2}\tilde{\hat{f}}(\lambda,\omega(\lambda),T)d\lambda + \mathrm{O}(1/t) = \int_{-1/\sqrt{\alpha}}^{1/\sqrt{\alpha}} e^{it\Omega(\lambda)}\mathcal{F}(\lambda)d\lambda + \mathrm{O}(1/t), \text{ for } t \geq T. \tag{5.69}$$

Therefore, equation (5.61) follows from (5.68), by applying the stationary phase method.

The proof of (5.62) uses the extention of $\tilde{\hat{f}}(1/(\alpha\lambda),\omega(\lambda),t)$ at the point $\lambda = 0$, and the analogue of (5.67).

**Proof of 3$^{rd}$ part** The proofs of (5.63) and (5.64) are based on (5.18).

**Proof of 4th part** For the function $\Phi(x,t)$, we have

$$\Phi(x,t)\Big|_{x=x_0} = \left( \int_{-2/\sqrt{\alpha}}^{0} + \int_{0}^{2/\sqrt{\alpha}} \right) e^{-\omega(\lambda)t}[e^{i\lambda x_0}\mathcal{F}(\lambda)]d\lambda + \mathrm{O}(1/t). \tag{5.70}$$

This follows from a formula similar to (2.22).
Now equation (5.65) follows from (5.70), by applying the stationary phase method.
The proof for the function $\Phi_0(x,t)$ is similar.

**Lemma 5.10** *Let $\Phi_1(x,t)$ be as in (3.9). Then*

*1st If $c > \beta$ and $f(x,t) \in \mathcal{S}([0,\infty)\times[0,\infty))$ then $\Phi_1(x,t) \in \mathcal{S}(\{x=ct\})$.*

*2nd If $0 < c < \beta$ and, for some $T > 0$, ($[\,t \geq T$ and $x \geq 0\,] \Rightarrow f(x,t) = 0$) then*

$$\Phi_1(x,t)\Big|_{x=ct} = -2\pi\int_0^T f(0,\tau)d\tau + \frac{2\sqrt{2\pi}}{\sqrt{\Omega''(\lambda_0)}} \mathrm{Re}\{\mathcal{F}_1(\lambda_0)e^{i[t\Omega(\lambda_0)+\pi/4]}\}\frac{1}{\sqrt{t}} + \mathrm{O}(1/t) \tag{5.71}$$

*where $\mathcal{F}_1(\lambda) := \tilde{\hat{f}}(1/(\alpha\lambda),\omega(\lambda),T)/[\alpha\lambda^2(1+\alpha\lambda^2)]$.*

*3rd If, for some $T > 0$, ($[\,t \geq T$ and $x \geq 0\,] \Rightarrow f(x,t) = 0$), then*

$$\Phi_1(x,t)\Big|_{x=\beta t} = -2\pi\int_0^T f(0,\tau)d\tau - \frac{\sqrt{3}\Gamma(4/3)}{\sqrt[3]{\alpha\beta}}\alpha\left[\int_0^T \frac{\partial f}{\partial y}(0,\tau)d\tau\right]\frac{1}{t^{1/3}} + \mathrm{O}(1/t^{2/3}). \tag{5.72}$$

*4th If, for some $T > 0$, ($[\,t \geq T$ and $x \geq 0\,] \Rightarrow f(x,t) = 0$), then, for a fixed $x_0 > 0$,*

$$\Phi_1(x,t)\Big|_{x=x_0} = -2\pi\int_0^T f(0,\tau)d\tau + \frac{8\sqrt{\pi}}{\sqrt{\beta\sqrt{\alpha}}}\mathrm{Re}\left[\mathcal{F}_1(1/(\sqrt{\alpha}))e^{i\{(x_0/\sqrt{\alpha})+[-\beta t/(2\sqrt{\alpha})]+(\pi/4)\}}\right]\frac{1}{\sqrt{t}} + \mathrm{O}(1/t). \tag{5.73}$$

**Theorem 5.11** *Assuming that $u_0(x) \in \mathcal{S}([0,\infty))$, $g_0(t) \in \mathcal{S}([0,\infty))$, $u_0(0) = g_0(0)$, and letting $u(x,t)$ be the solution of (2.1), defined by (2.12), we have*

*1st If $c > \beta$ and $f(x,t) \in \mathcal{S}([0,\infty)\times[0,\infty))$ then $u(x,t) \in \mathcal{S}(\{x=ct\})$.*

*2nd If $0 < c < \beta$, $support(g_0) \subset [0,T]$ and ($[\,t \geq T$ and $x \geq 0\,] \Rightarrow f(x,t) = 0$), then*

$$u(x,t)\Big|_{x=ct} = \mathfrak{CT}1\frac{1}{\sqrt{t}} + \mathrm{O}(1/t),$$

*where $\mathfrak{CT}1$ is computed by the coefficients of $1/\sqrt{t}$ in the formulas (5.7), (5.21), (5.32), (5.48) and (5.61).*

*3rd If $support(g_0) \subset [0,T]$ and ($[\,t \geq T$ and $x \geq 0\,] \Rightarrow f(x,t) = 0$), then*

$$u(x,t)\Big|_{x=\beta t} = \mathfrak{CT}2\frac{1}{t^{1/3}} + \mathrm{O}(1/t^{2/3}),$$

*where $\mathfrak{CT}2$ is computed by the coefficients of $1/t^{1/3}$ in the formulas (5.9), (5.23), (5.33) and (5.63).*

*4th If $support(g_0) \subset [0,T]$ and ($[\,t \geq T$ and $x \geq 0\,] \Rightarrow f(x,t) = 0$), then, for a fixed $x_0 > 0$,*

$$u(x,t)\Big|_{x=x_0} = \mathrm{O}(1/t).$$

***Comment*** In the case $f \equiv 0$, i.e., in the homogeneous case of problem (2.1), and with $support(g_0) \subset [0,T]$, we may write asymptotic formulas also for the derivatives $\partial^{n+m}u(x,t)/\partial x^n\partial t^m$, on the lines $\{x=ct\}$, with $c < \beta$, and $\{x=x_0\}$, $x_0 > 0$. Indeed, such formulas follow from (5.8), (5.10), (5.22), (5.25), (5.32), (5.34), (5.49) and (5.52).

**Theorem 5.12** *Assuming that $u_0(x) \in \mathcal{S}([0,\infty))$, $g_1(t) \in \mathcal{S}([0,\infty))$, $u_0'(0) = g_1(0)$, and letting $u(x,t)$ be the solution of (3.1), defined by (3.9), we have*

*1st If $c > \beta$ and $f(x,t) \in \mathcal{S}([0,\infty)\times[0,\infty))$ then $u(x,t) \in \mathcal{S}(\{x=ct\})$.*

*2nd If $0 < c < \beta$, $support(g_0) \subset [0,T]$ and ($[\,t \geq T$ and $x \geq 0\,] \Rightarrow f(x,t) = 0$), then*

$$u(x,t)\Big|_{x=ct} = \left[u_0(0) - \alpha u_0''(0) - \int_0^T g_1(\tau)d\tau + \int_0^T f(0,\tau)d\tau\right] + \mathfrak{CT}3\frac{1}{\sqrt{t}} + \mathrm{O}(1/t),$$

*where $\mathfrak{CT}3$ is computed by the coefficients of $1/\sqrt{t}$ in the formulas (5.8), (5.38), (5.43), (5.54), (5.58) and (5.71).*

*3$^{rd}$ If* $support(g_0) \subset [0,T]$ *and* $([\,t \geq T$ *and* $x \geq 0\,] \Rightarrow f(x,t) = 0)$*, then*

$$u(x,t)\Big|_{x=\beta t} = \left[ u_0(0) + g_1(0) - \alpha u''(0) - \int_0^T g_1(\tau)d\tau + \int_0^T f(0,\tau)d\tau \right] + \mathfrak{CT}_4 \frac{1}{t^{1/3}} + \mathrm{O}(1/t^{2/3}),$$

*where* $\mathfrak{CT}_4$ *is computed by the coefficients of* $1/t^{1/3}$ *in the formulas (5.9), (5.39), (5.61) and (5.73).*

*4$^{th}$ If* $support(g_0) \subset [0,T]$ *and* $([\,t \geq T$ *and* $x \geq 0\,] \Rightarrow f(x,t) = 0)$*, then, for a fixed* $x_0 > 0$,

$$u(x,t)\Big|_{x=x_0} = \left[ -\alpha u''(0) - \int_0^T g_1(\tau)d\tau + \int_0^T f(0,\tau)d\tau \right] + \mathrm{O}(1/t).$$

Next, we deal with the asymptotic behaviour of the solution of Robin's problem, in the case $B > A\sqrt{\alpha} > 0$. The case $0 < B \leq A\sqrt{\alpha}$ is easier and essentially similar to the cases of Dirichlet's and Neumann's problems. Thus, assuming $B > A\sqrt{\alpha} > 0$, we note that in the formula (4.6) we may choose

$$\mathcal{C} = \mathcal{K} + [-2/\sqrt{\alpha}, -\varepsilon] - \eta_\varepsilon + [\varepsilon, 2/\sqrt{\alpha}] - \kappa(Ai/B, \varepsilon),$$

where $\kappa(Ai/B, \varepsilon)$ is a small circle with center at the point $Ai/B$ (oriented counterclockwise), $\eta_\varepsilon$ is the semicircle $\eta_\varepsilon(\theta) = \varepsilon e^{i\theta}$, $0 \leq \theta \leq \pi$, $\eta_\varepsilon^*$ is the semicircle $\eta_\varepsilon^*(\theta) = \varepsilon e^{i\theta}$, $\pi \leq \theta \leq 2\pi$, and the contour $\mathcal{K}$ is assumed to be as in the proof of Lemma 5.1. (See fig. 13.)

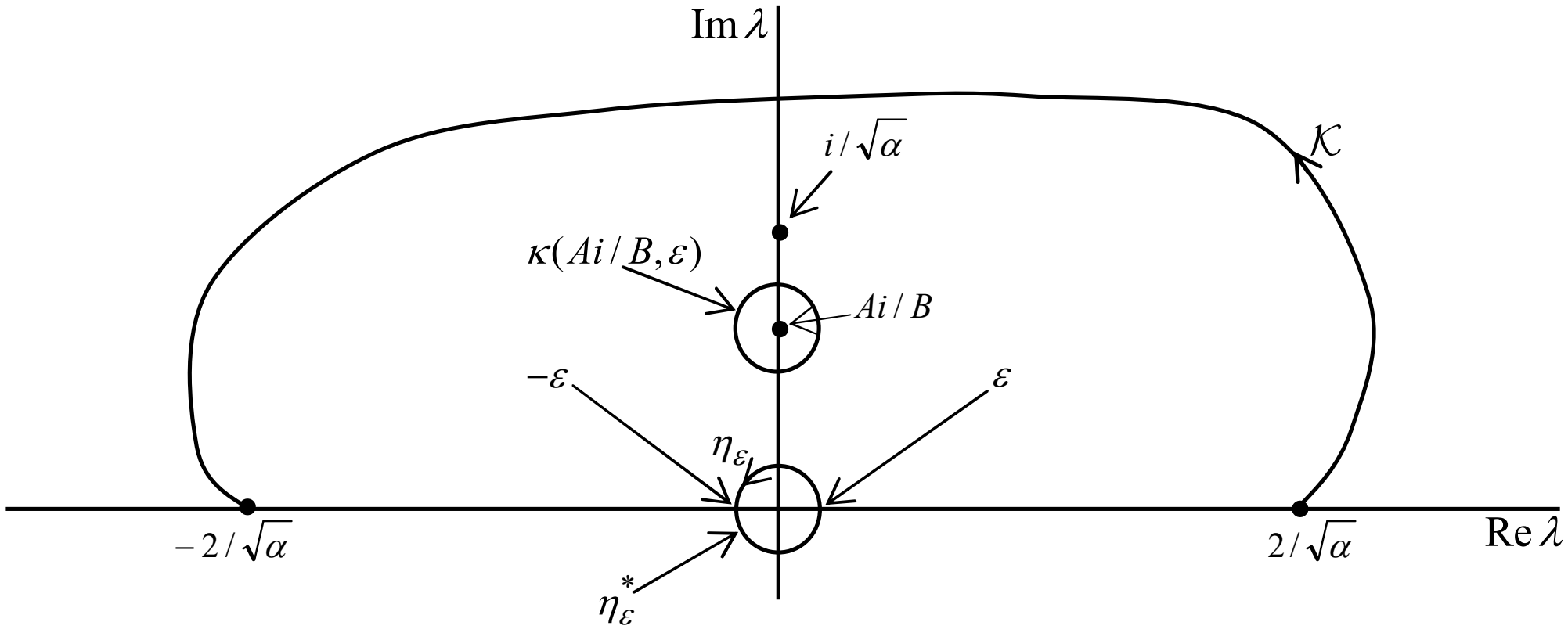

Figure 13 In the case $0 < A\sqrt{\alpha} < B$, formula (4.6) holds with $\mathcal{C} = \mathcal{K} + [-2/\sqrt{\alpha}, -\varepsilon] - \eta_\varepsilon + [\varepsilon, 2/\sqrt{\alpha}] - \kappa(Ai/B, \varepsilon)$

Thus, in this case, we have to deal with five more terms, namely:

$$\mathbb{J}_1(x,t) := \int\limits_{\kappa(Ai/B,\varepsilon)} e^{i\lambda x - \omega(\lambda)t} \frac{\alpha A\lambda + Bi}{A + iB\lambda} \frac{1}{\alpha^2\lambda^3} \hat{u}_0(1/(\alpha\lambda))d\lambda,$$

$$\mathbb{J}_2(x,t) := \int\limits_{\kappa(Ai/B,\varepsilon)} e^{i\lambda x - \omega(\lambda)t} \frac{1 - \alpha\lambda^2}{\alpha\lambda^2} \frac{1}{A + iB\lambda} d\lambda,$$

$$\mathbb{J}_3(x,t) := \int\limits_{\kappa(Ai/B,\varepsilon)} e^{i\lambda x - \omega(\lambda)t} \frac{1 - \alpha\lambda^2}{(1 + \alpha\lambda^2)^2} \frac{1}{A + iB\lambda} \tilde{g}_{A,B}(\omega(\lambda),t)d\lambda,$$

$$\mathbb{J}_4(x,t) := \int\limits_{\kappa(Ai/B,\varepsilon)} e^{i\lambda x - \omega(\lambda)t} \frac{1 - \alpha\lambda^2}{\lambda(1 + \alpha\lambda^2)} \frac{1}{A + iB\lambda} d\lambda,$$

$$\mathbb{J}_5(x,t) := \int\limits_{\kappa(Ai/B,\varepsilon)} \frac{e^{i\lambda x - \omega t}}{\alpha\lambda(1 + \alpha\lambda^2)} \frac{\alpha A\lambda + Bi}{A + iB\lambda} \tilde{\hat{f}}(1/(\alpha\lambda),\omega(\lambda),t)d\lambda.$$

Computing the above integrals, we obtain the following lemma.

**Lemma 5.13** *Assuming $B > A\sqrt{\alpha} > 0$ and with $\varepsilon > 0$ sufficiently small, we have:*

$$\mathbb{J}_1(x,t) = -2\pi \frac{B^2(B^2+\alpha A^2)}{\alpha^2 A^3} \hat{u}_0(-Bi/(\alpha A)) \exp\left(-\frac{Ax}{B} + \frac{\beta AB}{B^2-\alpha A^2}t\right),$$

$$\mathbb{J}_2(x,t) = -2\pi \frac{B^2+\alpha A^2}{\alpha A^2 B} \exp\left(-\frac{Ax}{B} + \frac{\beta AB}{B^2-\alpha A^2}t\right),$$

$$\mathbb{J}_3(x,t) = 2\pi \frac{B(B^2+\alpha A^2)}{(B^2-\alpha A^2)^2} \exp\left(-\frac{Ax}{B} + \frac{\beta AB}{B^2-\alpha A^2}t\right) \tilde{g}_{A,B}(\omega(Ai/B),t),$$

$$\mathbb{J}_4(x,t) = -2\pi i \frac{B^2+\alpha A^2}{A(B^2-\alpha A^2)} \exp\left(-\frac{Ax}{B} + \frac{\beta AB}{B^2-\alpha A^2}t\right),$$

$$\mathbb{J}_5(x,t) = 2\pi \frac{B(B^2+\alpha A^2)}{\alpha A(B^2-\alpha A^2)} \exp\left(-\frac{Ax}{B} + \frac{\beta AB}{B^2-\alpha A^2}t\right) \tilde{\hat{f}}(-Bi/(\alpha A),\omega(Ai/B),t).$$

Combining the formulas of the above lemma with computations similar the ones in the proofs of Theorems 5.11 and 5.12, we obtain the following theorem regarding the asymptotic behaviour of the solution $u(x,t)$ of problem (4.1), according to Theorem 4.1, given by (4.6).

**Theorem 5.14** *Let us assume that $B > A\sqrt{\alpha} > 0$ and, for some $T > 0$,*

$$support(g_{A,B}) \subset [0,T] \text{ and } ([\,t \geq T \text{ and } x \geq 0\,] \Rightarrow f(x,t) = 0).$$

*Also let $u(x,t)$ be the solution (4.6) of (4.1), according to Theorem 4.1 ($1^{st}$ case).*

*Then, setting*

$$c_0 := \frac{\beta B^2}{B^2-\alpha A^2},\ \sigma(c) := -\frac{Ac}{B} + \frac{\beta AB}{B^2-\alpha A^2},\ \eta := \frac{\beta AB}{B^2-\alpha A^2},$$

$$\mathfrak{G} := \tilde{g}_{A,B}(\omega(Ai/B),T) = \int_0^T \exp\left(\frac{-\beta AB\tau}{B^2-\alpha A^2}\right) g_{A,B}(\tau)d\tau, \text{ and}$$

$$\mathfrak{F} := \tilde{\hat{f}}(-Ai/B,\omega(Ai/B),T) = \int_0^T \left[\exp\left(\frac{-\beta AB\tau}{B^2-\alpha A^2}\right) \int_0^\infty f(y,\tau)e^{-Ay/B}dy\right]d\tau,$$

*we have:*

*$1^{st}$ If $c > c_0$ then $u_R(x,t)\big|_{x=ct} = \mathrm{O}(1/t^\ell)$, $\forall \ell > 0$.*

*$2^{nd}$ If $c < c_0$ then $u(x,t)\big|_{x=ct} = \mathfrak{CT}5(u_0,g_{A,B},f)\exp[\sigma(c)t] + \mathrm{O}(1)$, where*

$$\mathfrak{CT}5(u_0,g_{A,B},f) := (B^2+\alpha A^2)\left\{-\frac{B^2}{\alpha^2 A^3}\hat{u}_0(-Bi/(\alpha A)) + \frac{u_0(0)}{\alpha A^2} - \frac{\beta B\mathfrak{G}}{(B^2-\alpha A^2)^2} + \frac{g_{A,B}(0)}{A(B^2-\alpha A^2)} + \frac{B\mathfrak{F}}{\alpha A(B^2-\alpha A^2)}\right\}.$$

*$3^{rd}$ If $c = c_0$ then $u(x,t)\big|_{x=c_0 t} = \mathfrak{CT}5(u_0,g_{A,B},f) + \mathrm{O}(1/t^\ell)$, $\forall \ell > 0$.*

*$3^{rd}$ For fixed $x_0 > 0$, $u(x,t)\big|_{x=x_0} = \mathfrak{CT}5(u_0,g_{A,B},f)e^{-Ax_0/B}\exp[\eta t] + \mathrm{O}(1)$,*

$4^{th}$ $\lim\limits_{x\to 0^+} u(x,t) = \mathfrak{CT}5(u_0,g_{A,B},f)\exp[\eta t] + \mathrm{O}(1)$.

*In particular, if $\mathfrak{CT}5(u_0,g_{A,B},f) \neq 0$ then*

*$\left|u(x,t)\big|_{x=ct}\right|$, for $0 < c < c_0$, and $\left|u(x,t)\big|_{x=x_0}\right|$, for $x_0 \geq 0$, have exponential growth in $t$.*

Next we give examples in which the function $g(t)$, $t \in [0,\infty)$, is not integrable, and, in particular, does not have compact support.

**5.15 Examples (1)** With $g(t) \equiv t$, $\tilde{g}(\omega,t) = \int\limits_{\tau=0}^{t} e^{\omega\tau}\tau\,d\tau = \frac{te^{\omega t}}{\omega} - \frac{e^{\omega t}}{\omega^2} + \frac{1}{\omega^2}$.

$(1)_D$ The solution $u_D$ of the Dirichlet problem (2.1), given by the formula (2.12), with the data $u_0(x) \equiv 0$, $g_0(t) \equiv t$ and $f(x) \equiv 0$, is

$$u_D(x,t) = -\frac{1}{2\pi\beta} \int_{\mathcal{C}} e^{i\lambda x - \omega(\lambda)t} \frac{1-\alpha\lambda^2}{\lambda^2} d\lambda .$$

$(1.1)_D$ For $c > \beta$, $u_D(x,t)\big|_{x=ct} = \mathrm{O}(1/t^{\ell})$, $\forall \ell > 0$.

$(1.2)_D$ For $c < \beta$, $u_D(x,t)\big|_{x=ct} = \left(1-\frac{c}{\beta}\right)t - \frac{\sqrt{2}}{\beta\sqrt{\pi}} \frac{1-\alpha\lambda_0^2}{\lambda_0^2\sqrt{\Omega''(\lambda_0)}} \cos\left[\Omega(\lambda_0)t + (\pi/4)\right] \frac{1}{\sqrt{t}} + \mathrm{O}(1/t)$.

$(1.3)_D$ For $c = \beta$, $u_D(x,t)\big|_{x=\beta t} = \frac{\sqrt{3}\Gamma(4/3)}{2\pi} \frac{\alpha^{2/3}}{\beta^{4/3}} \frac{1}{t^{1/3}} + \mathrm{O}(1/t^{2/3})$.

$(1.4)_D$ For $x_0 > 0$, $u_D(x,t)\big|_{x=x_0} = t + \mathrm{O}(1/t)$.

$(1)_R$ Assuming $B > A\sqrt{\alpha} > 0$, the solution $u_R$ of the Robin problem (4.1), given by the formula (4.6), with the data $u_0(x) \equiv 0$, $g_{A,B}(t) \equiv t$ and $f(x) \equiv 0$, is

$$\begin{aligned}
u_R(x,t) &= \frac{\beta}{2\pi} \int_{\lambda\in\mathcal{C}} e^{i\lambda x-\omega(\lambda)t} \frac{1-\alpha\lambda^2}{(1+\alpha\lambda^2)^2} \frac{1}{A+iB\lambda} \left( \frac{te^{\omega t}}{\omega} - \frac{e^{\omega t}}{\omega^2} + \frac{1}{\omega^2} \right) d\lambda + \frac{\sqrt{\alpha}}{A\sqrt{\alpha}-B} te^{-x/\sqrt{\alpha}} \\
&= \frac{1}{2\pi i} t \int_{\lambda\in\mathcal{C}} e^{i\lambda x} \frac{1-\alpha\lambda^2}{\lambda(1+\alpha\lambda^2)} \frac{d\lambda}{A+iB\lambda} - \frac{1}{2\pi\beta} \int_{\lambda\in\mathcal{C}} e^{i\lambda x-\omega(\lambda)t} \frac{1-\alpha\lambda^2}{\lambda^2} \frac{d\lambda}{A+iB\lambda} + \frac{\sqrt{\alpha}}{A\sqrt{\alpha}-B} te^{-x/\sqrt{\alpha}} \\
&= -\frac{1}{2\pi\beta} \int_{\lambda\in\mathcal{C}} e^{i\lambda x-\omega(\lambda)t} \frac{1-\alpha\lambda^2}{\lambda^2} \frac{d\lambda}{A+iB\lambda} .
\end{aligned}$$

Choosing $\mathcal{C} = \mathcal{K} + [-2/\sqrt{\alpha}, -\varepsilon] - \eta_\varepsilon + [\varepsilon, 2/\sqrt{\alpha}] - \kappa(Ai/B, \varepsilon)$, as in fig. 13, and using the expansion

$$\begin{aligned}
e^{i\lambda x-\omega(\lambda)t} \frac{1-\alpha\lambda^2}{\lambda^2} \frac{1}{A+iB\lambda} &= \frac{1}{A+iB\lambda} \frac{1}{\lambda^2} + \frac{1}{A+iB\lambda} \frac{i\lambda x-\omega(\lambda)t}{\lambda^2} + \frac{1}{A+iB\lambda} \frac{[i\lambda x-\omega(\lambda)t]^2}{2\lambda^2} - \frac{1}{A+iB\lambda} \alpha + \cdots \\
&= \frac{1}{A+iB\lambda} \frac{1}{\lambda^2} + \frac{i}{A+iB\lambda} \left( x - \frac{\beta t}{1+\alpha\lambda^2} \right) \frac{1}{\lambda} - \frac{1}{A+iB\lambda} \left[ \frac{1}{2} \left( x - \frac{\beta t}{1+\alpha\lambda^2} \right)^2 - \alpha \right] + \textit{"higher" order terms in } \lambda ,
\end{aligned}$$

for $\lambda \approx 0$, we are obtain the following conclusions – with notation as in Theorem 5.14:

$(1.1)_R$ For $c > c_0$, $u_R(x,t)\big|_{x=ct} = \mathrm{O}(1/t^{\ell})$, $\forall \ell > 0$.

$(1.2)_R$ For $c = c_0$, $u_R(x,t)\big|_{x=c_0 t} = -\frac{\alpha A^2+B^2}{\beta A^2 B} + \mathrm{O}(1/t^{\ell})$, $\forall \ell > 0$.

$(1.3)_R$ For $c_0 > c > \beta$, $u_R(x,t)\big|_{x=ct} = -\frac{\alpha A^2+B^2}{\beta A^2 B} \exp[\sigma(c)t] + \mathrm{O}(1/t^{\ell})$, $\forall \ell > 0$.

$(1.4)_R$ For $c = \beta$, $u_R(x,t)\big|_{x=\beta t} = -\frac{\alpha A^2+B^2}{\beta A^2 B} \exp[\sigma(\beta)t] + \mathrm{O}(1/t^{2/3})$.

$(1.5)_R$ For $c < \beta$, $u_R(x,t)\big|_{x=ct} = -\frac{\alpha A^2+B^2}{\beta A^2 B} \exp[\sigma(c)t] + \frac{\beta-c}{\beta A} t - \frac{\sqrt{2}(1-\alpha\lambda_0^2)}{\sqrt{\pi}\lambda_0^2\sqrt{\Omega''(\lambda_0)}} \mathrm{Re}\left\{ \frac{e^{i[t\Omega(\lambda_0)+\pi/4]}}{A+iB\lambda_0} \right\} \frac{1}{\sqrt{t}} + \mathrm{O}(1/t)$.

$(1.6)_R$ For $x_0 > 0$, $u_R(x,t)\big|_{x=x_0} = -\frac{\alpha A^2+B^2}{\beta A^2 B} e^{-Ax_0/B} \exp(\eta t) - \frac{1}{\beta A}(x_0-\beta t) + \mathrm{O}(1/t)$.

$(1.7)_R$ For $x_0 > 0$, $\left[ Au_R(x,t) + B\frac{\partial u_R(x,t)}{\partial x} \right]\bigg|_{x=x_0} = t + \mathrm{O}(1/t)$.

**(2)** With $g(t) \equiv \sin t$, $\tilde{g}(\omega,t) = \int_{\tau=0}^{t} e^{\omega\tau} \sin\tau \, d\tau = \frac{\omega\sin t}{1+\omega^2} e^{\omega t} - \frac{\cos t}{1+\omega^2} e^{\omega t} + \frac{1}{1+\omega^2}$.

$(2)_D$ The solution $u_D$ of the Dirichlet problem (2.1), given by the formula (2.12), with the data $u_0(x) \equiv 0$, $g_0(t) \equiv \sin t$ and $f(x) \equiv 0$, is

$$u_D(x,t) = \frac{\beta}{2\pi} \int_{\mathcal{C}} e^{i\lambda x - \omega(\lambda)t} \frac{1 - \alpha\lambda^2}{(1 + \alpha\lambda^2)^2 - \beta^2\lambda^2} d\lambda .$$

*The zeros of the quartic polynomial* $p(z) := (1 + \alpha\lambda^2)^2 - \beta^2\lambda^2$. In the case $\beta^2 < 4\alpha$, the zeros of $p(z)$ are

$$\frac{\pm\beta \pm i\sqrt{4\alpha - \beta^2}}{2\alpha}, \text{ i.e., } \lambda_1 := \frac{\beta + i\sqrt{4\alpha - \beta^2}}{2\alpha} = \rho e^{i\vartheta}, \ \lambda_2 := -\overline{\lambda_1} = -\rho e^{-i\vartheta}, \ \lambda_3 := \overline{\lambda_1} = \rho e^{-i\vartheta}, \ \lambda_4 := -\lambda_1 = -\rho e^{i\vartheta},$$

where

$$\rho = \frac{1}{\sqrt{\alpha}} \text{ and } 0 < \vartheta = \arctan\left[\sqrt{4\alpha - \beta^2} / \beta\right] < \frac{\pi}{2}.$$

In the case $\beta^2 > 4\alpha$, the zeros of $p(z)$ are the real numbers

$$\frac{\pm\beta \pm \sqrt{\beta^2 - 4\alpha}}{2\alpha}, \text{ i.e., } \mu_1 := \frac{\beta - \sqrt{\beta^2 - 4\alpha}}{2\alpha}, \ \mu_2 := -\mu_1, \ \mu_3 := \frac{\beta + \sqrt{\beta^2 - 4\alpha}}{2\alpha}, \ \mu_4 := -\mu_3,$$

and then $0 < \mu_1 < \frac{1}{\sqrt{\alpha}}$, $\mu_3 > \frac{1}{\sqrt{\alpha}}$.

In the case $\beta^2 = 4\alpha$, $p(z)$ has two double zeros and these are the numbers $\dfrac{\beta}{2\alpha} = \dfrac{1}{\sqrt{\alpha}}$ and $-\dfrac{\beta}{2\alpha} = -\dfrac{1}{\sqrt{\alpha}}$.

$(2.1)_D$ If $\beta^2 < 4\alpha$, setting $h(\lambda) := \dfrac{1 - \alpha\lambda^2}{(1 + \alpha\lambda^2)^2 - \beta^2\lambda^2}$ and with the contour $\mathcal{K}$ as in fig. 14 (and fig. 11), we have

$$\left( \int_{\mathcal{K}} + \int_{-2/\sqrt{\alpha}}^{2/\sqrt{\alpha}} \right) [e^{i\lambda x - \omega(\lambda)t} h(\lambda) d\lambda] = \left( \int_{\mathcal{C}} + \int_{\kappa(\lambda_1,\varepsilon)} + \int_{\kappa(\lambda_2,\varepsilon)} \right) [e^{i\lambda x - \omega(\lambda)t} h(\lambda) d\lambda] \text{ (see fig. 15).}$$

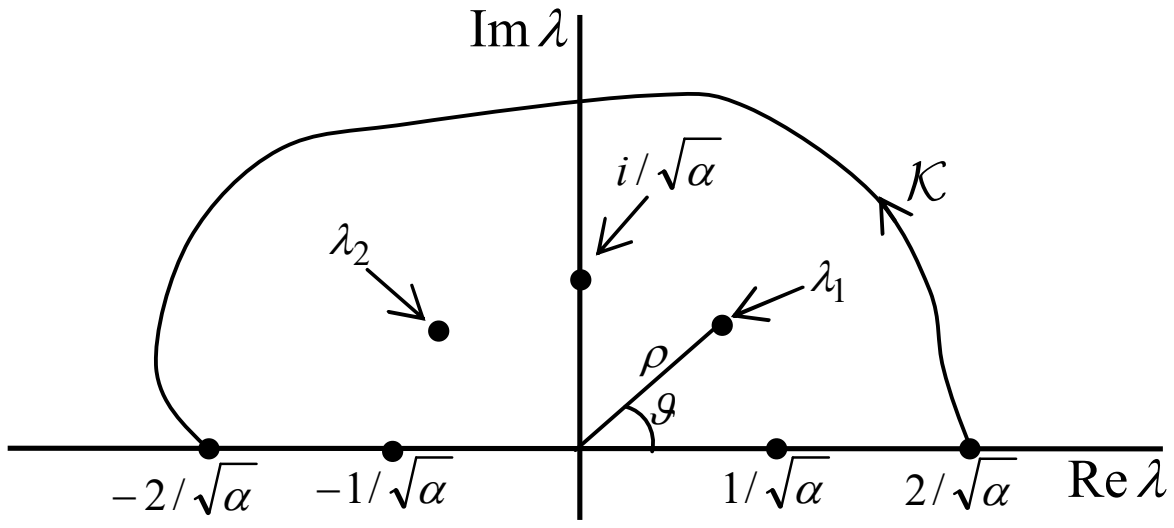

Figure 14

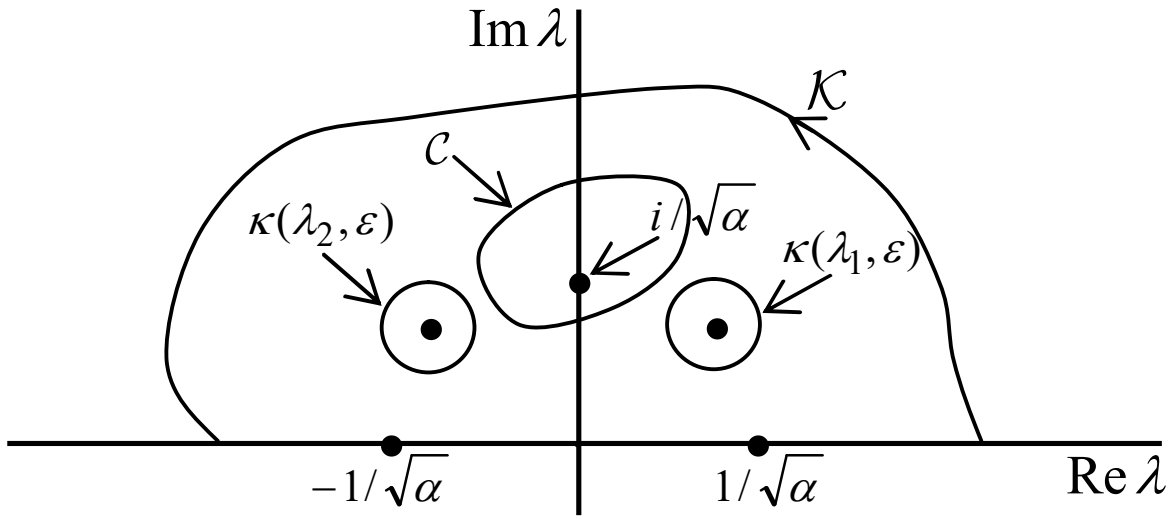

Figure 15

Thus, fixing $x_0 > 0$, integrating by parts over the contour $\mathcal{K}$, computing the residues $Res[e^{i\lambda x_0 - \omega(\lambda)t} h(\lambda), \lambda_1]$, $Res[e^{i\lambda x_0 - \omega(\lambda)t} h(\lambda), \lambda_2]$, and applying the stationary phase method for the integrals

$$\int_{-2/\sqrt{\alpha}}^{0} e^{-\omega(\lambda)t} [e^{i\lambda x_0} h(\lambda)] d\lambda \text{ and } \int_{0}^{2/\sqrt{\alpha}} e^{-\omega(\lambda)t} [e^{i\lambda x_0} h(\lambda)] d\lambda ,$$

with phase function $\phi(\lambda) = -\beta\lambda/(1 + \alpha\lambda^2)$ and critical points $\pm 1/\sqrt{\alpha}$, we obtain

$$u_D(x,t)\Big|_{x=x_0} = \exp\left( -x_0 \frac{\sqrt{4\alpha - \beta^2}}{2\alpha} \right) \sin\left( t - x_0 \frac{\beta}{2\alpha} \right) + \mathrm{O}(1/t) .$$

$(2.2)_D$ If $\beta^2 > 4\alpha$, similar computations give

$$u_D(x,t)\Big|_{x=x_0} = \sin\left( t + x_0 \frac{\beta - \sqrt{\beta^2 - 4\alpha}}{2\alpha} \right) + \mathrm{O}(1/t) .$$

$(2.3)_D$ If $\beta^2 = 4\alpha$, we have $\omega(\lambda) = \dfrac{2i\sqrt{\alpha}\lambda}{1 + \alpha\lambda^2}$, $h(\lambda) = \dfrac{1 - \alpha\lambda^2}{(1 + \alpha\lambda^2)^2 - \beta^2\lambda^2} = \dfrac{1}{1 - \alpha\lambda^2}$, and the solution becomes

$$u_D(x,t) = \frac{\sqrt{\alpha}}{\pi} \int_{\mathcal{C}} e^{i\lambda x - \omega(\lambda)t} \frac{d\lambda}{1 - \alpha\lambda^2} .$$

In this case, we may write the solution as follows:

$$u_D(x,t) = \frac{\sqrt{\alpha}}{\pi} \int_{\mathcal{B}} e^{i\lambda x - \omega(\lambda)t} \frac{d\lambda}{1-\alpha\lambda^2},$$

where $\mathcal{B}$ is the contour

$$\mathcal{B} = \mathcal{K} + \left[-\tfrac{2}{\sqrt{\alpha}}, -\tfrac{1}{\sqrt{\alpha}} - \varepsilon\right] - \kappa_{1,\varepsilon}^{+} + \left[-\tfrac{1}{\sqrt{\alpha}} + \varepsilon, \tfrac{1}{\sqrt{\alpha}} - \varepsilon\right] - \kappa_{2,\varepsilon}^{+} + \left[\tfrac{1}{\sqrt{\alpha}} + \varepsilon, \tfrac{2}{\sqrt{\alpha}}\right],$$

and $\kappa_{1,\varepsilon}^{+}$, $\kappa_{2,\varepsilon}^{+}$ are the semicircles $\frac{-1}{\sqrt{\alpha}} + \varepsilon e^{i\theta}$ and $\frac{1}{\sqrt{\alpha}} + \varepsilon e^{i\theta}$, $0 \le \theta \le \pi$.

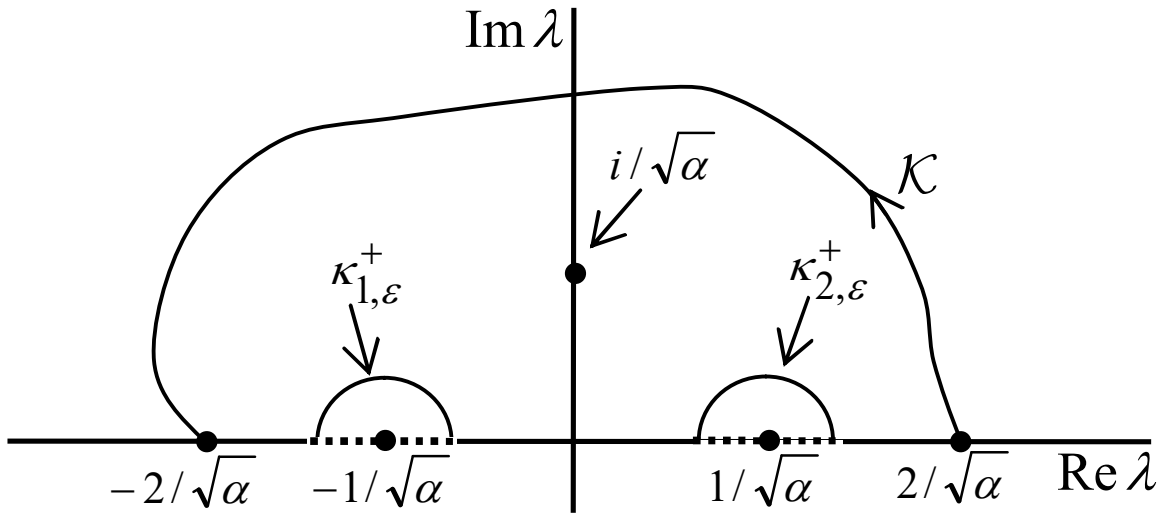

The contour $\mathcal{B}$

Fixing $x_0 > 0$ and writing

$$\frac{1}{1-\alpha\lambda^2} = \frac{1}{2\sqrt{\alpha}} \left( \frac{1}{\lambda + \frac{1}{\sqrt{\alpha}}} - \frac{1}{\lambda - \frac{1}{\sqrt{\alpha}}} \right),$$

we see that

$$u_D(x,t)\big|_{x=x_0} = -\frac{1}{2\pi} \int_{\kappa_{1,\varepsilon}^{+}} e^{i\lambda x_0 - \omega(\lambda)t} \frac{1}{\lambda + \frac{1}{\sqrt{\alpha}}} d\lambda + \frac{1}{2\pi} \int_{\kappa_{2,\varepsilon}^{+}} e^{i\lambda x_0 - \omega(\lambda)t} \frac{1}{\lambda - \frac{1}{\sqrt{\alpha}}} d\lambda + \mathrm{O}(1/t).$$

Setting $\mu = 1/(\alpha\lambda)$, we obtain that

$$\int_{\kappa_{2,\varepsilon}^{+}} e^{-\omega(\lambda)t} \frac{1}{\lambda - \frac{1}{\sqrt{\alpha}}} d\lambda = \frac{1}{2} \left[ 2\pi i Res\left( e^{-\omega(\lambda)t} \frac{1}{\lambda - \frac{1}{\sqrt{\alpha}}}, \lambda = \tfrac{1}{\sqrt{\alpha}} \right) \right] + \mathrm{O}(1/t) = \pi i e^{-it} + \mathrm{O}(1/t)$$

and

$$\int_{\kappa_{1,\varepsilon}^{+}} e^{-\omega(\lambda)t} \frac{1}{\lambda + \frac{1}{\sqrt{\alpha}}} d\lambda = \frac{1}{2} \left[ 2\pi i Res\left( e^{-\omega(\lambda)t} \frac{1}{\lambda + \frac{1}{\sqrt{\alpha}}}, \lambda = -\tfrac{1}{\sqrt{\alpha}} \right) \right] + \mathrm{O}(1/t) = \pi i e^{it} + \mathrm{O}(1/t).$$

Therefore (using also Cauchy’s theorem and (5.17)),

$$\int_{\kappa_{2,\varepsilon}^{+}} e^{i\lambda x_0 - \omega(\lambda)t} \frac{1}{\lambda - \frac{1}{\sqrt{\alpha}}} d\lambda = \int_{\kappa_{2,\varepsilon}^{+}} \left[ e^{i\lambda x_0 - \omega(\lambda)t} - e^{i(x_0/\sqrt{\alpha}) - \omega(\lambda)t} \right] \frac{1}{\lambda - \frac{1}{\sqrt{\alpha}}} d\lambda$$

$$+ e^{i(x_0/\sqrt{\alpha})} \int_{\kappa_{2,\varepsilon}^{+}} e^{-\omega(\lambda)t} \frac{1}{\lambda - \frac{1}{\sqrt{\alpha}}} d\lambda = \sqrt{\frac{2\pi}{\alpha}} i x_0 \exp\left[ i\left( \tfrac{x_0}{\sqrt{\alpha}} - t + \tfrac{\pi}{4} \right) \right] \frac{1}{\sqrt{t}} + \pi i e^{i(x_0/\sqrt{\alpha})} e^{-it} + \mathrm{O}(1/t),$$

and, similarly,

$$\int_{\kappa_{1,\varepsilon}^{+}} e^{i\lambda x_0 - \omega(\lambda)t} \frac{1}{\lambda + \frac{1}{\sqrt{\alpha}}} d\lambda = \sqrt{\frac{2\pi}{\alpha}} i x_0 \exp\left[ i\left( -\tfrac{x_0}{\sqrt{\alpha}} + t - \tfrac{\pi}{4} \right) \right] \frac{1}{\sqrt{t}} + \pi i e^{-i(x_0/\sqrt{\alpha})} e^{it} + \mathrm{O}(1/t).$$

Thus, if $\beta^2 = 4\alpha$,

$$u_D(x,t)\big|_{x=x_0} = \sin\left( t - \tfrac{x_0}{\sqrt{\alpha}} \right) - \sqrt{\frac{2}{\pi\alpha}} x_0 \sin\left( t - \tfrac{x_0}{\sqrt{\alpha}} - \tfrac{\pi}{4} \right) \frac{1}{\sqrt{t}} + \mathrm{O}(1/t).$$

$(2)_R$ Assuming $B \neq A\sqrt{\alpha}$, the solution $u_R$ of the Robin problem (4.1), given by the formula (4.6), with the data $u_0(x) \equiv 0$, $g_{A,B}(t) \equiv \sin t$ and $f(x) \equiv 0$, is

$$u_R(x,t) = \frac{\beta}{2\pi} \int_{\lambda\in\mathcal{C}} e^{i\lambda x-\omega(\lambda)t} \frac{1-\alpha\lambda^2}{(1+\alpha\lambda^2)^2} \frac{1}{A+iB\lambda} \left[ \frac{\omega\sin t}{1+\omega^2} e^{\omega t} - \frac{\cos t}{1+\omega^2} e^{\omega t} + \frac{1}{1+\omega^2} \right] d\lambda + \frac{\sqrt{\alpha}}{A\sqrt{\alpha}-B} e^{-x/\sqrt{\alpha}} \sin t$$

$$= \frac{\beta}{2\pi} \int_{\lambda\in\mathcal{C}} e^{i\lambda x-\omega(\lambda)t} \frac{1-\alpha\lambda^2}{(1+\alpha\lambda^2)^2-\beta^2\lambda^2} \frac{1}{A+iB\lambda} d\lambda .$$

$(2.1)_R$ If $0 < B < A\sqrt{\alpha}$ and $\beta^2 < 4\alpha$, we have

$$u_R(x,t) = -\frac{\beta}{2\pi} \left( \int_{\kappa(\lambda_1,\varepsilon)} + \int_{\kappa(\lambda_2,\varepsilon)} \right) \left[ e^{i\lambda x-\omega(\lambda)t} \frac{1-\alpha\lambda^2}{(1+\alpha\lambda^2)^2-\beta^2\lambda^2} \frac{1}{A+iB\lambda} d\lambda \right] + \mathrm{O}(1/t) .$$

It follows that

$$u_R(x,t)\Big|_{x=x_0} = \exp\left( -x_0 \frac{\sqrt{4\alpha-\beta^2}}{2\alpha} \right) \left[ \mathfrak{A} \sin\left( t-x_0\frac{\beta}{2\alpha} \right) - \mathfrak{B} \cos\left( t-x_0\frac{\beta}{2\alpha} \right) \right] + \mathrm{O}(1/t) ,$$

where

$$\mathfrak{A} := \mathrm{Re}\left( \frac{1}{A+iB\lambda_1} \right) \quad \text{and} \quad \mathfrak{B} := \mathrm{Im}\left( \frac{1}{A+iB\lambda_1} \right) .$$

$(2.2)_R$ If $B > A\sqrt{\alpha} > 0$ and $\beta^2 < 4\alpha$, we have

$$u_R(x,t) = -\frac{\beta}{2\pi} \left( \int_{\kappa(\lambda_1,\varepsilon)} + \int_{\kappa(\lambda_2,\varepsilon)} + \int_{\kappa(Ai/B,\varepsilon)} \right) \left[ e^{i\lambda x-\omega(\lambda)t} \frac{1-\alpha\lambda^2}{(1+\alpha\lambda^2)^2-\beta^2\lambda^2} \frac{1}{A+iB\lambda} d\lambda \right] + \mathrm{O}(1/t) .$$

Then, in this case,

$$u_R(x,t)\Big|_{x=x_0} = -\frac{B\beta(B^2+\alpha A^2)e^{-x_0 A/B}}{(B^2-\alpha A^2)^2+\beta^2A^2B^2} \exp\left( \frac{AB\beta}{B^2-\alpha A^2} t \right)$$

$$+ \exp\left( -x_0 \frac{\sqrt{4\alpha-\beta^2}}{2\alpha} \right) \left[ \mathfrak{A} \sin\left( t-x_0\frac{\beta}{2\alpha} \right) - \mathfrak{B} \cos\left( t-x_0\frac{\beta}{2\alpha} \right) \right] + \mathrm{O}(1/t) .$$

**(3)** With $g(t) \equiv t\sin t$, $\tilde{g}(\omega,t) = \int_{\tau=0}^{t} e^{\omega\tau} \tau \sin\tau \, d\tau = t\frac{\omega\sin t-\cos t}{1+\omega^2} e^{\omega t} + \frac{(1-\omega^2)\sin t+2\omega\cos t}{(1+\omega^2)^2} e^{\omega t} - \frac{2\omega}{(1+\omega^2)^2}$.

$(3)_D$ The solution $u_D$ of the Dirichlet problem (2.1), given by the formula (2.12), with the data $u_0(x) \equiv 0$, $g(t) \equiv t\sin t$ and $f(x) \equiv 0$, is

$$u_D(x,t) = -\frac{\beta^2 i}{\pi} \int_{\mathcal{C}} e^{i\lambda x-\omega(\lambda)t} \frac{\lambda(1-\alpha^2\lambda^4)}{[(1+\alpha\lambda^2)^2-\beta^2\lambda^2]^2} d\lambda .$$

$(3.1)_D$ For fixed $x_0 > 0$, if $4\alpha > \beta^2$,

$$u_D(x,t)\Big|_{x=x_0} = \exp\left( \frac{x_0\sqrt{4\alpha-\beta^2}}{2\alpha} \right) \left[ \left( t+\frac{x_0\beta}{\alpha\sqrt{4\alpha-\beta^2}} \right) \sin\left( t+\frac{x_0\beta}{2\alpha} \right) - \frac{x_0\beta}{\alpha} \cos\left( t+\frac{x_0\beta}{2\alpha} \right) \right] + \mathrm{O}(1/t) .$$

$(3.2)_D$ For fixed $x_0 > 0$, if $\beta^2 > 4\alpha$,

$$u_D(x,t)\Big|_{x=x_0} = \left[ t-x_0\frac{\beta}{2\alpha} \left( \frac{\beta}{\sqrt{\beta^2-4\alpha}}-1 \right) \right] \sin\left( t-x_0\frac{\beta-\sqrt{\beta^2-4\alpha}}{2\alpha} \right) + \mathrm{O}(1/t) .$$

**(4)** With $g(t) \equiv te^{-t}$, $\tilde{g}(\omega,t) = \int_{\tau=0}^{t} e^{\omega\tau} \tau e^{-\tau} \, d\tau = \frac{te^{-t}}{\omega-1} e^{\omega t} - \frac{e^{-t}}{(\omega-1)^2} e^{\omega t} + \frac{1}{(\omega-1)^2}$. It follows that the solution $u_D$ of the Dirichlet problem (2.1), given by the formula (2.12), with the data $u_0(x) \equiv 0$, $g(t) \equiv te^{-t}$ and $f(x) \equiv 0$, is

$$u_D(x,t) = \frac{\beta}{2\pi} \int_{\mathcal{K}+[-2/\sqrt{\alpha},2/\sqrt{\alpha}]} e^{i\lambda x-\omega(\lambda)t} \frac{1-\alpha\lambda^2}{(1+\alpha\lambda^2-\beta i\lambda)^2} d\lambda \quad (\mathcal{K} \text{ as in fig. 11}),$$

and, for fixed $x_0 > 0$, $u_D(x,t)\Big|_{x=x_0} = \mathrm{O}(1/t)$.

**(5)** Combining the results of examples **(2)** and **(4)**, we see that for the solution $u_D$ of the Dirichlet problem (2.1), given by the formula (2.12), with the data $u_0(x) \equiv 0$, $g(t) \equiv \sin t + te^{-t}$ and $f(x) \equiv 0$, we have: For fixed $x_0 > 0$,

$$u_D(x,t)\big|_{x=x_0} = \begin{cases} \sin\left(t + x_0 \frac{\beta - \sqrt{\beta^2 - 4\alpha}}{2\alpha}\right) + \mathrm{O}(1/t), \; if \; \beta^2 > 4\alpha, \\ \exp\left(-x_0 \frac{\sqrt{4\alpha - \beta^2}}{2\alpha}\right) \sin\left(t - x_0 \frac{\beta}{2\alpha}\right) + \mathrm{O}(1/t), \; if \; \beta^2 < 4\alpha, \\ \sin\left(t - \frac{x_0}{\sqrt{\alpha}}\right) - \sqrt{\dfrac{2}{\pi\alpha}} x_0 \sin\left(t - \frac{x_0}{\sqrt{\alpha}} - \frac{\pi}{4}\right) \dfrac{1}{\sqrt{t}} + \mathrm{O}(1/t), \; if \; \beta^2 = 4\alpha. \end{cases}$$

**(6)** With $g(t) \equiv 1 - e^{-t}$, $\tilde{g}(\omega,t) = \int\limits_{\tau=0}^{t} e^{\omega\tau}(1 - e^{-\tau})d\tau = \dfrac{1}{\omega}e^{\omega t} - \dfrac{e^{-t}}{\omega - 1}e^{\omega t} + \dfrac{1}{\omega(\omega - 1)}$. It follows that the solution $u_D$ of the Dirichlet problem (2.1), given by the formula (2.12), with the data $u_0(x) \equiv 0$, $g(t) \equiv 1 - e^{-t}$ and $f(x) \equiv 0$, is

$$u_D(x,t) = \frac{\beta}{2\pi} \int\limits_{\mathcal{C}} e^{i\lambda x - \omega(\lambda)t} \frac{1 - \alpha\lambda^2}{\beta i\lambda(\beta i\lambda - 1 - \alpha\lambda^2)} d\lambda \;\; (\mathcal{C} \text{ as in fig. 12}),$$

and, for fixed $x_0 > 0$, $u_D(x,t)\big|_{x=x_0} = 1 + \mathrm{O}(1/t)$.

**(7)** With $g(t) \equiv e^t - 1$, $\tilde{g}(\omega,t) = \int\limits_{\tau=0}^{t} e^{\omega\tau}(e^{\tau} - 1)d\tau = \dfrac{e^t}{\omega + 1}e^{\omega t} - \dfrac{1}{\omega}e^{\omega t} + \dfrac{1}{\omega(\omega + 1)}$. It follows that the solution $u_D$ of the Dirichlet problem (2.1), given by the formula (2.12), with the data $u_0(x) \equiv 0$, $g(t) \equiv e^t - 1$ and $f(x) \equiv 0$, is

$$\begin{aligned} u_D(x,t) &= \frac{\beta}{2\pi} \int\limits_{\mathcal{C}} e^{i\lambda x - \omega(\lambda)t} \frac{1 - \alpha\lambda^2}{\beta i\lambda(\alpha\lambda^2 + \beta i\lambda + 1)} d\lambda - \beta i Res\left[ e^{i\lambda x - \omega(\lambda)t} \frac{1 - \alpha\lambda^2}{\beta i\lambda(\alpha\lambda^2 + \beta i\lambda + 1)}, \lambda = \frac{-\beta + \sqrt{\beta^2 + 4\alpha}}{2\alpha} i \right] \\ &= \frac{\beta}{2\pi} \int\limits_{\mathcal{C}} e^{i\lambda x - \omega(\lambda)t} \frac{1 - \alpha\lambda^2}{\beta i\lambda(\alpha\lambda^2 + \beta i\lambda + 1)} d\lambda + \exp\left( t - \frac{-\beta + \sqrt{\beta^2 + 4\alpha}}{2\alpha} x \right) \quad (\mathcal{C} \text{ as in fig. 12}), \end{aligned}$$

and, for fixed $x_0 > 0$,

$$u_D(x,t)\big|_{x=x_0} = \exp\left( t - \frac{-\beta + \sqrt{\beta^2 + 4\alpha}}{2\alpha} x_0 \right) - 1 + \mathrm{O}(1/t).$$

**(8)** With $g(t) \equiv te^t$, $\tilde{g}(\omega,t) = \int\limits_{\tau=0}^{t} e^{\omega\tau}\tau e^{\tau} d\tau = \dfrac{te^t}{\omega + 1}e^{\omega t} - \dfrac{e^t}{(\omega + 1)^2}e^{\omega t} + \dfrac{1}{(\omega + 1)^2}$. It follows that the solution $u_D$ of the Dirichlet problem (2.1), given by the formula (2.12), with the data $u_0(x) \equiv 0$, $g(t) \equiv te^t$ and $f(x) \equiv 0$, is

$$u_D(x,t) = \frac{\beta}{2\pi} \int\limits_{\mathcal{K}+[-2/\sqrt{\alpha}, 2/\sqrt{\alpha}]} e^{i\lambda x - \omega(\lambda)t} \frac{1 - \alpha\lambda^2}{(\alpha\lambda^2 + \beta i\lambda + 1)^2} d\lambda - \beta i Res\left[ e^{i\lambda x - \omega(\lambda)t} \frac{1 - \alpha\lambda^2}{(\alpha\lambda^2 + \beta i\lambda + 1)^2}, \frac{-\beta + \sqrt{\beta^2 + 4\alpha}}{2\alpha} i \right]$$

($\mathcal{K}$ as in fig. 11) and, for fixed $x_0 > 0$,

$$u_D(x,t)\big|_{x=x_0} = \left( t - \frac{-\beta + \sqrt{\beta^2 + 4\alpha}}{2\alpha} x_0 \right) \exp\left( t - \frac{-\beta + \sqrt{\beta^2 + 4\alpha}}{2\alpha} x_0 \right) - 1 + \mathrm{O}(1/t).$$

## 6. Eventual periodicity

**Theorem 6.1** *Let $T > 0$ be fixed. Suppose that, in addition to (1.1) and $u_0(0) = g_0(0)$, $g_0(t)$ and $f(x,t)$ are $T-$periodic, i.e., $g_0(t + T) = g_0(t)$ and $f(x,t) = f(x,t+T)$ for every $t \geq 0$ and $x \geq 0$. Then, the solution $u(x,t)$ of the Dirichlet problem (2.1), defined by (2.12), is eventually $T-$periodic, i.e., for every fixed $x > 0$,*

$$\lim_{t\to\infty}[u(x,t+T)-u(x,t)]=0.$$

*More precisely, for any fixed* $x_0>0$,

$$[u(x,t+T)-u(x,t)]\Big|_{x=x_0}=\mathrm{O}(1/t).$$

**Proof** By the periodicity of $g_0(t)$,

$$e^{-\omega(t+T)}\tilde{g}_0(\omega(\lambda),t+T)-e^{-\omega t}\tilde{g}_0(\omega(\lambda),t)$$

$$=e^{-\omega(t+T)}\int\limits_{\tau=0}^{t+T}e^{\omega(\lambda)\tau}g_0(\tau)d\tau-e^{-\omega t}\int\limits_{\tau=0}^{t}e^{\omega(\lambda)\tau}g_0(\tau)d\tau=e^{-\omega t}\int\limits_{\tau=-T}^{0}e^{\omega(\lambda)\tau}g_0(\tau)d\tau. \tag{6.1}$$

Therefore,

$$\mathbb{G}_0(x,t+T)-\mathbb{G}_0(x,t)=\int\limits_{\mathcal{C}}e^{i\lambda x-\omega(t+T)}\frac{1-\alpha\lambda^2}{(1+\alpha\lambda^2)^2}\tilde{g}_0(\omega,t+T)d\lambda-\int\limits_{\mathcal{C}}e^{i\lambda x-\omega t}\frac{1-\alpha\lambda^2}{(1+\alpha\lambda^2)^2}\tilde{g}_0(\omega,t)d\lambda$$

$$=\int\limits_{\mathcal{C}}e^{i\lambda x-\omega t}\left[\frac{1-\alpha\lambda^2}{(1+\alpha\lambda^2)^2}\int\limits_{\tau=-T}^{0}e^{\omega(\lambda)\tau}g_0(\tau)d\tau\right]d\lambda. \tag{6.2}$$

Working as in Lemma 5.3, we find that

$$\int\limits_{\mathcal{K}}e^{i\lambda x-\omega t}\left[\frac{1-\alpha\lambda^2}{(1+\alpha\lambda^2)^2}\int\limits_{\tau=-T}^{0}e^{\omega(\lambda)\tau}g_0(\tau)d\tau\right]d\lambda=\mathrm{O}(1/t), \tag{6.3}$$

and

$$\int\limits_{-2/\sqrt{\alpha}}^{2/\sqrt{\alpha}}e^{i\lambda x-\omega t}\left[\frac{1-\alpha\lambda^2}{(1+\alpha\lambda^2)^2}\int\limits_{\tau=-T}^{0}e^{\omega(\lambda)\tau}g_0(\tau)d\tau\right]d\lambda=\mathrm{O}(1/t). \tag{6.4}$$

Indeed, (6.3) follows by integration by parts, while (6.4) follows by the stationary phase formula (5.17).

Thus, using the contour $\mathcal{C}=\mathcal{K}+[-2/\sqrt{\alpha},2/\sqrt{\alpha}]$ of Lemma 5.1, we see that (6.2) – (6.4) imply

$$[\mathbb{G}_0(x_0,t+T)-\mathbb{G}_0(x_0,t)]\Big|_{x=x_0}=\mathrm{O}(1/t). \tag{6.5}$$

As in (2.22), deforming the contours of integration, we may write $\Phi(x,t)$ as follows:

$$\Phi(x,t)=\int\limits_{-2/\sqrt{\alpha}}^{2/\sqrt{\alpha}}e^{i\lambda x-\omega(\lambda)t}\frac{1}{1+\alpha\lambda^2}\tilde{\hat{f}}(\lambda,\omega(\lambda),t)d\lambda$$

$$+\int\limits_{\mathcal{K}}e^{i\lambda x-\omega(\lambda)t}\frac{1}{1+\alpha\lambda^2}\tilde{h}_M(\lambda,\omega(\lambda),t)d\lambda+\left(\int\limits_{-\infty}^{-2/\sqrt{\alpha}}+\int\limits_{2/\sqrt{\alpha}}^{\infty}\right)e^{i\lambda x-\omega(\lambda)t}\frac{1}{1+\alpha\lambda^2}\tilde{\delta}_M(\lambda,\omega(\lambda),t)d\lambda, \tag{6.6}$$

where

$$\hat{f}(\lambda,t)=h_M(\lambda,t)+\frac{1}{(i\lambda)^M}\int\limits_{0}^{\infty}e^{-i\lambda y}\frac{\partial^M f(y,t)}{\partial y^M}dy,\textit{ where }h_M(\lambda,t)=\sum_{k=1}^{M}\frac{1}{(i\lambda)^k}\left.\frac{\partial^{k-1}f(y,t)}{\partial y^{k-1}}\right|_{y=0},$$

$$\delta_M(\lambda,t)=\hat{f}(\lambda,t)-h_M(\lambda,t)=\mathrm{O}(1/\lambda^{M+1}),\text{ for }\lambda\to\infty,\text{ with }\mathrm{Im}\,\lambda\le 0,$$

and

$$\tilde{\hat{f}}(\lambda,\omega(\lambda),t)=\int\limits_{0}^{t}e^{\omega(\lambda)\tau}\delta_M(\lambda,\tau)d\tau+\int\limits_{0}^{t}e^{\omega(\lambda)\tau}h_M(\lambda,\tau)d\tau=\tilde{\delta}_M(\lambda,\omega(\lambda),t)+\tilde{h}_M(\lambda,\omega(\lambda),t).$$

By the periodicity of $f(x,t)$, $\hat{f}(\lambda,t+T)=\hat{f}(\lambda,t)$ and, similarly to (6.1),

$$e^{-\omega(t+T)}\tilde{\hat{f}}(\lambda,\omega(\lambda),t+T)-e^{-\omega t}\tilde{\hat{f}}(\lambda,\omega(\lambda),t)=e^{-\omega t}\int\limits_{\tau=-T}^{0}e^{\omega(\lambda)\tau}\hat{f}(\lambda,\tau)d\tau,$$

$$e^{-\omega(t+T)}\tilde{\hat{f}}(1/(\alpha\lambda),\omega(\lambda),t+T)-e^{-\omega t}\tilde{\hat{f}}(1/(\alpha\lambda),\omega(\lambda),t)=e^{-\omega t}\int\limits_{\tau=-T}^{0}e^{\omega(\lambda)\tau}\hat{f}(1/(\alpha\lambda),\tau)d\tau$$

$$e^{-\omega(t+T)}\tilde{h}_M(\lambda,\omega(\lambda),t+T)-e^{-\omega t}\tilde{h}_M(\lambda,\omega(\lambda),t)=e^{-\omega t}\int\limits_{\tau=-T}^{0}e^{\omega(\lambda)\tau}h_M(\lambda,\tau)d\tau,$$

$$e^{-\omega(t+T)}\tilde{\delta}_M(\lambda,\omega(\lambda),t+T)-e^{-\omega t}\tilde{\delta}_M(\lambda,\omega(\lambda),t)=e^{-\omega t}\int\limits_{\tau=-T}^{0}e^{\omega(\lambda)\tau}\delta_M(\lambda,\tau)d\tau .$$

Therefore, in view of (6.6),

$$\Phi(x,t+T)-\Phi(x,t)=\int\limits_{-2/\sqrt{\alpha}}^{2/\sqrt{\alpha}}e^{i\lambda x-\omega(\lambda)t}\frac{1}{1+\alpha\lambda^2}\int\limits_{\tau=-T}^{0}e^{\omega(\lambda)\tau}\hat{f}(\lambda,\tau)d\tau d\lambda$$

$$+\int\limits_{\mathcal{K}}e^{i\lambda x-\omega(\lambda)t}\frac{1}{1+\alpha\lambda^2}\int\limits_{\tau=-T}^{0}e^{\omega(\lambda)\tau}h_M(\lambda,\tau)d\tau d\lambda+\left(\int\limits_{-\infty}^{-2/\sqrt{\alpha}}+\int\limits_{2/\sqrt{\alpha}}^{\infty}\right)e^{i\lambda x-\omega(\lambda)t}\frac{1}{1+\alpha\lambda^2}\int\limits_{\tau=-T}^{0}e^{\omega(\lambda)\tau}\delta_M(\lambda,\tau)d\tau d\lambda . \tag{6.7}$$

Integration by parts shows that,

$$\int\limits_{\mathcal{K}}e^{i\lambda x-\omega(\lambda)t}\frac{1}{1+\alpha\lambda^2}\int\limits_{\tau=-T}^{0}e^{\omega(\lambda)\tau}h_M(\lambda,\tau)d\tau d\lambda=\mathrm{O}(1/t), \tag{6.8}$$

$$\left(\int\limits_{-\infty}^{-1/\sqrt{\alpha}}+\int\limits_{1/\sqrt{\alpha}}^{\infty}\right)e^{i\lambda x-\omega(\lambda)t}\frac{1}{1+\alpha\lambda^2}\int\limits_{\tau=-T}^{0}e^{\omega(\lambda)\tau}\delta_M(\lambda,\tau)d\tau d\lambda=\mathrm{O}(1/t). \tag{6.9}$$

By the stationary phase formula (5.17),

$$\int\limits_{-2/\sqrt{\alpha}}^{2/\sqrt{\alpha}}e^{i\lambda x-\omega(\lambda)t}\frac{1}{1+\alpha\lambda^2}\mathcal{F}(\lambda)d\lambda=\frac{8\sqrt{\pi}}{\sqrt{\beta\sqrt{\alpha}}}\mathrm{Re}\left[\mathcal{F}(1/(\sqrt{\alpha}))e^{i\{(x/\sqrt{\alpha})+[-\beta t/(2\sqrt{\alpha})]+(\pi/4)\}}\right]\frac{1}{\sqrt{t}}+\mathrm{O}(1/t), \tag{6.10}$$

where $\mathcal{F}(\lambda):=\int\limits_{\tau=-T}^{0}e^{\omega(\lambda)\tau}\hat{f}(\lambda,\tau)d\tau$.

Also, writing

$$\Phi_0(x,t)=\int\limits_{-2/\sqrt{\alpha}}^{2/\sqrt{\alpha}}e^{i\lambda x-\omega(\lambda)t}\frac{1}{1+\alpha\lambda^2}\tilde{\hat{f}}(1/(\alpha\lambda),\omega(\lambda),t)d\lambda+\int\limits_{\mathcal{K}}e^{i\lambda x-\omega(\lambda)t}\frac{1}{1+\alpha\lambda^2}\tilde{\hat{f}}(1/(\alpha\lambda),\omega(\lambda),t)d\lambda ,$$

we see that

$$\Phi_0(x,t+T)-\Phi_0(x,t)=\int\limits_{-2/\sqrt{\alpha}}^{2/\sqrt{\alpha}}e^{i\lambda x-\omega(\lambda)t}\frac{1}{1+\alpha\lambda^2}\int\limits_{\tau=-T}^{0}e^{\omega(\lambda)\tau}\hat{f}(1/(\alpha\lambda),\tau)d\tau d\lambda$$

$$+\int\limits_{\mathcal{K}}e^{i\lambda x-\omega(\lambda)t}\frac{1}{1+\alpha\lambda^2}\int\limits_{\tau=-T}^{0}e^{\omega(\lambda)\tau}\hat{f}(1/(\alpha\lambda),\tau)d\tau d\lambda . \tag{6.11}$$

But

$$\int\limits_{\mathcal{K}}e^{i\lambda x-\omega(\lambda)t}\frac{1}{1+\alpha\lambda^2}\int\limits_{\tau=-T}^{0}e^{\omega(\lambda)\tau}\hat{f}(-\lambda,\tau)d\tau d\lambda=\mathrm{O}(1/t) \tag{6.12}$$

and

$$\int\limits_{-2/\sqrt{\alpha}}^{2/\sqrt{\alpha}}e^{i\lambda x-\omega(\lambda)t}\frac{1}{1+\alpha\lambda^2}\int\limits_{\tau=-T}^{0}e^{\omega(\lambda)\tau}\hat{f}(1/(\alpha\lambda),\tau)d\tau d\lambda$$

$$=\frac{8\sqrt{\pi}}{\sqrt{\beta\sqrt{\alpha}}}\mathrm{Re}\left[\mathcal{F}_0(1/(\sqrt{\alpha}))e^{i\{(x/\sqrt{\alpha})+[-\beta t/(2\sqrt{\alpha})]+(\pi/4)\}}\right]\frac{1}{\sqrt{t}}+\mathrm{O}(1/t), \tag{6.13}$$

where $\mathcal{F}_0(\lambda):=\int\limits_{\tau=-T}^{0}e^{\omega(\lambda)\tau}\hat{f}(1/(\alpha\lambda),\tau)d\tau$.

Therefore, by (6.7) – (6.13),

$$[\Phi(x,t+T)-\Phi_0(x,t+T)]-[\Phi(x,t)-\Phi_0(x,t)]=\mathrm{O}(1/t). \tag{6.14}$$

Finally, the conclusion of the theorem follows from (6.5), (6.14) in combination with (5.10), (5.24) and (5.51).

**Theorem 6.2** *Let $T>0$ be fixed. Suppose that, in addition to (1.1) and $u_0(0)=g_0(0)$, $g_0(t)$ and $f(x,t)$ are asymptotically $T-$periodic in the following sense:*

$$\lim_{t\to\infty}[g_0(t+T)-g_0(t)]=0\quad (6.15)_1,\qquad \int\limits_{0}^{\infty}\left|g_0(\tau+T)-g_0(\tau)\right|d\tau<+\infty\quad (6.15)_2,$$

$$\textit{and} \ \int_0^\infty \int_0^\infty |f(y,\tau+T) - f(y,\tau)| d\tau dy < +\infty . \tag{6.16}$$

*Then, the solution $u(x,t)$ of the Dirichlet problem (2.1), defined by (2.12), is eventually $T-periodic$, i.e., for every fixed $x_0 > 0$,*

$$\lim_{t\to\infty} [u(x_0, t+T) - u(x_0, t)] = 0 .$$

**Proof** Let $\varepsilon > 0$. In view of $(6.15)_2$ and (6.16), we may choose $\mathrm{M}(\varepsilon) > 0$ so that

$$\int_{\mathrm{M}(\varepsilon)}^{\infty} |g_0(\tau+T) - g_0(\tau)| d\tau < \varepsilon \quad (6.17)_1 \quad \text{and} \quad \int_0^\infty \left( \int_{\mathrm{M}(\varepsilon)}^{\infty} |f(y,\tau+T) - f(y,\tau)| d\tau \right) dy < \varepsilon . \quad (6.17)_2$$

Since

$$\begin{aligned} e^{-\omega(t+T)} \tilde{g}_0(\omega(\lambda), t+T) - e^{-\omega t} \tilde{g}_0(\omega(\lambda), t) &= e^{-\omega(t+T)} \int_{\tau=0}^{t+T} e^{\omega(\lambda)\tau} g_0(\tau) d\tau - e^{-\omega t} \int_{\tau=0}^{t} e^{\omega(\lambda)\tau} g_0(\tau) d\tau \\ &= e^{-\omega t} \int_{\tau=0}^{t} e^{\omega(\lambda)\tau} [g_0(\tau+T) - g_0(\tau)] d\tau + e^{-\omega t} \int_{\tau=-T}^{0} e^{\omega(\lambda)\tau} g_0(\tau+T) d\tau , \end{aligned}$$

$$\begin{aligned} &\int_{\mathcal{C}} e^{i\lambda x_0 - \omega(t+T)} \frac{1-\alpha\lambda^2}{(1+\alpha\lambda^2)^2} \tilde{g}_0(\omega, t+T) d\lambda - \int_{\mathcal{C}} e^{i\lambda x - \omega t} \frac{1-\alpha\lambda^2}{(1+\alpha\lambda^2)^2} \tilde{g}_0(\omega, t) d\lambda \\ &\quad = \int_{\mathcal{C}} e^{i\lambda x - \omega(\lambda)t} \frac{1-\alpha\lambda^2}{(1+\alpha\lambda^2)^2} \left\{ \int_{\tau=0}^{t} e^{\omega(\lambda)\tau} [g_0(\tau+T) - g_0(\tau)] d\tau \right\} d\lambda + \int_{\mathcal{C}} e^{i\lambda x - \omega t} \left[ \frac{1-\alpha\lambda^2}{(1+\alpha\lambda^2)^2} \int_{\tau=-T}^{0} e^{\omega(\lambda)\tau} g_0(\tau+T) d\tau \right] d\lambda . \end{aligned} \tag{6.18}$$

As in the proof of Theorem 6.1, we prove

$$\lim_{t\to\infty} \int_{\mathcal{C}} e^{i\lambda x - \omega t} \left[ \frac{1-\alpha\lambda^2}{(1+\alpha\lambda^2)^2} \int_{\tau=-T}^{0} e^{\omega(\lambda)\tau} g_0(\tau+T) d\tau \right] d\lambda = 0 . \tag{6.19}$$

We claim also that

$$\lim_{t\to\infty} \int_{\mathcal{C}} e^{i\lambda x - \omega(\lambda)t} \frac{1-\alpha\lambda^2}{(1+\alpha\lambda^2)^2} \left\{ \int_{\tau=0}^{t} e^{\omega(\lambda)\tau} [g_0(\tau+T) - g_0(\tau)] d\tau \right\} d\lambda = 0 . \tag{6.20}$$

The integral in (6.20) is equal to

$$\left( \int_{\mathcal{K}} + \int_{-2/\sqrt{\alpha}}^{2/\sqrt{\alpha}} \right) \left[ e^{i\lambda x - \omega(\lambda)t} \frac{1-\alpha\lambda^2}{(1+\alpha\lambda^2)^2} \left\{ \int_{\tau=0}^{t} e^{\omega(\lambda)\tau} [g_0(\tau+T) - g_0(\tau)] d\tau \right\} \right] d\lambda . \tag{6.21}$$

Integration by parts shows that

$$\int_{\mathcal{K}} e^{i\lambda x - \omega(\lambda)t} \frac{1-\alpha\lambda^2}{(1+\alpha\lambda^2)^2} \left\{ \int_{\tau=0}^{t} e^{\omega(\lambda)\tau} [g_0(\tau+T) - g_0(\tau)] d\tau \right\} d\lambda = \mathrm{O}(1/t) \tag{6.22}$$

Writing

$$\int_{\tau=0}^{t} \cdots d\tau = \int_{\tau=0}^{\mathrm{M}(\varepsilon)} \cdots d\tau + \int_{\tau=\mathrm{M}(\varepsilon)}^{t} \cdots d\tau ,$$

for the inner integral of

$$\int_{-2/\sqrt{\alpha}}^{2/\sqrt{\alpha}} e^{i\lambda x - \omega(\lambda)t} \frac{1-\alpha\lambda^2}{(1+\alpha\lambda^2)^2} \left\{ \int_{\tau=0}^{t} e^{\omega(\lambda)\tau} [g_0(\tau+T) - g_0(\tau)] d\tau \right\} d\lambda , \tag{6.23}$$

and using $(6.17)_1$, we see that the integral (6.23) is

$$\leq \varepsilon \int_{-2/\sqrt{\alpha}}^{2/\sqrt{\alpha}} \left| e^{i\lambda x} \frac{1-\alpha\lambda^2}{(1+\alpha\lambda^2)^2} \right| d|\lambda| + \int_{-2/\sqrt{\alpha}}^{2/\sqrt{\alpha}} e^{i\lambda x - \omega(\lambda)t} \frac{1-\alpha\lambda^2}{(1+\alpha\lambda^2)^2} \left\{ \int_{\tau=0}^{\mathrm{M}(\varepsilon)} e^{\omega(\lambda)\tau} [g_0(\tau+T) - g_0(\tau)] d\tau \right\} d\lambda . \tag{6.24}$$

It follows from (6.24) and (5.17) that there exists $t_0(\varepsilon) > 0$ such that the integral (6.23) is

$$\leq \varepsilon \int_{-2/\sqrt{\alpha}}^{2/\sqrt{\alpha}} \left| e^{i\lambda x} \frac{1-\alpha\lambda^2}{(1+\alpha\lambda^2)^2} \right| d|\lambda| + \varepsilon , \text{ for } t \geq t_0(\varepsilon) .$$

This, combined with (6.22) and (6.21), implies (6.20). Therefore, also in view of (6.18) and (6.19),

$$\lim_{t\to\infty}[\mathbb{G}_0(x,t+T)-\mathbb{G}_0(x,t)]=0. \tag{6.25}$$

Similarly, using $(6.17)_2$, we show that

$$\lim_{t\to\infty}\left\{[\Phi(x,t+T)-\Phi_0(x,t+T)]-[\Phi(x,t)-\Phi_0(x,t)]\right\}=0. \tag{6.26}$$

Recalling that $e^{-x/\sqrt{\alpha}}g_0(t)$ is also part of the solution, we note that $(6.15)_1$ implies that

$$\lim_{t\to\infty}[e^{-x/\sqrt{\alpha}}g_0(t+T)-e^{-x/\sqrt{\alpha}}g_0(t)]=0. \tag{6.27}$$

Now the proof is easily completed using (6.25) – (6.27), and (5.10), (5.24), (5.51).

**Examples (1)** Let $\sigma>0$. A function $g_0$ such that

$$g_0(t)=\frac{\sin t}{t^\sigma}, \text{ for } t\ge t_0\ (t_0>0),$$

satisfies $(6.15)_1$ and $(6.15)_2$, with $T=2\pi$.

**(2)** Let $\sigma>0$. Since

$$\lim_{t\to\infty}\frac{\dfrac{1}{[\log(t+\mathrm{T})]^\sigma}-\dfrac{1}{(\log t)^\sigma}}{\dfrac{1}{t(\log t)^{1+\sigma}}}=-\sigma T,$$

a function $g_0$ such that

$$g_0(t)=\frac{\sin t}{(\log t)^\sigma}, \text{ for } t\ge t_0\ (t_0>0),$$

satisfies $(6.15)_1$ and $(6.15)_2$, with $T=2\pi$.

**(3)** Let $\sigma>0$. A function $f(x,t)$ such that

$$f(x,t)=\frac{e^{-(2+\cos t)x^2}\sin(x+t)}{(\log t)^\sigma}, \text{ for } t\ge t_0\ (t_0>0),$$

satisfies (6.16) with $T=2\pi$.

**(4)** Let $\sigma>0$. If $g_0(t)=t\sin t+\dfrac{\sin t}{(\log t)^\sigma}$ $(t\ge t_0)$ and $f$ is as in **(3)**, in the case $4\alpha>\beta^2$, for fixed $x_0>0$,

$$\lim_{t\to\infty}\left\{[u(x_0,t+2\pi)-u(x_0,t)]-2\pi\exp\left(\frac{x_0\sqrt{4\alpha-\beta^2}}{2\alpha}\right)\sin\left(t+\frac{x_0\beta}{2\alpha}\right)\right\}=0.$$

($u(x,t)$ is the solution of the Dirichlet problem (2.1).)

***Comment*** Analogues of Theorems 6.1 and 6.2, with similar proofs, hold also for the solution of the Robin problem, in the case $B\le A\sqrt{\alpha}$. This holds also in the case $B=0$, i.e., the case of Neumann problem. However, in the case $B>A\sqrt{\alpha}$, this is no longer true – in general – as the example $(2.2)_R$ of section 5, shows.